%% file: ADERAF2D.tex
\documentclass[3p]{elsarticle}
\usepackage[T1]{fontenc}
\usepackage{lmodern}
\usepackage{amsmath,amssymb}
\usepackage{graphicx}
\usepackage{booktabs}
\usepackage{tikz}
\usetikzlibrary{calc,arrows.meta}
\usepackage[colorlinks=true]{hyperref}

\numberwithin{equation}{section}
\allowdisplaybreaks

\newcommand{\dt}{\Delta t}
\newcommand{\halb}{\frac{1}{2}}
\newcommand{\ve}[1]{\mathbf{#1}}
\newcommand{\bxi}{{\boldsymbol{\xi}}}
\newcommand{\balpha}{{\boldsymbol{\alpha}}}
\newcommand{\bbeta}{\boldsymbol{\beta}}
\newcommand{\dd}{\,\mathrm{d}}
\newcommand{\PN}[1]{\mathbb{P}^{#1}}

\journal{Journal of Computational Physics}

\begin{document}

\begin{frontmatter}

\title{An ADER active flux scheme on unstructured triangular meshes}

\author[UniZH,EiT,UniTN,SUSTech]{R{\'e}mi Abgrall}
\ead{remi.abgrall@math.uzh.ch}

\author[UniTN,SUSTech]{Michael Dumbser}
\ead{michael.dumbser@unitn.it}

\author[UniZH,UniTN]{Yongle Liu \corref{cor1}}
\ead{liuyl2017@mail.sustech.edu.cn; yongle.liu@math.uzh.ch}
\cortext[cor1]{Corresponding author}

\address[UniZH]{Institute of Mathematics, University of Z\"urich, Winterthurerstrasse 190, CH-8057 Z\"urich, Switzerland}

\address[EiT]{School of Mathematical Sciences, Eastern Institute of Technology, Ningbo, Zhejiang, China}

\address[UniTN]{Laboratory of Applied Mathematics, DICAM, University of Trento, via Mesiano 77, 38123 Trento, Italy}

\address[SUSTech]{Department of Mathematics, Southern University of Science and Technology, \\ Xueyuan Avenue 1088,
518055 Shenzhen, Guangdong, China}

\begin{abstract}
We present a new family of ADER active flux (ADER-AF) schemes of arbitrary high order of accuracy in space and time for the compressible Euler equations of gasdynamics on general unstructured triangular meshes. 
Following the original active flux approach of Roe, the proposed  method leads to a fully-discrete one-step scheme. Between active flux elements its discrete solution is continuous, with point values on the edges that are shared by neighbouring elements. 
These point values are then actively evolved in time together with the cell average and with the higher order inner moments for each cell, for which the element-local space-time ADER predictor supplies the high order of accuracy in time in a single step. The necessary upwinding is provided in the evolution of the point values only, while the updates of the cell averages and of the inner moments do not require the use of Riemann solvers at the interfaces between active flux elements. 
In this work we introduce two new genuinely multidimensional upwinding techniques for the shared point values: one that splits the flux Jacobians along the edge and corner normals of a cell, and another one that splits transport from acoustics. We also present an extension of the active flux method to more general curvilinear isoparametric triangular elements, in which the discrete geometry and the numerical solution are represented in the same piecewise polynomial approximation space. To deal with shocks and discontinuities, the method is supplemented with a suitable convex oscillation-eliminating and bound-preserving subcell limiter with shock sensor that reduces spurious oscillations and keeps density and pressure positive in the cell and subcell averages and in the point values. The numerical results range from low Mach number flows to very strong shocks, such as those present in the Sedov and Noh problems. We show high-order convergence of ADER-AF on straight and curved meshes, present results for low Mach number, transonic and supersonic flow around a NACA 0012 airfoil, all in
good agreement with exact and available numerical reference solutions.
\end{abstract}


\end{frontmatter}


\section{Introduction}
\label{sec:intro}

High order accurate numerical methods for hyperbolic systems of conservation laws on unstructured meshes have become an
essential tool of computational fluid dynamics, since they allow complex geometries to be represented accurately, and
since their low numerical dissipation and dispersion allow waves and vortices to be propagated over long times on
comparatively coarse meshes. The two most widespread families of such methods are high order finite volume schemes with
ENO and WENO reconstructions, see e.g.\ \cite{DumbserKaeserTitarevToro2007,titarevtoro,CWENO} and references therein, and
discontinuous Galerkin (DG) finite element methods \cite{cbs3,cbs4,CBS-book,BassiRebay,BassiRebay2}. Both are
based on piecewise polynomial data that are \emph{discontinuous} across element interfaces, so that numerical fluxes,
i.e.\ exact or approximate Riemann solvers, are needed at all element boundaries. In the context of DG schemes it is
furthermore well known since the seminal work of Bassi and Rebay \cite{BassiRebay2} that curved walls must be
represented with the same accuracy as the solution, otherwise the accuracy of the numerical solution near solid walls
deteriorates dramatically.

A different route, with globally continuous data, is taken by the active flux method of Roe.
Starting from scheme V of van Leer \cite{vanLeer1977}, Eymann and Roe
\cite{EymannRoe2011,EymannRoe2011systems,EymannRoe2013} introduced a new class of schemes for hyperbolic conservation
laws that use the cell averages of the conserved variables and, in addition, point values on the boundaries of the
cells as degrees of freedom. The point values are shared by the adjacent cells, so that the reconstruction is globally
continuous and they are indeed \textit{actively} evolved in time, incorporating suitable upwinding, and then directly provide the necessary fluxes for the conservative update of the cell averages, without the further use of a Riemann solver for the flux computation. In \cite{Roe2017} Roe asked whether a discontinuous reconstruction is really a good idea, and the
active flux method was compared with discontinuous Galerkin methods in \cite{RoeMaengFan2018}. From the beginning Roe's
aim has been to devise a \emph{fully discrete one-step} scheme: a compact, truly multidimensional one-step method in which the point values
are advanced over the whole time step by an evolution operator that respects the physics of wave propagation. On unstructured
meshes of triangles and quadrilaterals, Barsukow, Loub\`ere and Maire \cite{BarsukowLoubereMaire2025} developed
a node-conservative finite volume scheme for linear acoustics that preserves discrete vorticity and stationary states.
Del Grosso, Barsukow, Loub\`ere and Maire \cite{DelGrossoBarsukowLoubereMaire2026} extended this nodal pressure
construction to an all-Mach cell-centered finite volume scheme for the Euler equations.
Helzel, Kerkmann and Scandurra \cite{HelzelKerkmannScandurra2019} established the connection between active flux
and ADER for one-dimensional linear problems. They also constructed nonlinear ADER-type point updates and treated
two-dimensional advection and acoustics on Cartesian grids. Multidimensional active flux on triangular grids
already appears in Eymann and Roe \cite{EymannRoe2013}. Barsukow \cite{BarsukowNonlinear2021} constructed
approximate evolution operators for nonlinear problems. A different route uses the evolution Galerkin operators
of Luk\'a\v{c}ov\'a-Medvid'ov\'a, Morton and Warnecke \cite{LukacovaMortonWarnecke2000}.
Chudzik, Helzel and Luk\'a\v{c}ov\'a-Medvid'ov\'a \cite{ChudzikHelzelLukacova2024} used bicharacteristics to
evolve point values for acoustics and for linearized and nonlinear Euler flow on Cartesian grids.
Related developments include improved acoustic evolution operators for active flux and WENO schemes
\cite{PorfetyeTangChuHelzelLukacova2025}, a fully discrete bound-preserving Cartesian Euler method
\cite{ChudzikHelzelPorfetye2026}, comparisons of Euler evolution operators at low Mach number
\cite{HelzelPorfetye2026}, and a study of how the reconstruction and the evolution operator interact
\cite{HelzelEtAlEuler2026}. Cartesian active flux with adaptive mesh refinement is studied in
\cite{CalhounChudzikHelzel2023}.

Semi-discrete generalizations of the active flux method, which use the same degrees of freedom together with the
method of lines, have been introduced by Abgrall and co-workers in
\cite{Abgrall2023,AbgrallLinLiu2025,AbgrallBarsukowKlingenberg2025}, extended to unstructured triangular meshes in
\cite{AbgrallLinLiu2025,AbgrallLiuOeffner2025} and with bound-preserving and oscillation-eliminating limiting in
\cite{AbgrallLiu2026}. Higher order of accuracy is obtained in these methods by adding inner moments as further degrees of
freedom, see \cite{AbgrallBarsukow2023} for the one-dimensional case and \cite{BarsukowChandrashekarKlingenbergLechner2025} for arbitrary order on two-dimensional Cartesian grids; on
triangles \cite{AbgrallLinLiu2025} and on general polygons \cite{AbgrallBoscheriLiu2026} third order schemes have been
constructed with the point values and the cell average. The approximation space for
polynomials of arbitrary degree on triangles that is used in the present paper, with point values in the
Gauss-Lobatto points of the edges and moments in the interior, is the one of \cite{AbgrallLiuOeffner2025}.
Bound-preserving active flux and point-average-moment polynomial-interpreted (PAMPA) schemes have been constructed in
\cite{ChudzikHelzelKerkmann2021,DuanBarsukowKlingenbergBP,AbgrallJiaoLiuWu2026,AbgrallJiaoLiuWu2025,AbgrallLiu2026}.

In this paper the time evolution is supplied by the ADER approach, which was originally introduced by Millington, Toro and
Nejad \cite{mill} and by Titarev and Toro \cite{toro3,titarevtoro} as a new family of fully discrete one-step Godunov-type schemes of arbitrary high
order of accuracy in space and time, originally based on the solution of generalized Riemann problems with the
Cauchy-Kovalevskaya procedure, also on unstructured meshes \cite{dumbser_jsc,DumbserKaeserTitarevToro2007}. In
\cite{DumbserEnauxToro2008,DumbserBalsaraToroMunz2008} the Cauchy-Kovalevskaya procedure was replaced by an element-local
space-time Galerkin predictor, which led to a unified family of ADER finite volume and ADER-DG schemes on unstructured
meshes \cite{DumbserBalsaraToroMunz2008}. 

In a similar manner also in this paper, starting from the continuous active flux polynomial in space, we compute an element-local space-time predictor on each triangle via a discrete Picard iteration \cite{DumbserBalsaraToroMunz2008,Frontiers2020}. 
This predictor then provides the necessary data to advance the shared point values over the time step which are also needed to provide the surface fluxes for the cell average
and for the higher moments; the predictor supplies also the information that is necessary to compute the higher-moment volume fluxes.

High order schemes need a nonlinear stabilization in the presence of shocks and other discontinuities, and the
literature on limiters is vast. For DG schemes we mention only the TVB limiters of Cockburn and Shu
\cite{cbs3,cbs4}, moment and hierarchical slope limiters \cite{Krivodonova2004,Kuzmin2014}, WENO limiters
\cite{QiuShu1,balsara2007}, the \textit{a posteriori} MOOD paradigm of Clain, Diot and Loub\`ere
\cite{MOODorg,CDL2,CDL3,ADERMOOD}, \textit{a priori} subcell finite volume limiters \cite{SonntagDG,Sonntag2} and
\textit{a posteriori} subcell finite volume limiters
\cite{DumbserZanottiLoubereDiot2014,Vilar2019}, as well as entropy stable subcell shock
capturing \cite{Hennemann2021}. The positivity of density and pressure can be guaranteed by the well-known scaling limiter of
Zhang and Shu \cite{ZhangShu2010MPP,ZhangShu2010,ZhangXiaShu2012}, see also \cite{BalsaraFlattener}, and the
geometric quasilinearization framework of Wu and Shu \cite{WuShu2023} provides a general methodology for the analysis
and the design of bound-preserving schemes; for a recent review of invariant domain preserving high order methods we
refer to \cite{WuZhangShu2025}. Guermond, Popov and co-workers have developed the theory of invariant domain preserving
approximations of hyperbolic systems \cite{IDP1,guermond2018second,IDP2,IDP3,IDP4}, which relies on a guaranteed upper
bound of the maximum wave speed in the Riemann problem \cite{GuermondPopovFast} and on convex limiting, see also
\cite{GuermondViscReg} for the connection with viscous regularizations and entropy principles. Convex limiting has its
roots in the flux-corrected transport (FCT) methodology of Boris and Book \cite{BorisBook1973} and Zalesak
\cite{zalesak}, see \cite{KuzminLoehnerTurek2012}, which Kuzmin and co-workers have extended to continuous and
discontinuous finite elements of high order, with algebraic flux correction, subcell flux limiting and monolithic convex
limiting
\cite{KuzminFL3,KuzminQuezada2020,Kuzmin2020,Kuzmin2021,KuzminHajdukVedral2025};
related subcell convex limiting strategies for DG and spectral discontinuous schemes can be found in
\cite{Hajduk2021,Pazner2021,CarlierRenac2023,Vilar2025}. Another very successful approach is the damping of spurious
oscillations: Lu, Liu and Shu \cite{LuLiuShu2021,LiuLuShu2024} added damping terms to the DG scheme, leading to the oscillation-free DG (OFDG) method, and Peng, Sun and
Wu \cite{PengSunWu2025} introduced the oscillation-eliminating DG (OEDG) method, in which a damping operator is applied
after each stage of the time integrator. The oscillation-eliminating approach has been combined with bound preservation
for two-phase flows \cite{YanAbgrallWu2024} and on unstructured triangular meshes \cite{DingCuiWu2025}, and it has been
extended to Hermite WENO schemes \cite{FanWu2024}, to central DG schemes \cite{PengWuYuan2025} and to a convex
oscillation-suppressing framework \cite{CaoHuangLiWu2026}. The jump terms used in OFDG and OEDG methods have been applied to design a convex oscillation-elimination (COE) parameter for PAMPA schemes, which is naturally integrated with the bound-preserving parameter \cite{AbgrallLiu2026}. The subcell limiter
of the present paper combines several of these ingredients:
a convex blending with a first-order scheme on subcells that guarantees positivity, and an oscillation-eliminating
damping that is only activated in the elements marked by a shock sensor.

At low Mach numbers, classical upwind schemes lose accuracy, since their numerical dissipation produces pressure
fluctuations of the order of the Mach number $M$ instead of $M^2$
\cite{GUILLARD199963,GUILLARD2004655,DELLACHERIE2010978}. This has motivated the development of preconditioned,
asymptotic and semi-implicit all Mach number solvers, see e.g.\ \cite{munzMPV,ParkMunz2005,DumbserCasulli2016}.
For the active flux method, which has no Riemann solver at element interfaces, Barsukow, Hohm, Klingenberg and Roe
\cite{BarsukowHohmKlingenbergRoe2019} have shown for linear acoustics on Cartesian grids that the fully discrete
scheme is low Mach number compliant without any fix.

Fan \cite{Fan2017} computed the flows over a bump and around a cylinder with a third-order active flux scheme on
straight-sided triangles and the curvature of the wall in the boundary conditions, He \cite{HeAF2021} the flows around
a cylinder and an airfoil with a second-order scheme on straight-sided triangles, and Kerkmann
\cite{KerkmannComplex2021} used Cartesian cut cells. To our knowledge, the present paper presents the first arbitrary high order accurate active flux method on curved isoparametric unstructured boundary-fitted triangular meshes. The same nodal basis defines the element map and the
solution space. Its Jacobian determines the physical moments, and its edge tangents determine the normals and the
integration measures in the wall update.

The natural objective of this work is to combine the globally continuous data representation of the active flux method
with the one-step ADER time evolution on general unstructured triangular meshes, at arbitrary high order of accuracy in
space and time, also in the presence of curved walls and of strong shocks. The new ADER-AF schemes presented in this
paper have the following features:
\begin{itemize}
\item[(i)] they are fully discrete one-step schemes of arbitrary high order of accuracy in space and time on general unstructured triangular meshes; an element-local space-time
predictor supplies the time evolution, the upwinding enters only in the active evolution of the shared point values, while the cell averages and the higher moments are evolved in conservation form with the fluxes
given by the time series of the point values, without the use of Riemann solvers at the interfaces between active flux elements;
\item[(ii)] they contain two new updates of the shared point values, one that splits the flux Jacobians along the edge
and corner normals of the cells and one that splits the transport from the acoustics, in addition to the nodal update
of \cite{AbgrallLinLiu2025}, which we recast in the ADER framework;
\item[(iii)] curved walls are represented by isoparametric active flux elements, in which the discrete geometry and the
numerical solution are represented in the same piecewise polynomial approximation space; where continuity is not
wanted, e.g.\ to resolve corner singularities appearing at the sharp trailing edge of an airfoil, ADER-DG elements in the same approximation space can be used;
\item[(iv)] flows with shocks are computed with a subcell limiter that combines a corner shock sensor, an
oscillation-eliminating damping and a positivity-preserving convex blending with a first-order scheme on subcells.
\end{itemize}

The rest of this paper is organized as follows. In Section~\ref{sec:notation} we introduce the governing equations and
the notation, and in Section~\ref{sec:space} the active flux approximation space on triangles. The local space-time
predictor is presented in Section~\ref{sec:pred} and the corrector, i.e.\ the update of the point values, of the cell
averages and of the higher moments, in Section~\ref{sec:corr}. The complete algorithm is summarized in
Section~\ref{sec:summary}. The subcell limiter is presented in Section~\ref{sec:limiter}, and boundary conditions, solid
walls and curved boundaries, including the ADER-DG scheme in the active flux space and the isoparametric elements, are
discussed in Section~\ref{sec:walls}. Numerical results are shown in Section~\ref{sec:results} where the method is applied to a large set of test problems, ranging from low Mach number flows at $M = 10^{-2}$ to the very strong shocks of the Sedov and Noh problems.
The conclusions are drawn in Section~\ref{sec:concl}. In \ref{sec:predfac} we show how the predictor can be computed efficiently thanks to the tensor
product structure of the space-time basis functions.

\section{Governing equations and notation}
\label{sec:notation}

We consider hyperbolic systems of conservation laws in two space dimensions,
\begin{equation}
  \partial_t \ve u + \partial_x \ve f_1(\ve u) + \partial_y \ve f_2(\ve u) = 0, \qquad \ve x = (x,y) \in \Omega \subset
  \mathbb{R}^2, \quad t > 0,
  \label{eq:cl}
\end{equation}
with the vector of conserved variables $\ve u$ and the two fluxes $\ve f_1$ and $\ve f_2$ in the $x$ and in the $y$
direction, respectively. With the two flux Jacobians
\begin{equation}
  \ve A_1(\ve u) = \frac{\partial \ve f_1}{\partial \ve u}, \qquad \ve A_2(\ve u) = \frac{\partial \ve f_2}{\partial \ve u},
  \label{eq:jac}
\end{equation}
which we collect in the vector of Jacobians $\ve A = (\ve A_1, \ve A_2)$, the quasi-linear form of \eqref{eq:cl} for
smooth solutions reads
\begin{equation}
  \partial_t \ve u + \ve A(\ve u) \cdot \nabla \ve u = 0, \qquad
  \ve A \cdot \nabla \ve u = \ve A_1\, \partial_x \ve u + \ve A_2\, \partial_y \ve u,
  \label{eq:ql}
\end{equation}
where $\nabla = (\partial_x, \partial_y)$ is the gradient in the same Cartesian coordinates in which the Jacobians
\eqref{eq:jac} are written. For a unit vector $\ve n = (n_1, n_2)$ the Jacobian in direction $\ve n$ and its absolute
value are
\begin{equation}
  \ve A_n(\ve u, \ve n) = \ve A(\ve u) \cdot \ve n = \ve A_1 n_1 + \ve A_2 n_2 = \ve R\, \boldsymbol{\Lambda}\, \ve R^{-1},
  \qquad |\ve A_n| = \ve R\, |\boldsymbol{\Lambda}|\, \ve R^{-1},
  \label{eq:absA}
\end{equation}
with the matrix $\ve R = \ve R(\ve u, \ve n)$ of the right eigenvectors and the diagonal matrix $\boldsymbol{\Lambda} =
\boldsymbol{\Lambda}(\ve u, \ve n)$ of the real eigenvalues of $\ve A_n$, which exist since the system is hyperbolic.

The limiter of Section~\ref{sec:limiter} and all numerical results are for the Euler equations of compressible
gasdynamics with the ideal gas equation of state,
\begin{eqnarray}
  \ve u & = & \left( \begin{array}{c} \rho \\ \rho u \\ \rho v \\ \rho E \end{array} \right), \qquad
  \ve f_1 = \left( \begin{array}{c} \rho u \\ \rho u^2 + p \\ \rho u v \\ u (\rho E + p) \end{array} \right), \qquad
  \ve f_2 = \left( \begin{array}{c} \rho v \\ \rho u v \\ \rho v^2 + p \\ v (\rho E + p) \end{array} \right), \nonumber \\
  p & = & (\gamma - 1) \left( \rho E - \halb\, \rho\, |\ve v|^2 \right),
  \label{eq:euler}
\end{eqnarray}
with the density $\rho$, the velocity $\ve v = (u,v)$, the total energy density $\rho E$, the pressure $p$ and the ratio of
specific heats $\gamma$. We also use the internal energy density $\rho e = \rho E - \halb \rho |\ve v|^2$, the speed of sound
$c = \sqrt{\gamma p / \rho}$ and the specific entropy in the form $S = p / \rho^\gamma$. A state is called admissible if its
density and its pressure are positive.

The domain $\Omega$ is covered by a conforming mesh of triangles $\omega_c$ with straight edges\footnote{The extension to curved elements is provided later in Section \ref{sec:curved}.}, which we index by $c$; the
area of $\omega_c$ is $|\omega_c|$. Every triangle is the image of the reference triangle $T_E$ with the vertices $(0,0)$,
$(1,0)$ and $(0,1)$ under the affine mapping
\begin{equation}
  \ve x = \ve x_{c,1} + (\ve x_{c,2} - \ve x_{c,1})\, \xi + (\ve x_{c,3} - \ve x_{c,1})\, \eta, \qquad
  \bxi = (\xi, \eta) \in T_E,
  \label{eq:map}
\end{equation}
where $\ve x_{c,1}$, $\ve x_{c,2}$ and $\ve x_{c,3}$ are the vertices of $\omega_c$ in counterclockwise order. The Jacobian
matrix $\partial \ve x / \partial \bxi$ of \eqref{eq:map} is constant in every element, its determinant is $2 |\omega_c|$, and
the entries $\xi_x$, $\xi_y$, $\eta_x$, $\eta_y$ of its inverse relate the derivatives in physical and in reference
coordinates,
\begin{equation}
  \partial_x = \xi_x\, \partial_\xi + \eta_x\, \partial_\eta, \qquad \partial_y = \xi_y\, \partial_\xi + \eta_y\, \partial_\eta.
  \label{eq:grad}
\end{equation}
The barycentric coordinates of the reference triangle are $\lambda_1 = 1 - \xi - \eta$, $\lambda_2 = \xi$ and $\lambda_3 =
\eta$, and $b = \lambda_1 \lambda_2 \lambda_3$ is the cubic bubble function, which vanishes on the boundary of the
triangle. In every time step $[t^n, t^{n+1}]$ of size $\dt = t^{n+1} - t^n$ we use the reference time $\tau = (t -
t^n)/\dt \in [0,1]$. The polynomial degree of the scheme is $N \ge 2$ and its nominal order of accuracy is $N+1$.
$\PN{k}$ denotes the space of the polynomials of degree at most $k$ in $\xi$ and $\eta$.

Two families of quadrature nodes on the unit interval are used: the $N+1$ Gauss-Legendre nodes $\tau_j$ with the weights
$\omega_j$, $j = 0, \dots, N$, and the $N+1$ Gauss-Lobatto nodes $s_j$ with the weights $\zeta_j$, $j = 0, \dots, N$,
with $s_0 = 0$ and $s_N = 1$. For $N = 2$ the Gauss-Lobatto rule is the Simpson rule\footnote{It is also known as the \textit{Keplerian barrel rule}, after
Kepler's work on the approximate computation of the volume of wine barrels \cite{Kepler1615} in 1615, long before the work of Simpson.} with the nodes $0$, $1/2$,
$1$ and the weights $1/6$, $4/6$, $1/6$; for $N = 3$ the nodes are $0$, $\halb (1 \mp 1/\sqrt{5})$, $1$ with the weights
$1/12$, $5/12$, $5/12$, $1/12$. Throughout this document we use the Einstein summation convention over two repeated
indices, unless a sum is written explicitly; the index of a degree of freedom is written as a superscript on the
coefficients and as a subscript on the basis functions. Sections~\ref{sec:space}--\ref{sec:summary} describe the
scheme in the interior of the domain and on periodic meshes; the subcell limiter is described in
Section~\ref{sec:limiter}, boundary conditions, solid walls and curved boundaries are the subject of
Section~\ref{sec:walls}, and numerical results are shown in Section~\ref{sec:results}.

\section{The active flux approximation space}
\label{sec:space}

\subsection{Space and degrees of freedom}

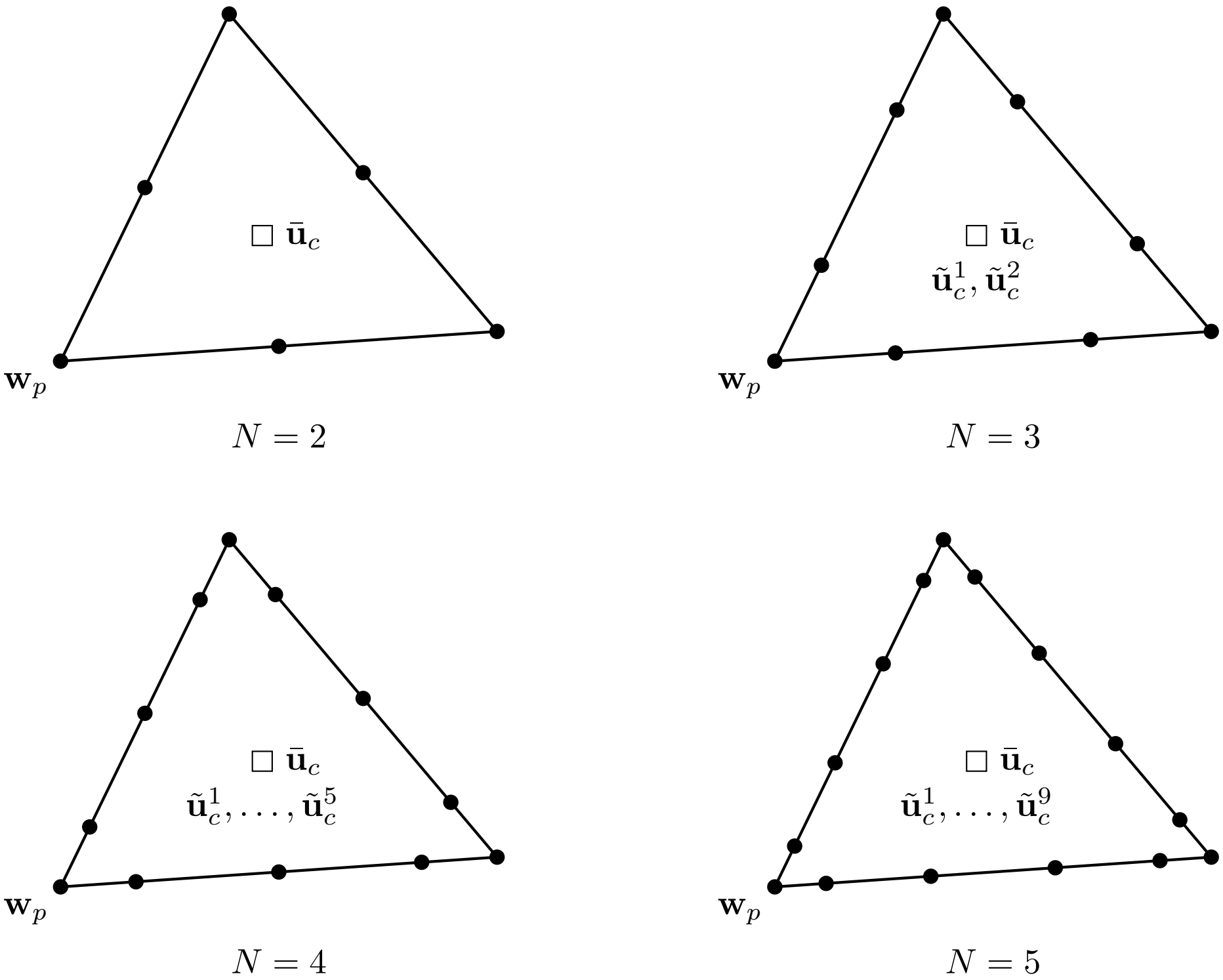
\begin{figure}[!htbp]
\centering
\begin{tikzpicture}[scale=1.0]
  \begin{scope}[xshift=0.0cm,yshift=0.0cm]
  \coordinate (A) at (0,0); \coordinate (B) at (4.4,0.3); \coordinate (C) at (1.7,3.5);
  \draw[thick] (A) -- (B) -- (C) -- cycle;
  \foreach \P/\Q in {A/B,B/C,C/A} { \fill ($(\P)!0.5000!(\Q)$) circle (2.2pt); }
  \foreach \P in {A,B,C} { \fill (\P) circle (2.2pt); }
  \coordinate (G) at (barycentric cs:A=1,B=1,C=1);
  \draw (G) ++(-0.1,-0.1) rectangle ++(0.2,0.2);
  \node[right=3pt] at (G) {$\bar{\ve u}_c$};
  \node[below left] at (A) {$\ve w_p$};
  \node at (2.2,-0.75) {$N = 2$};
  \end{scope}
  \begin{scope}[xshift=7.2cm,yshift=0.0cm]
  \coordinate (A) at (0,0); \coordinate (B) at (4.4,0.3); \coordinate (C) at (1.7,3.5);
  \draw[thick] (A) -- (B) -- (C) -- cycle;
  \foreach \P/\Q in {A/B,B/C,C/A} { \fill ($(\P)!0.2764!(\Q)$) circle (2.2pt); \fill ($(\P)!0.7236!(\Q)$) circle (2.2pt); }
  \foreach \P in {A,B,C} { \fill (\P) circle (2.2pt); }
  \coordinate (G) at (barycentric cs:A=1,B=1,C=1);
  \draw (G) ++(-0.1,-0.1) rectangle ++(0.2,0.2);
  \node[right=3pt] at (G) {$\bar{\ve u}_c$};
  \node[below=4pt] at (G) {$\tilde{\ve u}_c^1, \tilde{\ve u}_c^2$};
  \node[below left] at (A) {$\ve w_p$};
  \node at (2.2,-0.75) {$N = 3$};
  \end{scope}
  \begin{scope}[xshift=0.0cm,yshift=-5.3cm]
  \coordinate (A) at (0,0); \coordinate (B) at (4.4,0.3); \coordinate (C) at (1.7,3.5);
  \draw[thick] (A) -- (B) -- (C) -- cycle;
  \foreach \P/\Q in {A/B,B/C,C/A} { \fill ($(\P)!0.1727!(\Q)$) circle (2.2pt); \fill ($(\P)!0.5000!(\Q)$) circle (2.2pt); \fill ($(\P)!0.8273!(\Q)$) circle (2.2pt); }
  \foreach \P in {A,B,C} { \fill (\P) circle (2.2pt); }
  \coordinate (G) at (barycentric cs:A=1,B=1,C=1);
  \draw (G) ++(-0.1,-0.1) rectangle ++(0.2,0.2);
  \node[right=3pt] at (G) {$\bar{\ve u}_c$};
  \node[below=4pt] at (G) {$\tilde{\ve u}_c^1, \dots, \tilde{\ve u}_c^5$};
  \node[below left] at (A) {$\ve w_p$};
  \node at (2.2,-0.75) {$N = 4$};
  \end{scope}
  \begin{scope}[xshift=7.2cm,yshift=-5.3cm]
  \coordinate (A) at (0,0); \coordinate (B) at (4.4,0.3); \coordinate (C) at (1.7,3.5);
  \draw[thick] (A) -- (B) -- (C) -- cycle;
  \foreach \P/\Q in {A/B,B/C,C/A} { \fill ($(\P)!0.1175!(\Q)$) circle (2.2pt); \fill ($(\P)!0.3574!(\Q)$) circle (2.2pt); \fill ($(\P)!0.6426!(\Q)$) circle (2.2pt); \fill ($(\P)!0.8825!(\Q)$) circle (2.2pt); }
  \foreach \P in {A,B,C} { \fill (\P) circle (2.2pt); }
  \coordinate (G) at (barycentric cs:A=1,B=1,C=1);
  \draw (G) ++(-0.1,-0.1) rectangle ++(0.2,0.2);
  \node[right=3pt] at (G) {$\bar{\ve u}_c$};
  \node[below=4pt] at (G) {$\tilde{\ve u}_c^1, \dots, \tilde{\ve u}_c^9$};
  \node[below left] at (A) {$\ve w_p$};
  \node at (2.2,-0.75) {$N = 5$};
  \end{scope}
\end{tikzpicture}
\caption{Degrees of freedom of the active flux space $V$ on a triangle for $N = 2$ (top left), $N = 3$ (top right),
$N = 4$ (bottom left) and $N = 5$ (bottom right): point values $\ve w_p$ in the Gauss-Lobatto points of the three edges
(dots), which are shared with the neighbour elements, the cell average $\bar{\ve u}_c$ (square) and, for $N \ge 3$,
the $\halb N (N-1) - 1$ higher moments $\tilde{\ve u}_c^m$ of the element, that is $2$, $5$ and $9$ moments for $N = 3$,
$4$ and $5$.}
\label{fig:dof}
\end{figure}

In every triangle $\omega_c$, the numerical solution at time $t^n$ belongs to the space of
\cite{AbgrallLiuOeffner2025},
\begin{equation}
  V = \PN{N} + b\, \PN{N-2}, \qquad \dim V = N_V = 3N + \halb N (N-1),
  \label{eq:V}
\end{equation}
which contains all polynomials of degree $N$ and, in addition, $N-1$ polynomials of degree $N+1$ that vanish on the
boundary of the reference triangle. On each edge its trace has degree at most $N$ in the edge parameter.
For $N = 2$ the space $V$ consists of the quadratic polynomials and the cubic bubble, which is the space of the
third order scheme of \cite{AbgrallLinLiu2025}. The degrees of freedom are
\begin{itemize}
  \item the point values $\ve w_p$ in the $N_p=3N$ points of the boundary of the triangle that are the images of the
        Gauss-Lobatto nodes $s_j$ on its three edges, that is the three vertices and $N-1$ points in the interior of
        every edge; the point values are shared by all triangles that contain the point $p$, so that the numerical
        solution is globally continuous;
  \item the $N_m = \halb N (N-1)$ moments of every triangle
        \begin{equation}
          \tilde{\ve u}_c^m = \frac{1}{|\omega_c|} \int \limits_{\omega_c} \psi_m\, \ve u \dd \ve x = 2 \int \limits_{T_E} \psi_m(\bxi)\,
          \ve u \dd \bxi, \qquad m = 0, \dots, N_m - 1,
          \label{eq:moments}
        \end{equation}
        where the test functions $\psi_m$ form a basis of $\PN{N-2}$ on the reference triangle. The second equality
        in \eqref{eq:moments} holds for affine elements. The physical normalization on a curved element is given
        in Section~\ref{sec:curved}.
\end{itemize}
The test functions are obtained from the monomials $1, \xi, \eta, \xi^2, \xi \eta, \eta^2, \dots$, ordered by their
degree, by the Gram-Schmidt process with the $L^2$ scalar product on $T_E$ without normalization; they are therefore
mutually orthogonal, and the first one is $\psi_0 = 1$, so that
\begin{equation}
  \tilde{\ve u}_c^0 = \bar{\ve u}_c = \frac{1}{|\omega_c|} \int \limits_{\omega_c} \ve u \dd \ve x
  \label{eq:average}
\end{equation}
is the cell average, which is thus always kept as a degree of freedom of its own, and all higher moments are taken
against functions of zero reference mean. For $N = 2$ the cell average is the only moment; for $N = 3$ the two additional test
functions are
\begin{equation}
  \psi_1 = \xi - \frac{1}{3}, \qquad \psi_2 = \eta + \halb\, \xi - \halb.
  \label{eq:psi3}
\end{equation}
The moments against the monomials of degree $N-2$ in the barycentric coordinates used in \cite{AbgrallLiuOeffner2025}
span the same space of linear forms, hence the unisolvence of the point values and of the moments \eqref{eq:moments} on
$V$ follows from Lemma 2.1 of that reference. Figure~\ref{fig:dof} shows the degrees of freedom for $N = 2$ to $N = 5$.

\subsection{Basis functions and the active flux polynomial}

Let $\sigma = 1, \dots, N_p$ be the local number of the boundary points of a triangle, $\bxi_\sigma$ their positions in
the reference triangle and $p = p(c,\sigma)$ the global number of the point with the local number $\sigma$ in $\omega_c$. The
basis of $V$ that is dual to the degrees of freedom consists of the functions $\phi_\sigma$ and $\tilde{\phi}_m$ with
\begin{equation}
  \phi_\sigma(\bxi_{\sigma'}) = \delta_{\sigma \sigma'}, \qquad 
  2 \int \limits_{T_E} \psi_m\, \phi_\sigma \dd \bxi = 0, \qquad 
  \tilde{\phi}_m(\bxi_\sigma) = 0,  \qquad 
  2 \int \limits_{T_E} \psi_{m'}\, \tilde{\phi}_m \dd \bxi = \delta_{m m'},
  \label{eq:dual}
\end{equation}
and the active flux polynomial of the element $\omega_c$ at time $t^n$ is
\begin{equation}
  \ve u_c(\bxi) = \sum_{\sigma =1}^{3N} \phi_\sigma(\bxi)\;\ve w_{p(c,\sigma)} + \sum_{m=0}^{N_m-1} \tilde{\ve u}_c^m \; \tilde{\phi}_m(\bxi).
  \label{eq:afrep}
\end{equation}
The functions $\tilde{\phi}_m$ vanish on the boundary of the triangle and therefore belong to $b\, \PN{N-2}$; the function
$\bar{\phi} = \tilde{\phi}_0$ of the cell average has unit mean and vanishing higher moments, while all other basis
functions have zero mean. The basis functions are the same in reference coordinates for every affine element, since they are defined on the reference
triangle. For $N = 2$ they read, with the vertices $\sigma = 1, 2, 3$ and the midpoints $\sigma = 4, 5, 6$ of the edges
between the vertices $(1,2)$, $(2,3)$ and $(3,1)$,
\begin{eqnarray}
  \phi_i & = & \lambda_i\, (2 \lambda_i - 1), \qquad i = 1, 2, 3, \nonumber \\
  \phi_4 & = & 4 \lambda_1 \lambda_2 - 20\, b, \qquad \phi_5 = 4 \lambda_2 \lambda_3 - 20\, b, \qquad
  \phi_6 = 4 \lambda_3 \lambda_1 - 20\, b, \nonumber \\
  \bar{\phi} & = & 60\, b,
  \label{eq:basis2}
\end{eqnarray}
which is the basis of \cite{AbgrallLinLiu2025}; also for $N = 3$ one obtains $\bar{\phi} = 60\, b$. For general $N$ the
basis is computed once by inverting the matrix of the degrees of freedom applied to a basis of $V$. 

The initial data are the point values $\ve w_p = \ve u_0(\ve x_p)$ of the initial datum $\ve u_0(\ve x)$ and its moments
\eqref{eq:moments}, computed with a Gaussian quadrature rule of sufficient accuracy on the triangle, see \cite{stroud}.

\section{The local space-time predictor}
\label{sec:pred}
In this section, we describe the predictor step of our method. In this step, we do not use any limiter, a bit in the spirit of the MUSCL-Hancock algorithm. The limiting will be used in the corrector step, see Section~\ref{sec:limiter}.
With the affine mapping \eqref{eq:map} and the reference time, the conservation law \eqref{eq:cl} reads in the
reference element
\begin{equation}
  \partial_\tau \ve u + \partial_\xi \ve f^* + \partial_\eta \ve g^* = 0, \qquad
  \ve f^* = \dt\, (\xi_x\, \ve f_1 + \xi_y\, \ve f_2), \qquad \ve g^* = \dt\, (\eta_x\, \ve f_1 + \eta_y\, \ve f_2).
  \label{eq:clref}
\end{equation}
In every element the solution of \eqref{eq:cl} in the space-time element $\omega_c \times [t^n, t^{n+1}]$ is approximated
by the predictor
\begin{equation}
 \ve q_c(\bxi, \tau) = \sum_{\balpha}\theta_{ \balpha}(\bxi, \tau)\, \hat{\ve q}_c^{\, \balpha}, \qquad 
  \theta_{\balpha}(\bxi, \tau) = \chi_k(\bxi)\, \ell_j(\tau), \qquad \balpha = (k,j), 
  \label{eq:qrep}
\end{equation}
with $k = 1, \ldots, N_V$, $j = 0, \ldots, N$ and whose space-time basis functions $\theta_{\balpha}$, which are also the test functions, are the products of a basis $\chi_k$
of the spatial active flux space $V$ with the Lagrange polynomials $\ell_j$ of degree $N$ through $N+1$ nodes in
time. This is the local space-time Galerkin predictor of the $P_NP_M$ schemes
\cite{DumbserEnauxToro2008,DumbserBalsaraToroMunz2008}. The active flux polynomial \eqref{eq:afrep} supplies the
initial datum in its full enriched space. The discontinuous Galerkin formulation imposes this datum through the
initial-time term in \eqref{eq:predweak}. As in \cite{DumbserBalsaraToroMunz2008} the basis is nodal: the $\chi_k$ are the Lagrange functions of $N_V$
nodes $\bxi_k$ of the reference triangle, which are specified in \ref{sec:predfac}, so that the degree of freedom
$\hat{\ve q}_c^{\,\balpha}$ is the value of $\ve q_c$ in the space-time node $\balpha=(\bxi_k, \tau_j)$, and the fluxes are represented
in the same basis by their values in the nodes,
\begin{equation}
  \ve f^*_h = \sum_{\balpha}\theta_{\balpha}\, \ve f^*(\hat{\ve q}_c^{\,\balpha}), \qquad \ve g^*_h = \sum_{\balpha}\theta_\balpha\, \ve g^*(\hat{\ve q}_c^{\,\balpha}),
  \label{eq:frep}
\end{equation}
so that the nonlinear fluxes are only evaluated in the nodes and no quadrature of the fluxes is needed. The active
flux polynomial \eqref{eq:afrep}, which is the initial datum of the predictor, belongs to $V$ and is therefore
represented exactly by its nodal values,
\begin{equation}
  \ve u_c(\bxi) = \sum_k 
\chi_k(\bxi)\,\hat{\ve u}_c^{\,k} , \qquad
  \hat{\ve u}_c^{\,k} = \ve u_c(\bxi_k) = \sum_\sigma\phi_\sigma(\bxi_k)\, \ve w_{p(c,\sigma)} + \sum_m\tilde{\phi}_m(\bxi_k)\, \tilde{\ve u}_c^m.
  \label{eq:nodal}
\end{equation}
The predictor solves \eqref{eq:clref} weak in time and strong in space: \eqref{eq:clref} is multiplied by the test
functions $\theta_\balpha$, integrated over $T_E \times [0,1]$ and by parts only in time, with the active flux polynomial as
initial datum,
\begin{equation}
  \int \limits_{T_E} \theta_\balpha(\bxi, 1)\, \ve q_c(\bxi, 1) \dd \bxi
  - \int \limits_0^1 \!\! \int \limits_{T_E} \partial_\tau \theta_\balpha\, \ve q_c \dd \bxi \dd \tau
  + \int \limits_0^1 \!\! \int \limits_{T_E} \theta_\balpha \left( \partial_\xi \ve f^*_h + \partial_\eta \ve g^*_h \right)
  \dd \bxi \dd \tau  
  = \int \limits_{T_E} \theta_\balpha(\bxi, 0)\, \ve u_c(\bxi) \dd \bxi .
  \label{eq:predweak}
\end{equation}
With \eqref{eq:qrep}--\eqref{eq:nodal} this is a nonlinear system for the degrees of freedom of the predictor, which is
solved by the Picard iteration of \cite{DumbserEnauxToro2008,DumbserBalsaraToroMunz2008}, whose convergence was shown in \cite{Frontiers2020},
\begin{equation}
    \mathbf{K}^1\hat{\ve q}_c^{(r+1)}=\mathbf{F}^0\hat{\ve u}_c-\mathbf{K}^\xi \mathbf{f}^*\big (\hat{\ve q}_c^{(r)}\big )-\mathbf{K}^\eta \mathbf{g}^*\big (\hat{\ve q}_c^{(r)}\big ) \qquad r = 0, \dots, N,
    \label{eq:picard}
\end{equation}
where $\hat{\ve q}_c^{(r)}$ is the space-time vector of components $\hat{\ve q}_c^{\,\balpha,(r)}$ at Picard iteration $r$ 
and the matrices,
setting $\balpha=(k,j)$ and $\bbeta=(m,n)$, are
\begin{equation}
\begin{array}{lll}
  K^1_{\balpha\bbeta}  = F^1_{\balpha\bbeta} - K^\tau_{\balpha\bbeta},& 
  F^1_{\balpha\bbeta} = \int \limits_{T_E} \theta_{\balpha}(\bxi, 1)\, \theta_{\bbeta}(\bxi, 1) \dd \bxi,&
  K^\tau_{\balpha\bbeta} = \int \limits_0^1 \!\! \int \limits_{T_E} \partial_\tau \theta_{\balpha}\, \theta_{\bbeta} \dd \bxi \dd \tau, \\
  F^0_{\balpha m}  =  \int \limits_{T_E} \theta_{\balpha}(\bxi, 0)\, \chi_m(\bxi) \dd \bxi,& 
  K^\xi_{\balpha\bbeta} = \int \limits_0^1 \!\! \int \limits_{T_E} \theta_{\balpha}\, \partial_\xi \theta_{\bbeta} \dd \bxi \dd \tau, &
  K^\eta_{\balpha\bbeta} = \int \limits_0^1 \!\! \int \limits_{T_E} \theta_{\balpha}\, \partial_\eta \theta_{\bbeta} \dd \bxi \dd \tau.
  \label{eq:predmat}
\end{array}
\end{equation}

They are computed once and for all on the reference element and are the same in every element, since the metric of the element
is contained in the fluxes $\ve f^*$ and $\ve g^*$. The initial guess is $\hat{\ve q}_c^{\,\balpha,(0)} = \hat{\ve u}_c^{\,k}$
for $\balpha = (k,j)$, which is constant in time, and the nodal fluxes \eqref{eq:frep} are evaluated once more with the final
iterate.

In \ref{sec:predfac} we show that the system \eqref{eq:picard} can be solved very efficiently thanks to the chosen tensor product structure of the space-time basis functions.

\section{The corrector}
\label{sec:corr}

\subsection{Corner normals and weights}

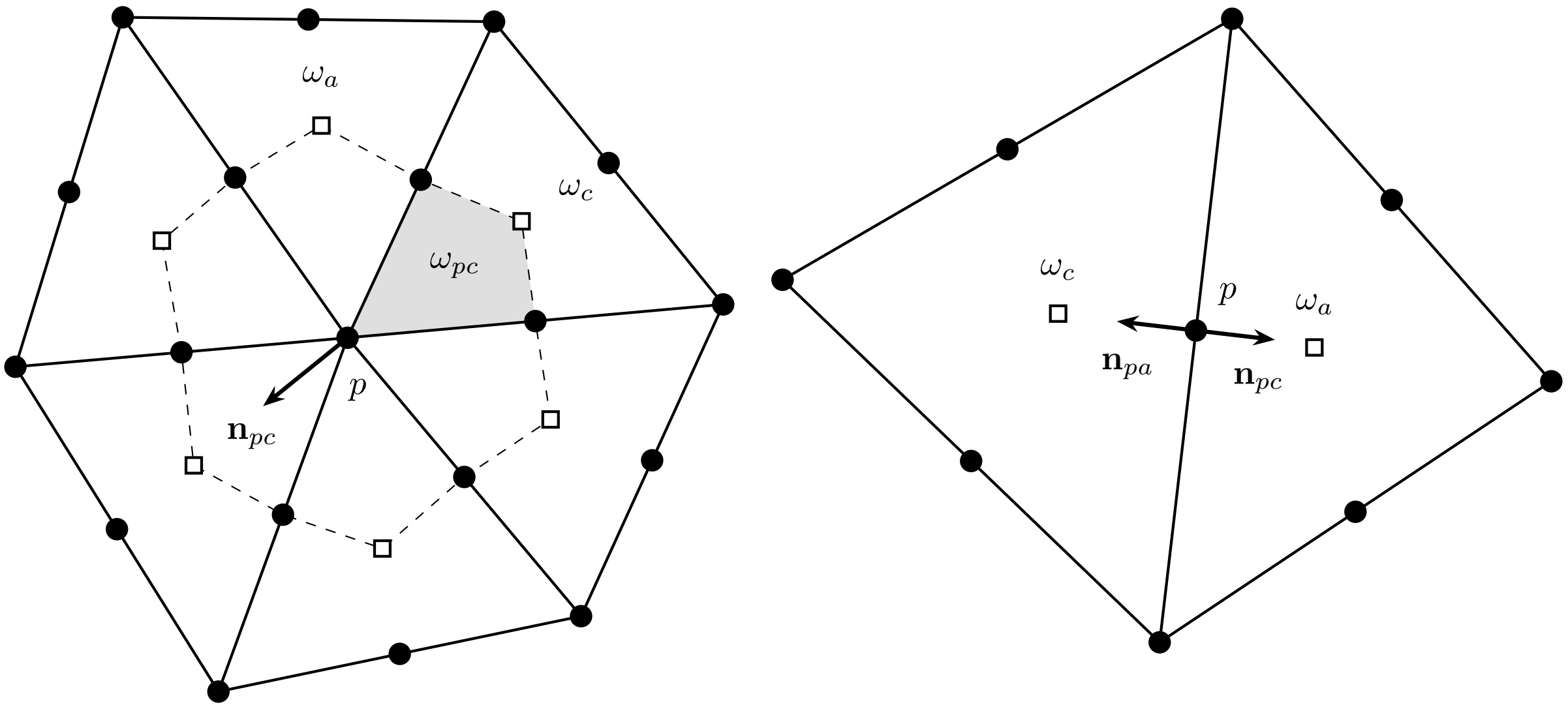
\begin{figure}[!htbp]
\centering
\begin{tikzpicture}[scale=1.47,>={Stealth[length=2.2mm]}]
  \coordinate (P) at (0,0);
  \coordinate (R1) at (2.59,0.23); \coordinate (R2) at (1.01,2.18); \coordinate (R3) at (-1.55,2.21);
  \coordinate (R4) at (-2.29,-0.20); \coordinate (R5) at (-0.89,-2.44); \coordinate (R6) at (1.61,-1.92);
  \fill[gray!25] (P) -- ($(P)!0.5!(R1)$) -- (barycentric cs:P=1,R1=1,R2=1) -- ($(P)!0.5!(R2)$) -- cycle;
  \draw[thick] (R1) -- (R2) -- (R3) -- (R4) -- (R5) -- (R6) -- cycle;
  \foreach \R in {R1,R2,R3,R4,R5,R6} { \draw[thick] (P) -- (\R); }
  \draw[dashed] ($(P)!0.5!(R1)$) -- (barycentric cs:P=1,R1=1,R2=1) -- ($(P)!0.5!(R2)$) -- (barycentric cs:P=1,R2=1,R3=1)
     -- ($(P)!0.5!(R3)$) -- (barycentric cs:P=1,R3=1,R4=1) -- ($(P)!0.5!(R4)$) -- (barycentric cs:P=1,R4=1,R5=1)
     -- ($(P)!0.5!(R5)$) -- (barycentric cs:P=1,R5=1,R6=1) -- ($(P)!0.5!(R6)$) -- (barycentric cs:P=1,R6=1,R1=1) -- cycle;
  \draw[->,very thick] (P) -- ++(-0.583,-0.472);
  \fill (P) circle (2.2pt);
  \foreach \Ra/\Rb in {R1/R2,R2/R3,R3/R4,R4/R5,R5/R6,R6/R1} {
    \fill (\Ra) circle (2.2pt); \fill ($(P)!0.5!(\Ra)$) circle (2.2pt); \fill ($(\Ra)!0.5!(\Rb)$) circle (2.2pt);
    \node[draw,thick,fill=white,inner sep=0pt,minimum size=4.5pt] at (barycentric cs:P=1,\Ra=1,\Rb=1) {}; }
  \node at (0.07,-0.36) {$p$};
  \node at (1.58,1.02) {$\omega_c$};
  \node at (-0.18,1.80) {$\omega_a$};
  \node at (0.74,0.50) {$\omega_{pc}$};
  \node at (-0.66,-0.68) {$\ve n_{pc}$};
  \begin{scope}[xshift=5.6cm]
  \coordinate (A) at (0,-2.1); \coordinate (B) at (0.5,2.2); \coordinate (L) at (-2.6,0.4); \coordinate (R) at (2.7,-0.3);
  \draw[thick] (A) -- (B) -- (L) -- cycle;
  \draw[thick] (A) -- (R) -- (B);
  \foreach \Q in {A,B,L,R} { \fill (\Q) circle (2.2pt); }
  \foreach \Qa/\Qb in {A/L,B/L,A/R,B/R} { \fill ($(\Qa)!0.5!(\Qb)$) circle (2.2pt); }
  \coordinate (M) at ($(A)!0.5!(B)$);
  \fill (M) circle (2.2pt);
  \draw[->,very thick] (M) -- ++(0.546,-0.064);
  \draw[->,very thick] (M) -- ++(-0.546,0.064);
  \node[draw,thick,fill=white,inner sep=0pt,minimum size=4.5pt] at (barycentric cs:A=1,B=1,L=1) {};
  \node[draw,thick,fill=white,inner sep=0pt,minimum size=4.5pt] at (barycentric cs:A=1,B=1,R=1) {};
  \node at (0.47,0.30) {$p$};
  \node at (-0.70,0.47) {$\omega_c$};
  \node at (1.07,0.23) {$\omega_a$};
  \node at (0.68,-0.30) {$\ve n_{pc}$};
  \node at (-0.22,-0.20) {$\ve n_{pa}$};
  \end{scope}
\end{tikzpicture}
\caption{Left: a vertex $p$ of the mesh with the triangles of $\mathcal{C}_p$, the median dual cell $\omega_p$ (dashed),
the corner volume $\omega_{pc}$ of the element $\omega_c$ (shaded) and the unit corner normal $\ve n_{pc}$ of $\omega_c$ in $p$
\eqref{eq:corner}, which has the direction of the sum of the two half normals of the edges of $\omega_c$ that meet in $p$ and
points out of $\omega_c$ through $p$. Right: a point $p$ in the interior of an edge with its two elements $\omega_c$ and $\omega_a$,
for which the corner normals are the unit normals of the edge pointing out of the respective element. The symbols
show the degrees of freedom for $N = 2$ as in Figure~\ref{fig:dof}: the point values in the vertices and in the edge
midpoints (dots) and the cell averages, drawn in the barycenters of the elements (squares).}
\label{fig:corner}
\end{figure}

Let $\mathcal{C}_p$ be the set of the triangles that contain the point $p$, which consists of two triangles if $p$ lies
in the interior of an edge and of all triangles around $p$ if $p$ is a vertex of the mesh. For every $c \in \mathcal{C}_p$
we use the corner normal of \cite{DespresMazeran2005,Maire2007}, see also \cite{AbgrallDumbserMaire2025}:\begin{itemize}
    \item  if $p$ is a
vertex of $\omega_c$, and $e^-$ and $e^+$ are the two edges of $\omega_c$ that meet in $p$, with their lengths $|e^\mp|$ and their
unit normal vectors $\ve n_{e^\mp}$ pointing out of $\omega_c$, then
\begin{equation}
  l_{pc}\, \ve n_{pc} = \halb\, |e^-|\, \ve n_{e^-} + \halb\, |e^+|\, \ve n_{e^+}, \qquad |\ve n_{pc}| = 1,
  \label{eq:corner}
\end{equation}
which for a triangle is half of the scaled inward normal of the edge opposite to $p$; 
\item if $p$ lies in the interior of an
edge $e$ of $\omega_c$, both half normals in \eqref{eq:corner} belong to this edge and $\ve n_{pc} = \ve n_e$ is the unit
normal of the edge pointing out of $\omega_c$, with $l_{pc} = |e|$ (Figure~\ref{fig:corner}).
\end{itemize}
The corner normals around a
point of the interior of the domain sum up to zero,
\begin{equation}
  \sum \limits_{c \in \mathcal{C}_p} l_{pc}\, \ve n_{pc} = 0,
  \label{eq:closure}
\end{equation}
which for an edge point is the statement that the two normals seen from the left and from the right element are
opposite to each other, as the two normals $+1$ and $-1$ at a cell interface in one space dimension. We furthermore
define the two sets of weights
\begin{equation}
  \alpha_{pc} = \frac{|\omega_{pc}|}{|\omega_p|}, \qquad \beta_{pc} = \frac{l_{pc}}{\sum \limits_{a \in \mathcal{C}_p} l_{pa}},
  \qquad \sum \limits_{c \in \mathcal{C}_p} \alpha_{pc} = \sum \limits_{c \in \mathcal{C}_p} \beta_{pc} = 1,
  \label{eq:weights}
\end{equation}
where $|\omega_{pc}| = |\omega_c|/3$ is the corner volume of $\omega_c$, that is the part of the median dual cell of $p$ that lies
in $\omega_c$, and $|\omega_p| = \sum \limits_{c \in \mathcal{C}_p} |\omega_{pc}|$; hence $\alpha_{pc} = |\omega_c| / \sum \limits_{a \in
\mathcal{C}_p} |\omega_a|$, which we also use for the points in the interior of an edge. For an edge point $\beta_{pc} = \halb$
for both elements.

\subsection{Update of the point values}
\label{sec:pv}

The point values are evolved with the quasi-linear form \eqref{eq:ql}, in which the predictor of every element around
the point enters with its full Cartesian gradient. For the point $p$ and the time $t = t^n + \tau \dt$ of the time step let
\begin{equation}
  \ve q_c = \ve q_c(\ve x_p, t), \qquad \ve A_c = \ve A(\ve q_c), \qquad c \in \mathcal{C}_p,
  \label{eq:traces}
\end{equation}
be the traces of the predictors and the vectors of the Jacobians \eqref{eq:jac} evaluated at these points. Every
update of the point values of this paper is obtained by solving an ordinary differential equation (ODE) for the point value,
\begin{equation}
  \frac{\dd}{\dd t}\, \ve V_p + \ve r_p(t) = 0,
  \label{eq:pvode}
\end{equation}
whose spatial residual $\ve r_p$ depends on the geometry and on the predictor states and their derivatives and where the vector $\ve V_p$ can be either the vector of conservative variables,
i.e.\ $\ve V_p = \ve w_p$, or the vector of primitive variables. This freedom is a particular feature of the active flux method since the point value evolution does not necessarily have to be carried out in conservative form, see \cite{Abgrall2023} for a formal justification. 
We use three spatial updates with the time discretization of Section~\ref{sec:pvtime}.
The first, \eqref{eq:split}, distributes the Cartesian Jacobians using corner areas and normals.
It requires neither a regularization parameter nor the inversion of a state-dependent nodal matrix.
The second, \eqref{eq:alN}, applies the normalized positive-part N-matrices of
\cite{AbgrallLinLiu2025} to the element residuals. The third, Section~\ref{sec:pvsid}, splits the transport from the acoustics of the Euler equations.

\subsubsection{Splitting of the Jacobians along the corner normals}
\label{sec:pvsplit}

We define the nodal vector of Jacobians and the nodal dissipation matrix as the weighted means
\begin{equation}
  \bar{\ve A}_p = \frac{1}{|\omega_p|} \sum \limits_{c \in \mathcal{C}_p} |\omega_{pc}|\, \ve A_c, \qquad
  \widetilde{|\ve A|}_p = \frac{1}{|\omega_p|} \sum \limits_{c \in \mathcal{C}_p} |\omega_{pc}|\, \bigl| \ve A_c \cdot \ve n_{pc} \bigr|,
  \label{eq:Ap}
\end{equation}
that is the mean of the Jacobians, not the Jacobian of a mean state, and the mean of the absolute values \eqref{eq:absA}
of the Jacobians of every element in the direction of its own corner normal, for which the eigenstructure is computed
in every element $c \in \mathcal{C}_p$ with the state $\ve q_c$ and the normal $\ve n_{pc}$.  The vector of Jacobians is
then split among the elements around $p$, for the two space directions $d = 1, 2$, as
\begin{subequations}\label{eq:split}
\begin{equation}\label{eq:split:1}
  \ve A^{\rm up}_{pc} = \frac{|\omega_{pc}|}{|\omega_p|}\, \bar{\ve A}_p + \frac{l_{pc}}{\sum \limits_{a \in \mathcal{C}_p} l_{pa}}\,
  \widetilde{|\ve A|}_p\, \ve n_{pc}= \bigl( \ve A_{pc,1}^{\rm up}, \ve A_{pc,2}^{\rm up} \bigr)
  \end{equation}
  with
  \begin{equation}\ve A^{\rm up}_{pc,d} = \frac{|\omega_{pc}|}{|\omega_p|}\, \bar{\ve A}_{p,d} + \frac{l_{pc}}{\sum \limits_{a \in \mathcal{C}_p} l_{pa}}\,
  \widetilde{|\ve A|}_p\, n_{pc,d}.
  \label{eq:split:2}
\end{equation}
\end{subequations}
The equation of the point value reads
\begin{equation}
  \frac{\dd}{\dd t}\, \ve w_p + \sum \limits_{c \in \mathcal{C}_p} \ve A^{\rm up}_{pc} \cdot \nabla \ve q_c(\ve x_p, t) = 0,
  \label{eq:pveq}
\end{equation}
that is \eqref{eq:pvode} with $\ve V_p = \ve w_p$ and $\ve r_p = \sum \limits_{c \in \mathcal{C}_p} \ve A^{\rm up}_{pc} \cdot \nabla \ve q_c$.
Equations \eqref{eq:split} and \eqref{eq:pveq} are the default point value update of the ADER-AF scheme of this paper.
The split weights the mean Jacobian by the corner area and adds dissipation in the corner-normal direction.
At an edge point it reproduces the one-dimensional characteristic split for two elements of equal area.
For unequal areas it is upwind-biased. For example, for scalar advection of speed $a>0$ normal to an edge,
the downwind derivative has coefficient $(|\omega_R|/(|\omega_L|+|\omega_R|)-1/2)a$.
The splitting \eqref{eq:split} has the following properties.
\begin{itemize}
  \item \emph{Consistency.} Since the same matrix $\widetilde{|\ve A|}_p$ multiplies all corner normals of the point, the relation \eqref{eq:closure} yields
        \begin{equation}
          \sum \limits_{c \in \mathcal{C}_p} \ve A^{\rm up}_{pc} = \bar{\ve A}_p + \widetilde{|\ve A|}_p\, \frac{\sum \limits_{c \in \mathcal{C}_p} l_{pc}\, \ve n_{pc}}
          {\sum \limits_{c \in \mathcal{C}_p} l_{pc}} = \bar{\ve A}_p,
          \label{eq:cons}
        \end{equation}
        so that \eqref{eq:pveq} reduces to $\dd \ve w_p / \dd t + \bar{\ve A}_p \cdot \nabla \ve q = 0$ if all elements have the same
        gradient in $p$. 
        Neither the inverse of a Jacobian nor a sign matrix is needed, and a flow that is parallel to
        an edge is not a special case.
  \item \emph{Edge points.} For a point in the interior of an edge between the left element $\omega_L$ and the right
        element $\omega_R$, with the unit normal $\ve n$ of the edge pointing from $\omega_L$ to $\omega_R$,
        \eqref{eq:split}--\eqref{eq:pveq} become
        \begin{eqnarray}
          && \frac{\dd}{\dd t}\, \ve w_p + \ve A^+ \cdot \nabla \ve q_L + \ve A^- \cdot \nabla \ve q_R = 0, \nonumber \\
          && \ve A^+ = \frac{|\omega_L|}{|\omega_L| + |\omega_R|}\, \bar{\ve A}_p + \halb\, |\ve A_n|\, \ve n, \quad
             \ve A^- = \frac{|\omega_R|}{|\omega_L| + |\omega_R|}\, \bar{\ve A}_p - \halb\, |\ve A_n|\, \ve n,
          \label{eq:edge}
        \end{eqnarray}
        with the means \eqref{eq:Ap} of the two elements,
        \begin{equation}
          \bar{\ve A}_p = \frac{|\omega_L|\, \ve A(\ve q_L) + |\omega_R|\, \ve A(\ve q_R)}{|\omega_L| + |\omega_R|}, \quad
          |\ve A_n| = \frac{|\omega_L|\, |\ve A_n(\ve q_L, \ve n)| + |\omega_R|\, |\ve A_n(\ve q_R, \ve n)|}{|\omega_L| + |\omega_R|} .
          \label{eq:edgemeans}
        \end{equation}
  		\item \emph{One-dimensional case.} With $\ve n = 1$ and for two elements of equal size equation \eqref{eq:edge} is the point value equation of the semi-discrete
        active flux scheme of \cite{Abgrall2023} and the matrices $\ve A^\pm$ 
        in \eqref{eq:edge} are those of the DOT solver \cite{DumbserToro2011}, with the path integral evaluated by the trapezoidal rule. 
		For a one-dimensional linear system with constant coefficients and an invertible Jacobian,  
		the first split coincides with the non-regularized version ($\varepsilon_c = 0$) of the second split given below.        
        \end{itemize}

\subsubsection{The nodal update of Abgrall, Lin and Liu in the ADER framework}
\label{sec:pval}

As an alternative to \eqref{eq:split} we
give the complete nodal update of \cite{AbgrallLinLiu2025,AbgrallLiu2026} in the present notation. In these references
the Jacobians are evaluated in the point value itself. In a time step of the ADER scheme the point value is the
unknown, and we use instead, as in \eqref{eq:Ap}, for every element its own trace $\ve q_c$ of the predictor and the
Jacobians $\ve A_c = \ve A(\ve q_c)$ of \eqref{eq:traces}. For every
element $c \in \mathcal{C}_p$ the Jacobian in the direction of the corner normal, scaled with its length, and its
positive part are
\begin{equation}
  \ve K_{pc} = l_{pc}\, \ve A_c \cdot \ve n_{pc} = l_{pc}\, \ve R\, \boldsymbol{\Lambda}\, \ve R^{-1}, \qquad
  \ve K_{pc}^+ = \ve R\, \boldsymbol{\Lambda}^+ \ve R^{-1}, \qquad
  \boldsymbol{\Lambda}^+ = \mathrm{diag} \bigl( \max(l_{pc}\, \lambda_k, 0) \bigr),
  \label{eq:alK}
\end{equation}
with the eigenvectors and eigenvalues \eqref{eq:absA} for the state $\ve q_c$ and the normal $\ve n_{pc}$, which are the
same as those needed for $| \ve A_c \cdot \ve n_{pc} |$ in \eqref{eq:Ap}. The
vector $l_{pc}\, \ve n_{pc}$ of \eqref{eq:corner} is one half of the scaled normal of
\cite{AbgrallLinLiu2025,AbgrallLiu2026}, which for a vertex is the inward normal of the opposite edge and for a point
in the interior of an edge the outward normal of this edge; this common scaling cancels in the unregularized normalization. The normalized splitting is
\begin{equation}
  \ve N_p = \biggl( \sum \limits_{a \in \mathcal{C}_p} \ve K_{pa}^+ \biggr)^{-1}, \qquad
  \ve A^{\rm up}_{pc} = \ve N_p\, \ve K_{pc}^+\, \ve A_c,
  \label{eq:alN}
\end{equation}
so that the equation of the point value in the ADER framework reads
\begin{equation}
  \frac{\dd}{\dd t}\, \ve w_p + \sum \limits_{c \in \mathcal{C}_p} \ve N_p\, \ve K_{pc}^+\, \ve A_c \cdot \nabla \ve q_c(\ve x_p, t) = 0,
  \label{eq:alode}
\end{equation}
that is \eqref{eq:pvode} with $\ve V_p = \ve w_p$ and $\ve r_p = \sum \limits_{c \in \mathcal{C}_p} \ve N_p\, \ve K_{pc}^+\,
\ve A_c \cdot \nabla \ve q_c$, which is discretized in time as in Section~\ref{sec:pvtime}. Since $\sum \limits_{c \in \mathcal{C}_p} \ve N_p\, \ve K_{pc}^+$ is the unit matrix,
\eqref{eq:alode} takes a matrix-weighted mean of the residuals $\ve A_c \cdot \nabla \ve q_c$ of the elements around the
point, and it reduces to $\dd \ve w_p / \dd t + \ve A \cdot \nabla \ve q = 0$ if all elements have the same state and the
same gradient in $p$, as \eqref{eq:cons}.
For Euler flow the sum of the positive parts can be singular. In the second update we add
$\varepsilon_c\ve I$ to each positive part before forming its sum and inverse,
\begin{equation}
  \ve K_{pc}^{+} = \ve R \left( \boldsymbol{\Lambda}^+ + \varepsilon_c\, \ve I \right) \ve R^{-1}, \qquad
  \varepsilon_c = \halb\, |\omega_c|,
  \label{eq:aleps}
\end{equation}
with the unit matrix $\ve I$, in both formulas of \eqref{eq:alN}. The sum of the matrices $\ve N_p\, \ve K_{pc}^+$ over
the elements around the point remains the unit matrix. A similar regularization, with $\varepsilon\, \ve I$ added to the sign matrices of the normal Jacobians, is used in
\cite{AbgrallLiu2026}, equation (19).

The differences to \eqref{eq:split} are the following:
\begin{itemize}
  \item Both updates evaluate the absolute normal Jacobian in each incident cell at each predictor time node.
        The first uses these matrices directly in \eqref{eq:split}. The second also constructs the regularized
        $\ve K_{pc}^+$, forms their sum and inverts it to obtain $\ve N_p$ at that point and time node.
  \item Consider the unregularized formula at an edge point with coincident predictor traces and opposite
        corner normals. Then $\ve K_{pa}=-\ve K_{pc}$ and the sum of their positive parts is $|\ve K_{pc}|$.
        For an invertible normal Jacobian, $\ve N_p\ve K_{pc}^+$ has eigenvalues one on the positive
        fields and zero on the negative fields. Each field takes its gradient from its upwind element.
        In \eqref{eq:edge} the complete
        gradient of both elements enters as well, since for two elements of equal area $\ve A^\pm \cdot \nabla \ve q = \halb\, \bar{\ve A}_p \cdot \nabla \ve q
        \pm \halb\, |\ve A_n|\, \partial_n \ve q$ with $\partial_n = \ve n \cdot \nabla$: the two gradients are averaged with
        the mean Jacobian, and the upwind part $|\ve A_n|$ acts on the difference of the normal derivatives of the two
        elements only. With the tangent $\ve t$ of the edge and $\nabla = \ve n\, \partial_n + \ve t\, \partial_t$, the normal
        derivative is thus multiplied by $\halb ( \bar{\ve A}_p \cdot \ve n \pm |\ve A_n| )$, which for a linear system is
        $\ve A_n^\pm$ as in \eqref{eq:alN}, and the derivative along the edge by $\halb\, \bar{\ve A}_p \cdot \ve t$ on
        both sides, while \eqref{eq:alN} distributes it with the upwind weights of the normal direction.
  \item At an edge point with coincident traces the unregularized sum is singular when a normal
        characteristic speed vanishes, for example in tangential Euler flow. With equal areas,
        \eqref{eq:aleps} gives each side weight $\tfrac12$ on that characteristic field.
        For unequal traces, invertibility depends on the sum in \eqref{eq:alN}.      
\end{itemize}

\subsubsection{Multidimensional splitting of upwind transport and compatible acoustic derivatives}
\label{sec:pvsid}

The third update uses the Euler variables $\ve V=(S,\ve v,p)$ with $S=p/\rho^\gamma$.
The local conservation of the cell averages follows from the common face flux, so the point
equation can be evolved in these variables, see \cite{Abgrall2023} for a justification. It starts from the smooth
equations,
\begin{eqnarray}
  \frac{\partial S}{\partial t} + \ve v \cdot \nabla S & = & 0, \nonumber \\
  \frac{\partial \ve v}{\partial t} + \left( \ve v \cdot \nabla \right) \ve v + \frac{1}{\rho}\, \nabla p & = & 0, \nonumber \\
  \frac{\partial p}{\partial t} + \ve v \cdot \nabla p + \rho c^2\, \nabla \cdot \ve v & = & 0 .
  \label{eq:qlsplit}
\end{eqnarray}
This is the splitting of the system in the transport along the particle path, which acts on all variables with the
same velocity, and the acoustic part, which couples only the velocity and the pressure through $\nabla p$ and $\nabla
\cdot \ve v$; the entropy is only transported. The idea of treating the acoustic part separately, through the divergence
of the velocity and the gradient of the pressure alone, goes back to the factorizable schemes of Sidilkover
\cite{Sidilkover2002,Sidilkover2025}. Roe \cite{Roe2017} described the separation of advection and acoustics
in active flux schemes for the Euler equations. Barsukow \cite{BarsukowEulerAcoustic2026} combined a nonlinear
advection operator with exact evolution for the locally linearized acoustic equations. This is also what is naturally done in Lagrangian hydrocodes. Here the acoustic derivatives
of the vertices are computed on vertex patches with the dual nabla operator of the compatible discontinuous Galerkin
schemes of \cite{AbgrallDumbserMaire2025}, and those of the points in the interior of the edges by a one-dimensional
upwinding in the normal direction. The update is used at all shared points.

In every time node the predictor $\ve q_c$ of every element is converted to $\ve V$ in its nodes and interpolated in
the active flux space $V$, $\ve V_c = I_V [ \ve V(\ve q_c) ]$, with the pressure $p_c$ and the velocity $\ve v_c$. The coefficients of the
equation of the point $p$ are the density $\rho_p$, the velocity $\ve v_p$, the pressure $p_p$ and the sound speed $c_p =
\sqrt{\gamma\, p_p / \rho_p}$ of the mean of the traces \eqref{eq:traces} with the weights \eqref{eq:weights},
\begin{equation}
  \ve q_p = \sum \limits_{c \in \mathcal{C}_p} \alpha_{pc}\, \ve q_c(\ve x_p, t) .
  \label{eq:splitmeans}
\end{equation}

\paragraph{Transport} The transport term is taken from the upwind side of the particle path through the point,
\begin{equation}
  \left( \ve v \cdot \nabla \ve V \right)_p = \sum \limits_{c \in \mathcal{C}_p} w_{pc}\, \ve v_p \cdot \nabla \ve V_c(\ve x_p, t),
  \label{eq:trueupwind}
\end{equation}
with the weights $w_{pc} = 1 / n_p$ for the $n_p$ elements that contain the points $\ve x_p - \varepsilon\, \ve v_p$ for
sufficiently small $\varepsilon > 0$, and $w_{pc} = 0$ for the other elements. At a vertex these are the elements whose
angle at the vertex contains the direction $- \ve v_p$; at a point in the interior of an edge it is the element on the
upwind side of the edge, and both elements if $\ve v_p$ is parallel to the edge. For $\ve v_p = 0$ the transport term
vanishes.

\paragraph{Acoustics} For every vertex $i$ let $\Omega_i$ be the patch of the elements around $i$, and let $\Phi_a$ be
the nodal functions of the space $V$ on the patch, with the nodes of the predictor of \ref{sec:predfac}: the nodes on
the edges of the elements are shared, so that the functions $\Phi_a$ are continuous on the patch, and the interior nodes
belong to one element. The pressure gradient $\ve G_i$ and the velocity divergence $D_i$ of the patch are the gradient of
$p_c$ and the divergence of $\ve v_c$ in the sense of distributions, with the derivatives inside the elements and the
jumps across the edges between them, projected onto this continuous space,
\begin{eqnarray}
  (M^i \ve G_i)_a & = & \sum \limits_{c \subset \Omega_i} \, \int \limits_{\omega_c} \Phi_a\, \nabla p_c \dd \ve x
     + \sum \limits_{e \in \mathcal{I}_i} \, \int \limits_e \Phi_a\, [p]\, \ve n \dd S, \nonumber \\
  (M^i D_i)_a & = & \sum \limits_{c \subset \Omega_i} \, \int \limits_{\omega_c} \Phi_a\, \nabla \cdot \ve v_c \dd \ve x
     + \sum \limits_{e \in \mathcal{I}_i} \, \int \limits_e \Phi_a\, [\ve v] \cdot \ve n \dd S,
  \label{eq:patchfields}
\end{eqnarray}
with the mass matrix $M^i_{ab} = \int_{\Omega_i} \Phi_a\, \Phi_b \dd \ve x$ of the patch and the set $\mathcal{I}_i$ of
the edges between two elements of the patch, on which $\ve n$ points from the side $-$ to the side $+$ and $[z] = z^+ -
z^-$. This is the dual nabla operator of \cite{AbgrallDumbserMaire2025} in its jump form, which takes its input from the
discontinuous fields of the predictors and returns its output in the continuous space. Through the mass matrix of the
patch the fields depend on the predictors in the whole patch and on their jumps, not only on their derivatives in the
point. The mass matrix depends only on the geometry, its inverse is computed once, and the update remains local and
explicit.

In a vertex $i$ the acoustic terms are the values of the fields of its own patch, $\ve G = \ve G_i(\ve x_i)$ and $D =
D_i(\ve x_i)$. At the points in the interior of an edge between two elements $\omega_L$ and $\omega_R$, with the unit
normal $\ve n$ of the edge pointing from $\omega_L$ to $\omega_R$, the acoustic terms are upwinded in the normal
direction with the acoustic impedance $Z_p = \rho_p\, c_p$,
\begin{equation}
  \ve G = \halb \left( \nabla p_L + \nabla p_R \right) + \frac{Z_p}{2} \left( \nabla \cdot \ve v_L - \nabla \cdot \ve v_R
  \right) \ve n, \qquad
  D = \halb \left( \nabla \cdot \ve v_L + \nabla \cdot \ve v_R \right) + \frac{1}{2 Z_p} \left( \nabla p_L - \nabla p_R
  \right) \cdot \ve n,
  \label{eq:afwalledge}
\end{equation}
with the derivatives of $\ve V_L$ and $\ve V_R$ in the point. We have also tried to use at these points the fields of
the patches of the two vertices of the edge, combined with the barycentric coordinates of the point: for the Gresho
vortex of Section~\ref{sec:gresho} at $M = 10^{-2}$ the kinetic energy then grew in time, and we have no explanation for
this behaviour.

\paragraph{Equation of the point} The residual of the ordinary differential equation \eqref{eq:pvode} of the point in
the variables $\ve V_p = (S, \ve v, p)_p$ is
\begin{equation}
  \ve r_p = \left( \ve v \cdot \nabla \ve V \right)_p + \left( 0, \; \frac{1}{\rho_p}\, \ve G, \; \gamma\, p_p\, D
  \right)^T,
  \label{eq:vsplit}
\end{equation}
and it is discretized in time as in Section~\ref{sec:pvtime}. Neither the eigenvectors of the system, nor the absolute
value or the inverse of a Jacobian matrix, nor a parameter are needed. The entropy of a point changes only by transport,
the acoustic part acts only on the velocity and on the pressure, and in the vertices no dissipation is added to it.

\subsubsection{Discretization in time of the equation of the point values}
\label{sec:pvtime}

We recall that every point update of the ADER active flux method presented in this paper is an ordinary differential equation \eqref{eq:pvode} for the point value,
\begin{equation*}
  \frac{\dd}{\dd t}\, \ve V_p + \ve r_p(t) = 0,
\end{equation*}
and that the three updates of Sections~\ref{sec:pvsplit}--\ref{sec:pvsid} differ only in the vector $\ve V_p$ and in the
residual $\ve r_p$. The equation is solved by a Galerkin method in time with the temporal basis and the temporal matrices
of the predictor. The initial value $\ve V_p^n$ is computed from the stored point value $\ve w_p^n$, and $\ve V_p^n = \ve
w_p^n$ for $\ve V_p = \ve w_p$. With $\ve V_p(\tau) = \sum \limits_l \ell_l(\tau)\, \hat{\ve V}_p^{\,l}$ and the residual in the
time nodes,
\begin{equation}
  \ve r_p^{\,j} = \ve r_p(t^n + \tau_j \dt),
  \label{eq:rp}
\end{equation}
which is evaluated with the traces \eqref{eq:traces} and the gradients \eqref{eq:gradq} of the predictors in the time
node, the discontinuous Galerkin version in time reads
\begin{equation}
  k^1_{jl}\, \hat{\ve V}_p^{\,l} = \ell_j(0)\, \ve V_p^n - \dt\, m^\tau_{jl}\, \ve r_p^{\,l},
  \label{eq:pvDG}
\end{equation}
with the temporal mass matrix $m^\tau_{jl} = \int \limits_0^1 \ell_j(\tau)\, \ell_l(\tau) \dd \tau$ of \eqref{eq:KM},
which is diagonal for the Gauss-Legendre nodes, $m^\tau_{jl} = \omega_j\, \delta_{jl}$, and the solution at the end of
the time step is the initial value minus the time integral of the residual over the
time step, computed with the Gauss-Legendre rule in the time nodes,
\begin{equation}
  \ve V_p^{n+1} = \ve V_p^n - \dt \sum \limits_{j=0}^{N} \omega_j\, \ve r_p^{\,j}
  \approx \ve V_p^n - \dt \int \limits_0^1 \ve r_p(t^n + \tau \dt) \dd \tau .
  \label{eq:pvnewDG}
\end{equation}
Summing \eqref{eq:pvDG} over $j$ and using $\sum \limits_{j=0}^{N} \ell_j(\tau) = 1$, that is $\sum \limits_{j=0}^{N}
\ell_j(0) = 1$, $\sum \limits_{j=0}^{N} k^1_{jl} = \ell_l(1)$ and $\sum \limits_{j=0}^{N} m^\tau_{jl} = \omega_l$, shows
an important property of the discontinuous Galerkin version in time: the new point value \eqref{eq:pvnewDG}, i.e.\ the time
integral of the equation, is identical to the value of the time polynomial at the end of the time step,
\begin{equation}
  \ve V_p^{n+1} = \ve V_p(1) = \ell_l(1)\, \hat{\ve V}_p^{\,l},
  \label{eq:pvendDG}
\end{equation}
which is extrapolated from the Gauss-Legendre nodes inside the time step.

Instead, the continuous Galerkin version in time, with the Gauss-Lobatto nodes $s_j$ in the place of $\tau_j$, reads
\begin{equation}
  \hat{\ve V}_p^{\,0} = \ve V_p^n, \qquad k^\tau_{jl}\, \hat{\ve V}_p^{\,l} = - \dt\, m^\tau_{jl}\, \ve r_p^{\,l}, \quad j = 1,
  \dots, N,
  \label{eq:pvCG}
\end{equation}
and the solution at the end of the time step follows again from the time integral of the residual, now with the
Gauss-Lobatto rule,
\begin{equation}
  \ve V_p^{n+1} = \ve V_p^n - \dt \sum \limits_{j=0}^{N} \zeta_j\, \ve r_p^{\,j} .
  \label{eq:pvnewCG}
\end{equation}
Here the two versions differ in an essential way: in the continuous Galerkin version the value of the time polynomial at
the end of the time step, $\ve V_p(1) = \hat{\ve V}_p^{\,N}$, is in general \emph{not} equal to the new point value
\eqref{eq:pvnewCG}. The test functions $\ell_1, \dots, \ell_N$ vanish at $s_0 = 0$, so that their span does not contain the constant
function and no linear combination of the equations \eqref{eq:pvCG} is the time integral of the equation. 
The new point value of the continuous Galerkin version is therefore always computed with \eqref{eq:pvnewCG} and never taken from the time polynomial. 

Since the residual depends only on the predictor solution and not on the unknowns $\hat{\ve V}_p^{\,l}$, \eqref{eq:pvDG} and
\eqref{eq:pvCG} are linear systems of the size of the temporal basis for every point, also for nonlinear equations. The
conserved variables of the temporal degrees of freedom $\hat{\ve V}_p^{\,l}$ are the point values in the time nodes,
which define the flux \eqref{eq:Fp} of the point, and the conserved variables of $\ve V_p^{n+1}$ are the new point value
$\ve w_p^{n+1}$. The stored point values are thus always the conserved variables.

\subsection{Update of the cell averages and of the higher moments}
\label{sec:mom}

The cell averages are updated in conservation form with the physical flux of the point values on the boundary of the
element; no Riemann solver is needed, since the point values are single valued. The flux of a point is the full physical flux tensor $\ve F = (\ve f_1, \ve f_2)$, evaluated
in the temporal polynomial $\ve w_p(\tau) = \ell_l(\tau)\, \hat{\ve w}_p^{\,l}$ of the point value and integrated over the
time step,
\begin{equation}
  \ve F_p := \sum_{l=0}^{N}\omega_l\,\ve F(\hat{\ve w}_p^{\,l})
          \ \approx\ \int_0^1\ve F(\ve w_p(\tau))\dd\tau,
  \label{eq:Fp}
\end{equation}
with the Gauss-Legendre weights $\omega_l$ of the time nodes of the point values; in the continuous Galerkin version
in time the Gauss-Lobatto weights $\zeta_l$ take the place of $\omega_l$, here and in \eqref{eq:momupd} and
\eqref{eq:dgmom}. The integral
of the flux along an edge is computed with the Gauss-Lobatto rule in the $N+1$ point values of the edge, so that the
update of the cell average reads
\begin{equation}
  \bar{\ve u}_c^{n+1} = \bar{\ve u}_c^n - \frac{\dt}{|\omega_c|}
  \sum_{a\in\mathcal N_c}|\partial\omega_{ac}|\sum_{p\in\partial\omega_{ac}}\zeta_p\,\ve F_p\cdot\ve n_{ac},
  \label{eq:avgupd}
\end{equation}
where $\mathcal{N}_c$ is the set of neighbours of $\omega_c$, $\partial \omega_{ac} =  \omega_{c} \cap \omega_{a}$ the shared edge between $\omega_c$ and its neighbour $\omega_a$
with the length $|\partial \omega_{ac}|$, and $\ve n_{ac}$ the unit normal of this edge pointing from $\omega_c$ to $\omega_a$. The inner sum runs over the $N+1$ points $p$ of
the edge, and $\zeta_p$ is the Gauss-Lobatto weight of the point on the edge. Every edge carries the same flux for its
two elements, so that the scheme is conservative. For $N = 2$ the cell average is the only moment, \eqref{eq:avgupd}
uses the Simpson rule along every edge, and the scheme is complete.

For $N \ge 3$ the higher moments \eqref{eq:moments}, $m = 1, \dots, N_m - 1$, are updated in the same way. Equation
\eqref{eq:cl} is multiplied by the test function $\psi_m$, integrated over the space-time element $\omega_c \times [t^n,
t^{n+1}]$ and by parts in space, with the flux of the point values on the boundary of the element:
\begin{equation}
  \tilde{\ve u}_c^{m,n+1} = \tilde{\ve u}_c^{m,n}
  - \frac{\dt}{|\omega_c|} \sum \limits_{a \in \mathcal{N}_c} \int \limits_0^1 \!\!\! \int \limits_{\partial \omega_{ac}} \psi_m\, \ve F(\ve w) \cdot \ve n_{ac} \dd S \dd \tau
  + \frac{\dt}{|\omega_c|} \int \limits_0^1 \!\! \int \limits_{\omega_c} \nabla \psi_m \cdot \ve F(\ve q_c(\ve x, \tau)) \dd \ve x \dd \tau .
  \label{eq:momweak}
\end{equation}
Since the moments are stored as degrees of freedom, no mass matrix appears in \eqref{eq:momweak} and every moment is
updated explicitly. With the flux \eqref{eq:Fp} on the edges and the nodal fluxes \eqref{eq:frep} of the predictor in
the volume integral, which is transformed to the reference element, the update of the moments reads
\begin{equation}
  \tilde{\ve u}_c^{m,n+1} = \tilde{\ve u}_c^{m,n}
  - \frac{\dt}{|\omega_c|} \sum \limits_{a \in \mathcal{N}_c} |\partial \omega_{ac}| \sum \limits_{p \in \partial \omega_{ac}} \zeta_p\, \psi_m(\bxi_p)\, \ve F_p \cdot \ve n_{ac}
  + 2\, \sum \limits_{j=0}^{N} \omega_j \left( K^\xi_{mk}\, \hat{\ve f}_c^{*kj} + K^\eta_{mk}\, \hat{\ve g}_c^{*kj} \right),
  \label{eq:momupd}
\end{equation}
where $\bxi_p$ is the position of the point $p$ in the reference element of $\omega_c$, and
\begin{equation}
  K^\xi_{mk} = \int \limits_{T_E} \frac{\partial \psi_m}{\partial \xi}\, \chi_k \dd \bxi, \qquad
  K^\eta_{mk} = \int \limits_{T_E} \frac{\partial \psi_m}{\partial \eta}\, \chi_k \dd \bxi
  \label{eq:Kvol}
\end{equation}
are computed once on the reference triangle. The Gauss-Lobatto rule with $N+1$ points is exact for polynomials of
degree $2N-1$ and therefore integrates the product of the test function, which has degree $N-2$, with the interpolant
of degree $N$ of the flux along the edge exactly. For $m = 0$ the test function is $\psi_0 = 1$, the volume term
vanishes, and \eqref{eq:momupd} is the update \eqref{eq:avgupd} of the cell average. The higher moments do not enter
the equation of the cell average, and they see the neighbour elements only through the fluxes of the point values on
the boundary.

\subsection{Time step}

The time step is computed from the eigenvalues of the Jacobians in the point values and in the cell averages,
\begin{equation}
  \dt = C\, \nu_N\, \min_c \frac{h_c}{\max |\lambda|}, \qquad h_c = \frac{4\, |\omega_c|}{|\partial \omega_c|},
  \label{eq:dt}
\end{equation}
with the diameter $h_c$ of the incircle of $\omega_c$, its perimeter $|\partial \omega_c|$, a safety factor $C < 1$ and the maximum over the eigenvalues of
$\ve A_n$ for all directions in the three vertex values, the edge values and the cell average of the element. The
stability limit $\nu_N$ of the scheme on triangular meshes has not yet been determined. The von Neumann analysis of the $P_NP_M$ schemes in
\cite{DumbserBalsaraToroMunz2008} has shown that their stability limit depends on the degree of the test functions and
not on the degree of the predictor; whether this carries over to the present scheme has to be established by a von
Neumann analysis on regular triangular meshes and by numerical experiments. The same holds for the amount of numerical
dissipation that the weights $l_{pc} / \sum \limits_a l_{pa}$ in \eqref{eq:split} provide at the vertices of the mesh, since the consistency
relation \eqref{eq:cons} holds for any common factor in front of the dissipative part and only the limit \eqref{eq:edge}
of two elements fixes this factor.

\section{Summary of the algorithm}
\label{sec:summary}
On straight AF elements one step advances the shared point values and the cell moments in the following order;
the three point updates of Section~\ref{sec:pv} differ only in the vector $\ve V_p$ and in the residual of step 3. The modifications at the boundary of the domain are given after the summary.
\begin{enumerate}
  \item The time step $\dt$ is computed by \eqref{eq:dt}.
  \item For every element the nodal values of the active flux polynomial of $t^n$ in the interior nodes follow from
        \eqref{eq:nodal},
        \[
          \hat{\ve u}_c^{\,k} = \sum_\sigma\phi_\sigma(\bxi_k)\, \ve w_{p(c,\sigma)} + \sum_m\tilde{\phi}_m(\bxi_k)\, \tilde{\ve u}_c^m,
        \]
        and the predictor is obtained with $N+1$ iterations of \eqref{eq:picard} in its factorized form \eqref{eq:picardfac},
        \[
          k^1_{jl}\, \hat{\ve q}_c^{\,kl,(r+1)} = \ell_j(0)\, \hat{\ve u}_c^{\,k}
          - \omega_j \left( D^\xi_{km}\, \ve f^*\bigl( \hat{\ve q}_c^{\,mj,(r)} \bigr) + D^\eta_{km}\, \ve g^*\bigl( \hat{\ve
          q}_c^{\,mj,(r)} \bigr) \right),
        \]
        or with the continuous Galerkin version \eqref{eq:predCG} in time. With the subcell limiter of
        Section~\ref{sec:limiter} the point values and the moments of $t^n$ are the limited ones of
        Section~\ref{sec:limstep}: the predictor starts from the limited polynomial.
  \item For every point the residual $\ve r_p$ of the ordinary differential equation \eqref{eq:pvode} is computed in
        every time node, \eqref{eq:rp}, from the traces and the gradients of the predictors of the surrounding
        elements. The upwinding of the scheme is entirely contained in the computation of this residual, which is given
        by one of the three point updates of Section~\ref{sec:pv}: i) the splitting of the Jacobians along the edge and corner normals, \eqref{eq:pveq} with \eqref{eq:Ap} and \eqref{eq:split}; ii) the nodal update of Abgrall, Lin and Liu,
        \eqref{eq:alode} with \eqref{eq:alN};  iii) the splitting of upwind transport and compatible acoustic derivatives,
        \eqref{eq:vsplit}.
        
        The solution of an ODE for the point values is the same for all three and the combination with an upwind residual makes the present scheme literally an \textit{active flux} method in the sense of Eymann and Roe \cite{EymannRoe2011}: the temporal degrees of freedom
        follow from \eqref{eq:pvDG},
        \[
          k^1_{jl}\, \hat{\ve V}_p^{\,l} = \ell_j(0)\, \ve V_p^n - \dt\, m^\tau_{jl}\, \ve r_p^{\,l},
        \]
        and the new point value from the time integral of the residual \eqref{eq:pvnewDG},
        \[
          \ve V_p^{n+1} = \ve V_p^n - \dt \sum \limits_{j=0}^{N} \omega_j\, \ve r_p^{\,j},
        \]
        or from \eqref{eq:pvCG} and \eqref{eq:pvnewCG} with the continuous Galerkin version in time. The conserved
        variables of $\hat{\ve V}_p^{\,l}$ are the point values $\hat{\ve w}_p^{\,l}$ in the time nodes, which give the
        time-averaged flux \eqref{eq:Fp}, $\ve F_p = \sum \limits_{l=0}^{N} \omega_l\, \ve F(\hat{\ve w}_p^{\,l})$, and
        those of $\ve V_p^{n+1}$ are the new point value $\ve w_p^{n+1}$.
  \item For every element the cell average is updated in conservation form with the fluxes of the point values by
        \eqref{eq:avgupd},
        \[
          \bar{\ve u}_c^{n+1} = \bar{\ve u}_c^n - \frac{\dt}{|\omega_c|} \sum \limits_{a \in \mathcal{N}_c} |\partial \omega_{ac}|
          \sum \limits_{p \in \partial \omega_{ac}} \zeta_p\, \ve F_p \cdot \ve n_{ac} .
        \]
  \item For $N \ge 3$ the higher moments of every element, $m = 1, \dots, N_m - 1$, are updated by \eqref{eq:momupd},
        \[
          \tilde{\ve u}_c^{m,n+1} = \tilde{\ve u}_c^{m,n}
          - \frac{\dt}{|\omega_c|} \sum \limits_{a \in \mathcal{N}_c} |\partial \omega_{ac}| \sum \limits_{p \in \partial \omega_{ac}} \zeta_p\,
          \psi_m(\bxi_p)\, \ve F_p \cdot \ve n_{ac} + 2 \sum \limits_{j=0}^{N} \omega_j \left( K^\xi_{mk}\, \hat{\ve f}_c^{*kj} + K^\eta_{mk}\, \hat{\ve
          g}_c^{*kj} \right).
        \]
\end{enumerate}
The matrices $k^1$, $m^\tau$, $D^\xi$, $D^\eta$, $K^\xi$, $K^\eta$ and the values of the basis functions in \eqref{eq:nodal} are
computed once on the reference element; the mesh enters through the areas $|\omega_c|$, the metric terms of \eqref{eq:map},
the edges and the corner normals \eqref{eq:corner} with the weights \eqref{eq:weights}.
At the boundary of the domain the predictor of the boundary elements contains the lifting \eqref{eq:wallpredlift},
the residual of step 3 of the transport--acoustic update is \eqref{eq:afwallrate}, and the boundary fluxes of steps 4
and 5 are those of Section~\ref{sec:walls}.
\section{Subcell limiter}
\label{sec:limiter}

\subsection{Division of the triangle into subcells}
\label{sec:subcells}

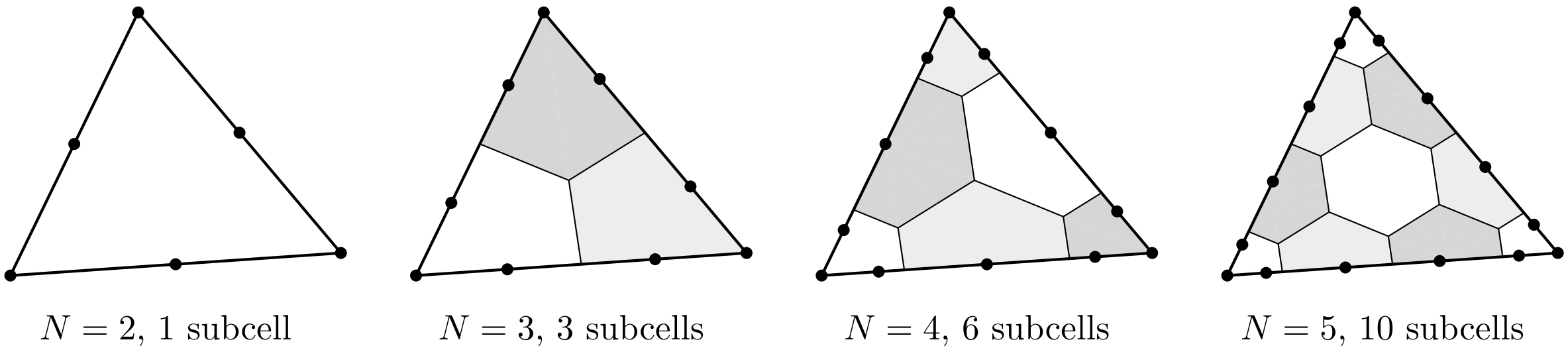
\begin{figure}[!htbp]
\centering
\input{figures/fig_subcells.tex}
\caption{Subcell divisions of a triangle for $N = 2$ to $N = 5$ (from left to right) with the point values of the
element (dots): median dual cells of the regular lattice of degree $N-2$, as many subcells as the element has moments.
The shading only distinguishes neighbouring subcells.}
\label{fig:subcells}
\end{figure}

In \cite{DumbserZanottiLoubereDiot2014} a new \textit{a posteriori} finite volume subcell
limiting of ADER-DG schemes was introduced, following the MOOD approach of Loub\`ere et al.\ \cite{MOODorg,CDL2,CDL3}.
As the subcell limiters of discontinuous Galerkin schemes
\cite{SonntagDG,Sonntag2,Vilar2019,Pazner2021,VilarAbgrall2022}, our limiter divides every active flux element into subcells, here as many as the
element has moments. The subcell averages replace the moments as stored data, the fluxes between the subcells are
blended with those of a first-order scheme, the point values are limited separately, and the polynomial of the element
is recovered from its point values and its subcell averages. A triangle has $N_m = \halb N (N-1)$ moments. A division of the
triangle into subcells $S_s$, $s = 1, \dots, N_s$, has to satisfy three requirements: it is symmetric with respect to
the three vertices; for $N = 2$ the only subcell is the element itself; and the point
values and the subcell averages uniquely determine the polynomial $\ve u_c \in V$. We use the division of
Figure~\ref{fig:subcells}, with as many subcells as moments, $N_s = N_m$. For $N \ge 3$ the triangle is divided into
$(N-2)^2$ congruent triangles by the regular lattice of degree $N-2$, whose $N_m$ points are $(\xi, \eta) = (i,
i')/(N-2)$ with $i, i' \ge 0$ and $i + i' \le N-2$, and every one of these triangles is divided into three
quadrilaterals by its barycenter and the midpoints of its edges. The subcell of a lattice point is the union of the
quadrilaterals attached to it, that is its median dual cell. For $N = 3$ the subcells are the three corner volumes
$\omega_{pc}$ of Figure~\ref{fig:corner}.

The subcell averages of the polynomial \eqref{eq:afrep} are linear in its degrees of
freedom,
\begin{equation}
  \ve v_{c,s} = \frac{1}{|S_s|} \int \limits_{S_s} \ve u_c \dd \ve x = \sum \limits_\sigma a_{s\sigma}\, \ve w_{p(c,\sigma)} + \sum \limits_{m} \tilde{a}_{sm}\,
  \tilde{\ve u}_c^m,\;
  a_{s\sigma} = \frac{1}{|S_s|} \int \limits_{S_s} \phi_\sigma \dd \ve x, \,
  \tilde{a}_{sm} = \frac{1}{|S_s|} \int \limits_{S_s} \tilde{\phi}_m \dd \ve x,
  \label{eq:subavg}
\end{equation}
and the mean of the subcell averages of an element, weighted with the areas $|S_s|$, is its cell average. For given
point values \eqref{eq:subavg} is a linear system for the $N_m$ moments with the $N_s \times N_m$ matrix
$\tilde a$, which is common to affine elements. For the reference triangle, with the unnormalized Gram-Schmidt
orthogonalization specified in Section~\ref{sec:space}, its Euclidean condition numbers are $1.00$, $5.20$, $31.7$ and $173$
for $N=2,3,4,5$, respectively. Thus the transformation is invertible at these degrees. The subcells have different
areas: the ratio of the smallest to the largest one is
$1$, $1/3$ and $1/6$ for $N = 3$, $4$ and $5$, the smallest subcells being those of the three vertices. A subcell is a
quadrilateral at a vertex, a pentagon at an edge and a hexagon in the interior of the element, since the barycenters
of two lattice triangles and the midpoint of their common edge lie on a straight line.
\subsection{First-order scheme on the subcells}
\label{sec:lofv}

The boundary of a subcell $S_s$ consists of straight faces $f$ of length $l_f$ with the unit normal $\ve n_f$ pointing
out of $S_s$ and the subcell $S_{s'}$ on the other side, which belongs to the same element or, for a face on an edge of
the element, to the neighbour element. Since the division is symmetric, the faces of two neighbour elements on their
common edge coincide. The first-order scheme uses the Rusanov flux \cite{Rusanov:1961a} between the subcell
averages of $t^n$,
\begin{equation}
  \ve G_f = \halb \left( \ve F(\ve v_s) + \ve F(\ve v_{s'}) \right) \cdot \ve n_f - \halb\, \alpha_f \left( \ve v_{s'} - \ve v_s
  \right), \qquad \alpha_f = \max \left( \varrho(\ve v_s), \varrho(\ve v_{s'}) \right),
  \label{eq:lo}
\end{equation}
with the largest absolute eigenvalue $\varrho(\ve v)$ of $\ve A(\ve v) \cdot \ve n_f$. On the boundary of the domain
$\ve v_{s'}$ is the mirror state at a wall and the exterior state otherwise. With the intermediate states
\begin{equation}
  \ve u^*_f = \frac{\ve v_s + \ve v_{s'}}{2} - \frac{\left( \ve F(\ve v_{s'}) - \ve F(\ve v_s) \right) \cdot \ve n_f}{2\, \alpha_f}
  \label{eq:barstate}
\end{equation}
and $\sum \limits_{f \in \partial S_s} l_f\, \ve n_f = 0$ the first-order update is a convex combination of $\ve v_s$ and of
the intermediate states of its faces,
\begin{equation}
  \ve v_s^{\rm LO} = \ve v_s - \frac{\dt}{|S_s|} \sum \limits_{f \in \partial S_s} l_f\, \ve G_f
  = (1 - \lambda_s)\, \ve v_s + \frac{\dt}{|S_s|} \sum \limits_{f \in \partial S_s} l_f\, \alpha_f\, \ve u^*_f, \qquad
  \lambda_s = \frac{\dt}{|S_s|} \sum \limits_{f \in \partial S_s} l_f\, \alpha_f \le 1 .
  \label{eq:loupd}
\end{equation}
For the Euler equations the intermediate state of two states with positive density and pressure has positive density
and pressure, by the classical positivity argument for the Lax-Friedrichs (Rusanov) flux, see \cite{shuperthame}, applied in
the direction $\ve n_f$, since $\alpha_f$ is not
smaller than the absolute normal velocity plus the speed of sound of both states. The first-order scheme therefore
preserves the positivity of density and pressure under the time step restriction
\begin{equation}
  \dt = C\, \min_s \frac{|S_s|}{\sum \limits_{f \in \partial S_s} l_f\, \alpha_f}, \qquad C \le 1,
  \label{eq:lodt}
\end{equation}
which is $\lambda_s \le C$. Every face carries one flux, so that the scheme is conservative.

\subsection{High-order fluxes between the subcells}
\label{sec:hofv}

As in \cite{Abgrall2017,Vilar2019}, one step of the unlimited scheme of Section~\ref{sec:summary} is written as a finite volume
scheme on the subcells. The new point values and moments give, by \eqref{eq:subavg}, the subcell averages $\ve v_s^{\rm
HO}$ of the high-order solution, and we look for one flux $\ve G_f^{\rm HO}$ per face such that
\begin{equation}
  \ve v_s^{\rm HO} = \ve v_s^n - \frac{\dt}{|S_s|} \sum \limits_{f \in \partial S_s} l_f\, \ve G_f^{\rm HO} .
  \label{eq:hofv}
\end{equation}
The subcells of a triangle form a graph with loops, and we use the construction of Vilar and Abgrall \cite{VilarAbgrall2022}, which goes
back to \cite{Abgrall2017}.

\paragraph{Faces on the boundary of the element} On the edge $\partial \omega_{ac}$ the flux of the active flux scheme is the
polynomial of degree $N$ through the fluxes $\ve F_p \cdot \ve n_{ac}$ \eqref{eq:Fp} of its $N+1$ Gauss-Lobatto points.
For a face $f$ of a subcell that covers the part $[t_0, t_1]$ of the edge, with the edge parameter $t \in [0,1]$, the
flux is the integral of this polynomial over the face,
\begin{equation}
  l_f\, \ve G_f^{\rm HO} = |\partial \omega_{ac}| \sum \limits_{p \in \partial \omega_{ac}} b_{fp}\, {\ve F_p \cdot \ve n_{ac}}, \qquad
  b_{fp} = \int \limits_{t_0}^{t_1} \ell^L_p(t) \dd t,
  \label{eq:hobnd}
\end{equation}
with the Lagrange polynomials $\ell^L_p$ of the Gauss-Lobatto nodes of the edge. Since the Gauss-Lobatto rule integrates
these polynomials exactly, the weights $b_{fp}$ of all faces of an edge sum up to $\zeta_p$: the fluxes \eqref{eq:hobnd}
of an edge sum up to the flux of the cell average update \eqref{eq:avgupd}, and the two elements adjacent to the edge
get the same flux on every face.

\paragraph{Faces in the interior of the element} Let the $N_f$ faces between two subcells of the element be numbered
by $k$ and oriented, each from one of its two subcells to the other, let $\hat{\ve G}_k = l_k\, \ve G_k^{\rm HO}$ be the
flux integrated over the face in this direction, and let
\begin{equation}
  A_{sk} = \left\{ \begin{array}{rl} 1 & \textnormal{if the face } k \textnormal{ leaves the subcell } s, \\
  -1 & \textnormal{if the face } k \textnormal{ enters the subcell } s, \\ 0 & \textnormal{otherwise} \end{array} \right.
  \label{eq:incidence}
\end{equation}
be the $N_s \times N_f$ incidence matrix of the graph whose nodes are the subcells and whose edges are the interior
faces. With the sum $\ve B_s$ of the fluxes \eqref{eq:hobnd} over the boundary faces of the subcell $s$, \eqref{eq:hofv}
reads
\begin{equation}
  A_{sk}\, \hat{\ve G}_k = \boldsymbol{\Psi}_s, \qquad
  \boldsymbol{\Psi}_s = - \left( |S_s|\, \frac{\ve v_s^{\rm HO} - \ve v_s^n}{\dt} + \ve B_s \right), \qquad
  \sum \limits_{s=1}^{N_s} \boldsymbol{\Psi}_s = 0 .
  \label{eq:graph}
\end{equation}
The right-hand sides sum up to zero because the mean of the subcell averages, weighted with their areas, is the cell
average, which is updated by \eqref{eq:avgupd}. The system \eqref{eq:graph} has $N_s$ equations for $N_f$ unknowns and
the rank $N_s - 1$, since the graph is connected. Its solution of smallest norm is
\begin{equation}
  \hat{\ve G}_k = \left( \ve A^T \ve L^{-1} \right)_{ks} \boldsymbol{\Psi}_s, \qquad \ve L = \ve A\, \ve A^T, \qquad
  \ve L^{-1} = \left( \ve L + \boldsymbol{\Pi} \right)^{-1} - \boldsymbol{\Pi}, \qquad \Pi_{ss'} = \frac{1}{N_s},
  \label{eq:graphsol}
\end{equation}
where $\ve L$ is the Laplacian matrix of the graph, whose kernel are the constant vectors, and $\ve L^{-1}$ its inverse
on the vectors of zero sum \cite{VilarAbgrall2022}. The $N_f \times N_s$ matrix $\ve A^T \ve L^{-1}$ depends only on $N$;
it is the same for all elements and is computed once. The numbers of interior faces are $N_f = 0$, $3$, $12$, $27$ for
$N = 2$, $3$, $4$, $5$; two subcells whose lattice points are joined by a lattice edge in the interior of the element
are separated by two straight segments, which are counted as two faces. For $N = 2$ there is no interior face and the only fluxes are
those of \eqref{eq:avgupd}.

The interior fluxes \eqref{eq:graphsol} are defined by the increments of the subcell
averages of the high-order solution; they are not values of the physical flux on the faces. In computations with the
unlimited scheme for $N = 2, \dots, 5$ the subcell averages recomputed from these fluxes by \eqref{eq:hofv} agree with
those of the high-order solution up to rounding errors.

\subsection{Limited subcell averages: convex blending and positivity}
\label{sec:blend}

As in flux-corrected transport \cite{BorisBook1973,zalesak} and in convex limiting \cite{guermond2018second}, the
limited flux of a face is a convex combination of the first-order flux \eqref{eq:lo} and
of the high-order flux of Section~\ref{sec:hofv},
\begin{equation}
  \ve G_f = \ve G_f^{\rm LO} + \mu_f \left( \ve G_f^{\rm HO} - \ve G_f^{\rm LO} \right), \qquad
  \ve v_s^{n+1} = \ve v_s^n - \frac{\dt}{|S_s|} \sum \limits_{f \in \partial S_s} l_f\, \ve G_f,
  \label{eq:fluxblend}
\end{equation}
with one blending coefficient $\mu_f \in [0,1]$ per face, which is the same for the two subcells adjacent to the face, so
that the scheme is conservative: $\mu_f = 0$ gives the low-order solution, $\mu_f = 1$ the high-order solution. Here $\ve G_f^{\rm LO}$ is the flux \eqref{eq:lo}; on a Dirichlet boundary the state $\ve v_{s'}$ in \eqref{eq:lo} is the boundary
datum at $t^n$ in the midpoint of the face. With the antidiffusive direction
\begin{equation}
  \ve d_f = \frac{\ve G_f^{\rm HO} - \ve G_f^{\rm LO}}{\alpha_f}
  \label{eq:dvec}
\end{equation}
the update \eqref{eq:fluxblend} is the first-order update \eqref{eq:loupd} with limited intermediate states
\cite{Kuzmin2020},
\begin{equation}
  \ve v_s^{n+1} = (1 - \lambda_s)\, \ve v_s^n + \frac{\dt}{|S_s|} \sum \limits_{f \in \partial S_s} l_f\, \alpha_f \left( \ve u^*_f
  - \mu_f\, \ve d_f \right):
  \label{eq:limstates}
\end{equation}
the face $f$ sends the state $\ve u^*_f - \mu_f\, \ve d_f$ into the subcell $S_s$, out of which its normal $\ve n_f$ points,
and the state $\ve u^*_f + \mu_f\, \ve d_f$ into the subcell $S_{s'}$ on its other side. If $\ve v_s^n$ and all limited
states that enter the subcell lie in a convex set, $\ve v_s^{n+1}$ lies in it as well.

\paragraph{Positivity} We follow \cite{AbgrallBoscheriLiu2026}. For both limited states $\ve u^*_f \pm \mu\, \ve d_f$ of a face the density has to stay above
$\varepsilon$ and the product $\rho\, \rho e = \rho\, \rho E - \halb |\rho \ve v|^2$ of the density and the internal energy
density above $\varepsilon_e$. We write $\ve u^*_f = (\rho^*, (\rho \ve v)^*, (\rho E)^*)$ and $\ve d_f = (d_\rho, \ve d_m, d_E)$.
The first condition gives $\mu \le (\rho^* - \varepsilon)/|d_\rho|$, the second one the two quadratic conditions
$g_\pm(\mu) \ge 0$ with
\begin{eqnarray}
  g_\pm(\mu) & = & g_0 \pm g_1\, \mu + g_2\, \mu^2, \qquad
  g_0 = \rho^* (\rho E)^* - \halb \left| (\rho \ve v)^* \right|^2 - \varepsilon_e, \nonumber \\
  g_1 & = & \rho^* d_E + d_\rho\, (\rho E)^* - (\rho \ve v)^* \cdot \ve d_m, \qquad
  g_2 = d_\rho\, d_E - \halb |\ve d_m|^2 .
  \label{eq:gquad}
\end{eqnarray}
Since the set of the states with positive density and positive $\rho\, \rho e$ is convex and $g_\pm(0) = g_0 > 0$, the
admissible values of $\mu$ form the interval from $0$ to the smallest positive root $\mu_\pm$ of $g_\pm$, and
\begin{equation}
  \mu_f^{\rm BP} = \min \left( 1,\ \frac{\rho^* - \varepsilon}{|d_\rho|},\ \mu_+,\ \mu_- \right),
  \label{eq:mubp}
\end{equation}
where a missing root and, for $d_\rho = 0$, the density bound are omitted. We use $\varepsilon = 10^{-16}$ and
$\varepsilon_e = \max(\varepsilon, 10^3\, \epsilon_{\rm mach}\, \rho^* (\rho E)^*)$; if $\ve u^*_f$ itself violates these
bounds, $\mu_f^{\rm BP} = 0$. Under \eqref{eq:lodt} the convex combination \eqref{eq:limstates} therefore gives positive
density and pressure in the new subcell averages.

\subsection{Corner shock sensor}
\label{sec:detect}

The troubled cells \cite{QiuShu1,Qiu_2005,Krivodonova2004} in which the oscillation-eliminating (OE) damping is applied are detected at the beginning of every time
step from the cell averages $\bar{\ve u}_c^n$. For a vertex $p$ let $\ve b_{pc} = - l_{pc}\, \ve n_{pc}$ be the corner
vectors of the elements $c \in \mathcal C_p$, with the normals of \eqref{eq:corner}, and $\ve b_{pe} = \halb |e|\, \ve n_e$,
with the outward unit normal $\ve n_e$, those of the boundary edges $e \in \mathcal B_p$ at $p$; together they sum to
zero. With the velocities $\ve v_c$ and the pressures $p_c$ of the cell averages, and on a boundary edge those of the
exterior state $\ve u_e^{\rm ext}$, which is the mirror state of the adjacent cell average at a wall, the cell average
itself at a transmissive boundary and the prescribed data in the midpoint of the edge otherwise, the undivided velocity
divergence and pressure gradient at $p$ are
\begin{equation}
 h_p  = \frac{1}{2\sqrt{2}}\sum_{c\in\mathcal C_p} l_{pc},  \quad 
 D_p  = \frac{1}{h_p}\left(\sum_{c\in\mathcal C_p}\ve v_c\cdot\ve b_{pc}
                 +\sum_{e\in\mathcal B_p}\ve v_e^{\rm ext}\cdot\ve b_{pe}\right), \quad
 \ve G_p = \frac{1}{h_p}\left(\sum_{c\in\mathcal C_p}p_c\,\ve b_{pc}
                 +\sum_{e\in\mathcal B_p}p_e^{\rm ext}\,\ve b_{pe}\right).
 \label{eq:sensorincrements}
\end{equation}
They are normalized with the density $\rho_*$, the pressure $p_*$ and the sound speed $a_* = \sqrt{\gamma p_* / \rho_*}$
of the arithmetic mean $\ve q_p^*$ of the states $\bar{\ve u}_c^n$, $c \in \mathcal C_p$, and $\ve u_e^{\rm ext}$, $e \in
\mathcal B_p$. With the three vertices $\mathcal V(c)$ of the element $c$, the sensor of the vertex and the indicator of
the troubled elements are
\begin{equation}
 s_p=\min\!\left(1,\frac{|D_p|}{a_*}+\frac{\|\ve G_p\|_2}{\rho_*a_*^2}\right),
 \qquad s_c=\max_{p\in\mathcal V(c)}s_p,\qquad
 c\ \text{is troubled if}\ s_c>\kappa ,
 \label{eq:cornersensor}
\end{equation}
with $s_p = 1$ if $\ve q_p^*$ is not admissible. We use $\kappa = 0.05$ in all computations. A contact discontinuity
with constant velocity and pressure gives $s_p = 0$. The sensor only decides where the OE damping of Section~\ref{sec:oe}
is applied; the positivity limiter acts in all elements.

\subsection{Oscillation elimination in troubled elements}
\label{sec:oe}
In a troubled element the coefficients $\mu_f$ are capped by the oscillation-eliminating (OE) damping coefficient of
Abgrall and Liu \cite{AbgrallLiu2026}. Every element gets the OE coefficient
\begin{equation}
  \chi_c = \exp \left( - \sigma_N \sum \limits_{a} \frac{\alpha_{ac}\, \dt}{h_{ac}}\ \max_i\, \frac{h_{ac}\, J^{(1)}_{ac,i} +
  h_{ac}^2\, J^{(2)}_{ac,i}}{A_i} \right), \qquad \sigma_N = \frac{3}{2N-1}, \qquad h_{ac} = \frac{2 |\omega_c|}{|\partial
  \omega_{ac}|},
  \label{eq:chi}
\end{equation}
computed from the polynomials of $t^n$, where the sum runs over the neighbours $a$ of the element across its three
edges $\partial \omega_{ac}$ and $h_{ac}$ is the height of the triangle over the edge. Here
\begin{itemize}
  \item $J^{(1)}_{ac,i}$ is the mean over the edge, computed with the Gauss-Legendre rule, of the sum of the absolute
        jumps of the two first derivatives $\partial_x$, $\partial_y$ of the variable $i$ between the polynomials $\ve u_a$ and
        $\ve u_c$, and $J^{(2)}_{ac,i}$ the same for the three second derivatives $\partial_{xx}$, $\partial_{xy}$, $\partial_{yy}$;
  \item the variables $i$ are the density, the momentum normal to the edge, the momentum tangential to the edge and
        the total energy, so that the set of variables does not depend on the orientation of the coordinate system;
  \item $\alpha_{ac}$ is the largest spectral radius over the point values and the cell averages of the two elements;
  \item $A_i = \max |u_i - \langle u_i \rangle|$ over all cell averages and point values of the mesh, with the mean $\langle u_i
        \rangle$ of the cell averages over the domain and with the vector of the momentum for both of its components;
        variables with $A_i \le 10^{-8} \max(1, |\langle u_i \rangle|)$ are left out.
\end{itemize}
We have observed in \cite{AbgrallLiu2026} that the term $J^{(2)}_{ac,i}$ is mandatory to make the formula \eqref{eq:chi}
parameter free. Only edges with a neighbouring element enter the sum in \eqref{eq:chi}. On the edges of a DG element, across which the
solution itself may jump, the mean absolute jump $J^{(0)}_{ac,i}$ of the variable $i$ over the edge is added to the
numerator, $( J^{(0)}_{ac,i} + h_{ac}\, J^{(1)}_{ac,i} + h_{ac}^2\, J^{(2)}_{ac,i} ) / A_i$. The degree scaling $\sigma_N = 3/(2N-1)$ follows
the damping coefficients of the OEDG scheme \cite{PengSunWu2025}. The coefficient of a subcell face is
\begin{equation}
  \mu_f = \left\{ \begin{array}{ll}
  \mu_f^{\rm BP} & \textnormal{if no element adjacent to the face is troubled,} \\
  \min \left( \mu_f^{\rm BP}, \chi_c \right) & \textnormal{for a face belonging only to a troubled element } \omega_c, \\
  \min \left( \mu_f^{\rm BP}, \chi_c, \chi_a \right) & \textnormal{for a face on the edge } \partial \omega_{ac} \textnormal{ if }
  \omega_c \textnormal{ or } \omega_a \textnormal{ is troubled.}
  \end{array} \right.
  \label{eq:oecap}
\end{equation}
On a boundary face only the adjacent element enters. Since \eqref{eq:oecap} only reduces the coefficients, the
positivity of Section~\ref{sec:blend} is preserved.

\subsection{Limited point values}
\label{sec:pvlim}
The point value of the point $p$ is limited against the mean of the intermediate states \eqref{eq:barstate} of the
subcell faces that lie on the edges of the elements and contain the point,
\begin{equation}
  \ve w_p^{n+1} = \ve u^*_p + \mu^w_p \left( \ve w_p^{\rm HO} - \ve u^*_p \right), \qquad
  \ve u^*_p = \frac{1}{N_{f,p}} \sum \limits_{f \ni p} \ve u^*_f,
  \label{eq:pvlim}
\end{equation}
where $N_{f,p}$ is the number of these faces, each of them counted once for each of the two elements adjacent to it; the
old point value is not used. The coefficient is
\begin{equation}
  \mu^w_p = \left\{ \begin{array}{ll}
  \mu^{\rm BP}_+ & \textnormal{if none of these faces is adjacent to a troubled element,} \\
  \min \left( \mu^{\rm BP}_+,\ \min \limits_{c \ni p} \chi_c \right) & \textnormal{otherwise,}
  \end{array} \right.
  \label{eq:muw}
\end{equation}
where $\mu^{\rm BP}_+$ is \eqref{eq:mubp} for the single state $\ve u^*_p + \mu \left( \ve w_p^{\rm HO} - \ve u^*_p \right)$, that
is with the root $\mu_+$ of $g_+$ and with the density condition only if the density decreases, and the minimum of the
OE coefficients runs over all elements around the point. The point values on a Dirichlet boundary are set to the
boundary data. 
\subsection{New polynomials, discarded high-order solutions and time step}
\label{sec:limstep}
\paragraph{Polynomials} The stored data are the new point values and the subcell averages. Their area-weighted mean
$\bar{\ve u}_c = \sum \limits_s |S_s|\, \ve v_{c,s} / |\omega_c|$ is the cell average, and the higher moments follow from
\eqref{eq:subavg} for the given point values; for $N = 2$ the single subcell gives the only moment. The subcell averages
and the point values have positive density and pressure, the polynomial in the interior of the element not necessarily.
The predictor of the next time step starts from these limited polynomials.

\paragraph{Discarded high-order solutions} The high-order solution of an element is discarded if its predictor has a
non-positive density or pressure in a space-time node. All subcell faces of the element, also those shared with its
neighbours, then take the first-order flux, and its point values the first-order states $\ve u^*_p$. A high-order face
flux or point value that is not a finite number is replaced in the same way. The point values in the time nodes enter
only the high-order fluxes and need not be admissible, since \eqref{eq:mubp} bounds the limited states for any finite
flux. These checks are independent of the shock sensor.

\paragraph{Time step} The time step is the smaller one of the time step \eqref{eq:dt} of the active flux scheme and of
the time step \eqref{eq:lodt} of the first-order scheme with $C = 0.9$.

\paragraph{One time step of the limited scheme} One time step consists of the following parts.
\begin{enumerate}
  \item The first-order fluxes \eqref{eq:lo}, the wave speeds and the intermediate states \eqref{eq:barstate} of all
        faces from the subcell averages of $t^n$, and the time step.
  \item The sensor \eqref{eq:sensorincrements}--\eqref{eq:cornersensor} from the cell averages and the boundary states
        of $t^n$, the troubled elements, and the OE coefficients \eqref{eq:chi} from the polynomials of $t^n$.
  \item The high-order step of Section~\ref{sec:summary}, its subcell averages and fluxes (Section~\ref{sec:hofv}), and
        the discarded high-order solutions.
  \item The coefficients $\mu_f$ \eqref{eq:mubp}, \eqref{eq:oecap} and the new subcell averages \eqref{eq:fluxblend}, the
        coefficients $\mu^w_p$ \eqref{eq:muw} and the new point values \eqref{eq:pvlim}.
  \item The new moments from the new point values and subcell averages \eqref{eq:subavg}; the limited polynomials
        so obtained are the initial data of the predictors of the next time step.
\end{enumerate}
Section~\ref{sec:curvedlim} gives the corresponding construction on curved elements and at AF--DG interfaces.

\section{Boundary conditions, walls and curved boundaries}
\label{sec:walls}

A point on the boundary $\partial \Omega$ of the domain is not surrounded by a complete ring of elements: the corner
normals of the elements around it do not satisfy the closure relation \eqref{eq:closure}, and the splitting
\eqref{eq:split} does not supply the incoming characteristics. The point values on the boundary therefore receive a
boundary fluctuation in their residual, Sections~\ref{sec:dgelem} and \ref{sec:wallpatch}, and curved walls are
represented by isoparametric elements, Section~\ref{sec:curved}. Where the continuity of the point values is not
wanted, as at the sharp trailing edge of an airfoil, single elements are replaced by ADER-DG elements in the same
approximation space, motivated by the DG interpretation of active flux in \cite{AbgrallLiu2026},
Sections~\ref{sec:dg} and \ref{sec:dgelem}.

\subsection{The ADER-DG scheme in the active flux space}
\label{sec:dg}
The degrees of freedom of an ADER-DG element $\omega_c$ are its own $3N$ point values $\ve w_{c,\sigma}$ and its $N_m$
moments $\tilde{\ve u}_c^m$; no point value is shared with a neighbour. They define the polynomial \eqref{eq:afrep},
\begin{equation}
  \ve u_c(\bxi) = \sum \limits_\sigma \phi_\sigma(\bxi)\, \ve w_{c,\sigma} + \sum \limits_m \tilde{\phi}_m(\bxi)\,
  \tilde{\ve u}_c^m = \varphi_i(\bxi)\, \hat{\ve u}_c^{\,i}, \qquad i = 1, \dots, N_V,
  \label{eq:dgrep}
\end{equation}
which is discontinuous between elements; $\varphi_i$ denotes the $3N$ functions $\phi_\sigma$ followed by the $N_m$
functions $\tilde{\phi}_m$, and $\hat{\ve u}_c^{\,i}$ the point values followed by the moments. The predictor $\ve q_c$ is
the one of Section~\ref{sec:pred} with the initial datum \eqref{eq:dgrep}. As usual in ADER-DG schemes
\cite{DumbserBalsaraToroMunz2008,Frontiers2020}, the corrector is the weak form of \eqref{eq:cl} with the test functions
$\varphi_i$ over the space-time element,
\begin{equation}
  M_{ik} \bigl( \hat{\ve u}_c^{\,k,n+1} - \hat{\ve u}_c^{\,k,n} \bigr)
  + \dt \sum \limits_{e \in \partial \omega_c} \int \limits_0^1 \! \int \limits_e \varphi_i\, \ve F_e \dd S \dd \tau
  - \dt \int \limits_0^1 \!\! \int \limits_{\omega_c} \nabla \varphi_i \cdot \ve F(\ve q_c) \dd \ve x \dd \tau = 0,
  \label{eq:dg}
\end{equation}
with the mass matrix $M_{ik} = \int \limits_{\omega_c} \varphi_i\, \varphi_k \dd \ve x$, whose inverse is computed once on
the reference element. The numerical flux $\ve F_e$ between the trace $\ve q^-$ of the predictor of $\omega_c$ and the
trace $\ve q^+$ of the neighbour, in the same point and at the same time, is the Rusanov flux \cite{Rusanov:1961a}
\begin{equation}
  \ve F_e = \halb \left( \ve F(\ve q^-) + \ve F(\ve q^+) \right) \cdot \ve n_e - \halb\, \alpha_e \left( \ve q^+ - \ve q^-
  \right), \qquad \alpha_e = \max \left( \varrho(\ve q^-), \varrho(\ve q^+) \right),
  \label{eq:rusanov}
\end{equation}
with the largest absolute eigenvalue $\varrho(\ve q)$ of $\ve A(\ve q) \cdot \ve n_e$, or, in all our computations with
walls, the Osher-type flux of Dumbser and Toro \cite{DumbserToro2011} with the trapezoidal rule on the straight path
between the two states,
\begin{equation}
  \ve F_e = \halb \left( \ve F(\ve q^-) + \ve F(\ve q^+) \right) \cdot \ve n_e - \frac{1}{4} \left( \bigl| \ve A(\ve q^-) \cdot
  \ve n_e \bigr| + \bigl| \ve A(\ve q^+) \cdot \ve n_e \bigr| \right) \left( \ve q^+ - \ve q^- \right),
  \label{eq:dot}
\end{equation}
with $|\ve A \cdot \ve n_e| = \ve R\, |\boldsymbol{\Lambda}|\, \ve R^{-1}$. On a solid wall $\ve q^+$ is the mirror state
of $\ve q^-$, with the same density and total energy and the momentum $\ve m^+ = \ve m^- - 2\, (\ve m^- \cdot \ve n_e)\,
\ve n_e$, and on a far field boundary the prescribed exterior state $\ve u_\infty(\ve x, t)$. Integrating the volume
term of \eqref{eq:dg} by parts once more,
\begin{equation}
  \sum \limits_{e \in \partial \omega_c} \int \limits_e \varphi_i\, \ve F_e \dd S - \int \limits_{\omega_c} \nabla \varphi_i
  \cdot \ve F(\ve q_c) \dd \ve x
  = \int \limits_{\omega_c} \varphi_i\, \ve A(\ve q_c) \cdot \nabla \ve q_c \dd \ve x
  + \sum \limits_{e \in \partial \omega_c} \int \limits_e \varphi_i \left( \ve F_e - \ve F(\ve q^-) \cdot \ve n_e \right) \dd S,
  \label{eq:dgstrong}
\end{equation}
and computing the time integral with the Gauss-Legendre rule, the update of a DG element reads
\begin{equation}
  \hat{\ve u}_c^{\,i,n+1} = \hat{\ve u}_c^{\,i,n} - \dt \sum \limits_{j=0}^{N} \omega_j \bigl( M^{-1} \bigr)_{ik} \Biggl[\; \int
  \limits_{\omega_c} \varphi_k\, \ve A(\ve q_c) \cdot \nabla \ve q_c \dd \ve x + \sum \limits_{e \in \partial \omega_c} \int
  \limits_e \varphi_k \left( \ve F_e - \ve F(\ve q^-) \cdot \ve n_e \right) \dd S \Biggr]_{\tau = \tau_j} .
  \label{eq:dgupd}
\end{equation}
The volume integral is computed with the conical product Gauss rule \cite{stroud} with $(N+3)^2$ points and the edge
integrals with the $N+1$ Gauss-Legendre points $\ve x_{e,g}$ of the edge, with the weights $\omega_g$.

Since $( M^{-1} )_{ik}\, \varphi_k = \psi_m / |\omega_c|$ in the row $i$ of the moment $m$, the equations of
\eqref{eq:dg} for the moments are the conservation form \eqref{eq:momweak} with the numerical flux $\ve F_e$ in the place
of $\ve F(\ve w) \cdot \ve n_e$, and we compute them in this form, with the volume term of \eqref{eq:momupd},
\begin{equation}
  \tilde{\ve u}_c^{m,n+1} = \tilde{\ve u}_c^{m,n}
  - \frac{\dt}{|\omega_c|} \sum \limits_{e \in \partial \omega_c} |e|\; \sum \limits_{j=0}^{N} \omega_j \sum \limits_{g=0}^{N}
  \omega_g\, \psi_m(\bxi_{e,g})\, \ve F_e(\ve x_{e,g}, \tau_j)
  + 2 \sum \limits_{j=0}^{N} \omega_j \left( K^\xi_{mk}\, \hat{\ve f}_c^{*kj} + K^\eta_{mk}\, \hat{\ve g}_c^{*kj} \right),
  \label{eq:dgmom}
\end{equation}
which for $m = 0$ is the finite volume balance of the element. The point values of a DG element are updated by the rows
$i = 1, \dots, 3N$ of \eqref{eq:dgupd}, its moments by \eqref{eq:dgmom}.

\subsection{Discontinuous Galerkin elements}
\label{sec:dgelem}

In order to treat corner singularities in our computations DG elements are employed around a wall vertex at which the two wall edges form a corner, i.e.\ whose outward normals differ by more than $90^\circ$, for example the elements around the sharp trailing edge of the NACA 0012 airfoil, where the potential flow has a corner singularity. 

All other elements, also those at the walls, are active flux elements. A DG element is updated by
\eqref{eq:dgupd} and \eqref{eq:dgmom} on all its edges, with the mirror state on a wall edge and the trace of the
predictor of the neighbour, DG or not, on the other edges. Let $\mathcal{E}_c$ be the edges of an active flux element
$\omega_c$ that it shares with DG elements.
\begin{itemize}
  \item \emph{Moments.} On $e \in \mathcal{E}_c$ the Gauss-Lobatto sum of the point fluxes in \eqref{eq:momupd} is replaced
        by the edge term of \eqref{eq:dgmom}. Both elements use the same flux, and the scheme is conservative.
  \item \emph{Point values.} The point values on $e \in \mathcal{E}_c$ are shared only by the active flux elements around the point; the point values of the DG elements are element-local,
        and the solution may jump across $e$. A DG element contributes the trace and the
        gradient of its predictor to \eqref{eq:Ap}--\eqref{eq:pveq} like any other element, so that the ring is
        complete, and the active flux elements see the DG elements through the numerical flux: \eqref{eq:pveq} becomes
        \begin{equation}
          \frac{\dd}{\dd t}\, \ve w_p + \sum \limits_{c \in \mathcal{C}_p} \ve A^{\rm up}_{pc} \cdot \nabla \ve q_c(\ve x_p, t)
          + \sum \limits_{c \in \mathcal{C}^{\rm AF}_p} \frac{|\omega_{pc}|}{|\omega_p|}\, \bigl( M_c^{-1} \bigr)_{\sigma k}
          \sum \limits_{e \in \mathcal{E}_c} \int \limits_e \varphi_k \left( \ve F_e - \ve F(\ve q^-) \cdot \ve n_e \right) \dd S = 0,
          \label{eq:jump}
        \end{equation}
        with the active flux elements $\mathcal{C}^{\rm AF}_p$ of $\mathcal{C}_p$, the mass matrix $M_c$ of $\omega_c$ and
        the local number $\sigma = \sigma(p,c)$ of $p$ in $\omega_c$. The new term is the edge term of the row $\sigma$ of
        \eqref{eq:dgupd} with the weight $|\omega_{pc}| / |\omega_p|$ of \eqref{eq:split}; it acts on all $3N$ point values of
        $\omega_c$ and vanishes if the two traces coincide. The same term is used for boundary conditions in
        \cite{AbgrallLiu2026}; without it the interface is unstable. In the transport--acoustic update the same fluctuation
        enters through \eqref{eq:afwallpatch}.
\end{itemize}
A far field edge $e$ of an active flux element is treated with the same two ingredients and the exterior state $\ve
u_\infty$: in \eqref{eq:momupd} the flux of the points of $e$ is the numerical flux between the point value and $\ve
u_\infty$ in the time nodes, and the term of \eqref{eq:jump} with $e$ and $\ve q^+ = \ve u_\infty$ is added for all point
values of the element. Since the corner normals of a boundary point do not close, \eqref{eq:split} is replaced there by
\begin{equation}
  \ve A^{\rm up}_{pc} = \frac{|\omega_{pc}|}{|\omega_p|}\, \bar{\ve A}_p + \frac{1}{\sum \limits_{a \in \mathcal{C}_p} l_{pa}}\,
  \widetilde{|\ve A|}_p \biggl( l_{pc}\, \ve n_{pc} - \frac{|\omega_{pc}|}{|\omega_p|} \sum \limits_{a \in \mathcal{C}_p} l_{pa}\,
  \ve n_{pa} \biggr),
  \label{eq:splitbnd}
\end{equation}
which coincides with \eqref{eq:split} in the interior and satisfies $\sum \limits_{c \in \mathcal{C}_p} \ve A^{\rm up}_{pc} =
\bar{\ve A}_p$ everywhere. If the exact solution is known on the boundary, the point values there are set to it in the
time nodes.

The DG elements require, in the form of \eqref{eq:dt},
\begin{equation}
  \dt \le C\, \nu^{\rm DG}_{N+1}\, \frac{h_c}{\max |\lambda|}, \qquad \nu^{\rm DG}_{N+1} = \frac{1}{2\, \bigl( 2 (N+1) + 1
  \bigr)}, \qquad C = 0.9,
  \label{eq:dtdg}
\end{equation}
the usual limit of explicit ADER-DG schemes in two space dimensions for the degree $N+1$ of the bubble functions of $V$.
The time step is the smallest value of \eqref{eq:dt} over the active flux elements and of \eqref{eq:dtdg} over the DG
elements.

\subsection{Isoparametric elements at curved walls}
\label{sec:curved}
Following the basic idea of isoparametric elements, an element with a curved boundary edge is naturally mapped with the active flux space itself, hence
\begin{equation}
  \ve x(\bxi) = \sum \limits_k \chi_k(\bxi)\, \ve X_c^k,
  \label{eq:iso}
\end{equation}
with the nodal basis $\chi_k$ of Section~\ref{sec:pred} and the node positions $\ve X_c^k$. Let $A$ and $B$ be the end
points of the wall edge, $\lambda_A$ and $\lambda_B$ their barycentric coordinates, $\ve g(s)$, $s \in [0,1]$, the exact
wall curve from $A$ to $B$ and $\ve L(s) = \ve x_A + s\, (\ve x_B - \ve x_A)$ the straight chord. The nodes are
\begin{equation}
  \ve X_c^k = \ve x_{\mathrm{aff}}(\bxi_k) + \frac{\lambda_A \lambda_B}{s\, (1-s)} \left( \ve g(s) - \ve L(s) \right), \qquad
  s = \frac{1 + \lambda_B - \lambda_A}{2},
  \label{eq:blend}
\end{equation}
evaluated in $\bxi_k$, with the affine mapping $\ve x_{\mathrm{aff}}$ of \eqref{eq:map}. For example, for a circle of radius $R$ around
the origin we have $\ve g(s) = R\, ( \cos \theta(s), \sin \theta(s) )$ with $\theta(s) = \theta_A + s\, (\theta_B - \theta_A)$. On
the wall edge $\lambda_A + \lambda_B = 1$, hence $s = \lambda_B$ and $\lambda_A \lambda_B = s\, (1-s)$, so that its
Gauss-Lobatto points lie on the wall; on the two other edges $\lambda_A \lambda_B = 0$, so that they remain straight and
the neighbours are conforming. Since $s$ is an affine function of $\bxi$ and $\ve g - \ve L$ vanishes in $s = 0$ and $s = 1$,
the displacement $( \ve g(s) - \ve L(s) ) / ( s\, (1-s) )$ is smooth in the whole element, of the size $O(h^2)$ with
derivatives of order $m$ of the size $O(h^{2+m})$. The derivatives of order $m$ of \eqref{eq:iso} are therefore $O(h^m)$,
which is required for the approximation of the order $N+1$ by the mapped functions of $V$. The curved elements use the
following geometric quantities.
\begin{itemize}
  \item \emph{Metric.} The Jacobian matrix $\partial \ve x / \partial \bxi$ of \eqref{eq:iso} and its determinant $J$ are
        obtained exactly in the nodes with the differentiation matrices \eqref{eq:Dmat} applied to $\ve X_c^k$, and in
        the quadrature points with the derivatives of $\chi_k$. The area is $|\omega_c| = \int \limits_{T_E} J \dd \bxi$.
  \item \emph{Degrees of freedom.} The moments and the mass matrix are defined with the determinant,
        \[
          \tilde{\ve u}_c^m = \frac{1}{|\omega_c|} \int \limits_{T_E} \psi_m\, \ve u\, J \dd \bxi, \qquad
          M_{ik} = \int \limits_{T_E} \varphi_i\, \varphi_k\, J \dd \bxi,
        \]
        so that the first moment is the cell average in physical space; the dual basis \eqref{eq:dual} and the mass
        matrix are computed for every curved element. Unisolvence holds for $J > 0$: a function with zero edge values is
        $b\, r$ with $r \in \PN{N-2}$, and its vanishing moments give $\int \limits_{T_E} J\, b\, r^2 \dd \bxi = 0$, hence $r = 0$.
  \item \emph{Predictor.} In \eqref{eq:predDG} the term $D^\xi_{km}\, \ve f^* + D^\eta_{km}\, \ve g^*$ is replaced by
        \[
          \dt\, \bigl( \xi_x D^\xi_{km} + \eta_x D^\eta_{km} \bigr)\, \ve f_1 + \dt\, \bigl( \xi_y D^\xi_{km} + \eta_y
          D^\eta_{km} \bigr)\, \ve f_2,
        \]
        with the metric terms of the node $k$ and the Cartesian fluxes in the nodes $m$.
  \item \emph{Volume term of the moments.} In \eqref{eq:momupd} and \eqref{eq:dgmom} the term $2\, ( K^\xi_{mk}\, \hat{\ve
        f}_c^{*kj} + K^\eta_{mk}\, \hat{\ve g}_c^{*kj} )$ is replaced by $( K^\xi_{mk}\, J_k\, \hat{\ve f}_c^{*kj} +
        K^\eta_{mk}\, J_k\, \hat{\ve g}_c^{*kj} ) / |\omega_c|$, with the fluxes \eqref{eq:clref} and the determinant $J_k$
        of the node $k$.
  \item \emph{Wall edge.} With the tangent $\ve t = \partial \ve x / \partial s = (t_1, t_2)$ of the curved edge the outward unit
        normal is $\ve n_e = (t_2, -t_1) / |\ve t|$, for counterclockwise numbered vertices, and the arc length element $\dd S = |\ve t| \dd s$; they replace $\ve
        n_e$ and $|e|$ in the numerical flux, in the mirror state and in the edge integrals.
  \item \emph{Time step.} In \eqref{eq:dt} and \eqref{eq:dtdg} the incircle diameter of the affine element is multiplied
        by the factor $\min(1, \min_k J_k / J_{\rm aff})$.
\end{itemize}

\paragraph{Subcell limiter on curved elements}\label{sec:curvedlim}
The reference subcells of Section~\ref{sec:subcells} are mapped with \eqref{eq:iso}, and their areas and averages
\eqref{eq:subavg} contain the determinant $J$. In the low-order flux \eqref{eq:lo} every mapped face enters with the length
and the outward normal of its chord, whose product is the exact integral of the normal along the face, so that the
oriented face vectors of every subcell sum to zero. On a curved wall edge the high-order flux through a subcell face $f$
is $\sum_p b_{fp}\, |\partial_s \ve x(s_p)|\, \widehat{\ve F}_p$, with the weights of \eqref{eq:hobnd} and the
time-averaged numerical wall flux $\widehat{\ve F}_p$ in the Gauss-Lobatto points; summed over the subcell faces it gives
the wall flux of the cell average. The DG elements at the trailing edge are divided into $(N+1)^2$ triangular subcells. On
an AF--DG edge the two subcell partitions define a common subdivision, each piece of which carries one blended flux. The
DG polynomial is recovered from its subcell averages by a least-squares fit with the cell average as constraint and, if
necessary, scaled towards the cell average so that density and pressure are positive in the nodes and in the
quadrature points; its stored subcell averages are not changed and are the data of the next time step.

\subsection{Boundary terms of the transport--acoustic update}
\label{sec:wallpatch}

At the boundary of the domain and next to DG elements the transport--acoustic update of Section~\ref{sec:pvsid} is
completed by the following terms. The DG elements belong neither to the patches $\Omega_i$ nor to the means
\eqref{eq:splitmeans}, and on the curved elements all derivatives and integrals of Section~\ref{sec:pvsid} are computed
with the mapping \eqref{eq:iso}.

\paragraph{Predictor at a physical boundary}
In an element $\omega_c$ with an edge on $\partial \Omega$ the flux divergence of the predictor \eqref{eq:predDG}, or of its mapped
version of Section~\ref{sec:curved}, is augmented in every Picard iteration and in every time node by $\dt\, \ve L$, the
lifting of the boundary fluctuation in the nodal basis,
\begin{equation}
 \sum \limits_l M^c_{kl}\, \ve L_l =
 \sum \limits_{e \subset \partial \omega_c \cap \partial \Omega} \, \int \limits_e
 \chi_k \bigl[ \widehat{\ve F}(\ve q^-, \ve q^+; \ve n) - \ve F(\ve q^-) \cdot \ve n \bigr] \dd S,
 \qquad M^c_{kl} = \int \limits_{\omega_c} \chi_k\, \chi_l \dd \ve x,
 \label{eq:wallpredlift}
\end{equation}
where $\ve q^-$ is the current iterate of the predictor, $\ve q^+$ the mirror state at a wall or the exterior state at a
far field boundary, and $\widehat{\ve F}$ the flux \eqref{eq:dot}. The predictor of all other elements is unchanged; in
particular, the faces between active flux and DG elements enter only the corrector.

\paragraph{Boundary fluctuation}
If the patch $\Omega_i$ of a vertex has edges on $\partial \Omega$ or edges adjacent to a DG element, the set
$\mathcal{B}_i$, its boundary fluctuation is
\begin{equation}
 (M^i \ve B_i)_a = \sum \limits_{e \in \mathcal{B}_i} \, \int \limits_e \Phi_a
 \bigl[ \widehat{\ve F}(\ve q^-, \ve q^+; \ve n) - \ve F(\ve q^-) \cdot \ve n \bigr] \dd S,
 \label{eq:afwallpatch}
\end{equation}
with the outward normal $\ve n$ of the active flux element, the trace $\ve q^-$ of its predictor, and $\ve q^+$ the
mirror state at a wall, the exterior state at a far field boundary or the trace of the predictor of the DG element. In a
point the fields $\ve B_i$ of the vertices of an element that contains the point are combined with the barycentric
coordinates of the point, $\ve B = \sum_i \lambda_i\, \ve B_i$; the same combination of the fields $\ve G_i$ and $D_i$
replaces \eqref{eq:afwalledge} at the points in the interior of an edge with only one adjacent active flux element. The
conservative fluctuation $\ve B = (d\rho, d\ve m, dE_t)$, $E_t = \rho E$, is converted with $d\ve v = (d\ve m - \ve v\,
d\rho) / \rho$, $dp = (\gamma - 1) (dE_t - \ve v \cdot d\ve m + \halb |\ve v|^2 d\rho)$ and $dS = S\, (dp / p - \gamma\,
d\rho / \rho)$ in the state $\ve q_p$ and added to the residual \eqref{eq:vsplit},
\begin{equation}
 \ve r_p = \left( \ve v \cdot \nabla \ve V \right)_p + \left( 0, \; \frac{1}{\rho_p}\, \ve G, \; \gamma\, p_p\, D
 \right)^T + \left. \frac{\partial \ve V}{\partial \ve q} \right|_{\ve q_p} \ve B .
 \label{eq:afwallrate}
\end{equation}

\paragraph{Transport at the boundary}
At a wall vertex the direction $- \ve v_p$ in \eqref{eq:trueupwind} is replaced by its projection onto the tangent of the
wall, with the normal of the wall vertex given below. If no active flux element contains the points $\ve x_p -
\varepsilon\, \ve v_p$, as at a vertex next to DG elements, the weights are $w_{pc} = \alpha_{pc}$, and at a point in the
interior of an edge with only one adjacent active flux element $w_{pc} = 1$ for this element. On a curved element the
angle at a vertex is spanned by the tangents of its two mapped edges.

\paragraph{Slip condition and moment fluxes}
At a wall the velocity of the stored point values, of the point values in the time nodes and of the new point values is
projected onto the tangent, $\ve v \leftarrow \ve v - (\ve v \cdot \ve n)\, \ve n$ at fixed $\rho$ and $p$, with the
normal of the curved edge in its interior points and the normalized sum of the unit normals of the two wall edges in a
smooth wall vertex; the corner of the trailing edge belongs to DG elements. The moment flux of a wall edge is the flux
\eqref{eq:dot} between the projected point values in the time nodes and their mirror states, and on a face between an
active flux and a DG element both elements use the same numerical flux of their predictor traces. The quadrature rules
are listed in Table~\ref{tab:wallquadrature}.
\begin{table}[htbp]
\centering\small
\caption{Quadrature rules in the active flux elements at walls, as numbers of points per direction on the reference
triangle or on the edge.}
\label{tab:wallquadrature}
\begin{tabular}{@{}lcc@{}}
\toprule
Integral & Straight & Curved\\
\midrule
Element moments and geometry integrals & $N+3$ Gauss & $N+6$ Gauss\\
Patch mass and volume gradient matrices & $N+3$ Gauss & $2N+1$ Gauss\\
Predictor lift and patch boundary fluctuation & $N+1$ Gauss & $N+4$ Gauss\\
DG numerical surface flux & $N+1$ Gauss & $N+4$ Gauss\\
AF moment flux from shared points & $N+1$ Lobatto & $N+1$ Lobatto\\
\bottomrule
\end{tabular}
\end{table}

\section{Numerical results}
\label{sec:results}
In the following we present some numerical results obtained for the Euler equations of compressible gasdynamics using the ideal gas equation of state with $\gamma=1.4$ unless stated otherwise. The moving vortex and the
Gresho vortex use the corner-normal split \eqref{eq:split}. The potential flow around a cylinder, the Ringleb tests and the flows around the NACA airfoil, all run on curvilinear meshes, use the transport--acoustic update of Section~\ref{sec:pvsid} with the boundary terms of
Section~\ref{sec:wallpatch}. Both updates have been tried on smooth and on discontinuous problems, the two vortices and the circular explosion, Noh
and Sedov problems, and both work in practice, see also Section~\ref{sec:sod}.

\subsection{Isentropic vortex}
\label{sec:vortex}

\begin{figure}[!htbp]
\centering
\includegraphics[trim=12 12 12 12,clip,width=0.55\textwidth]{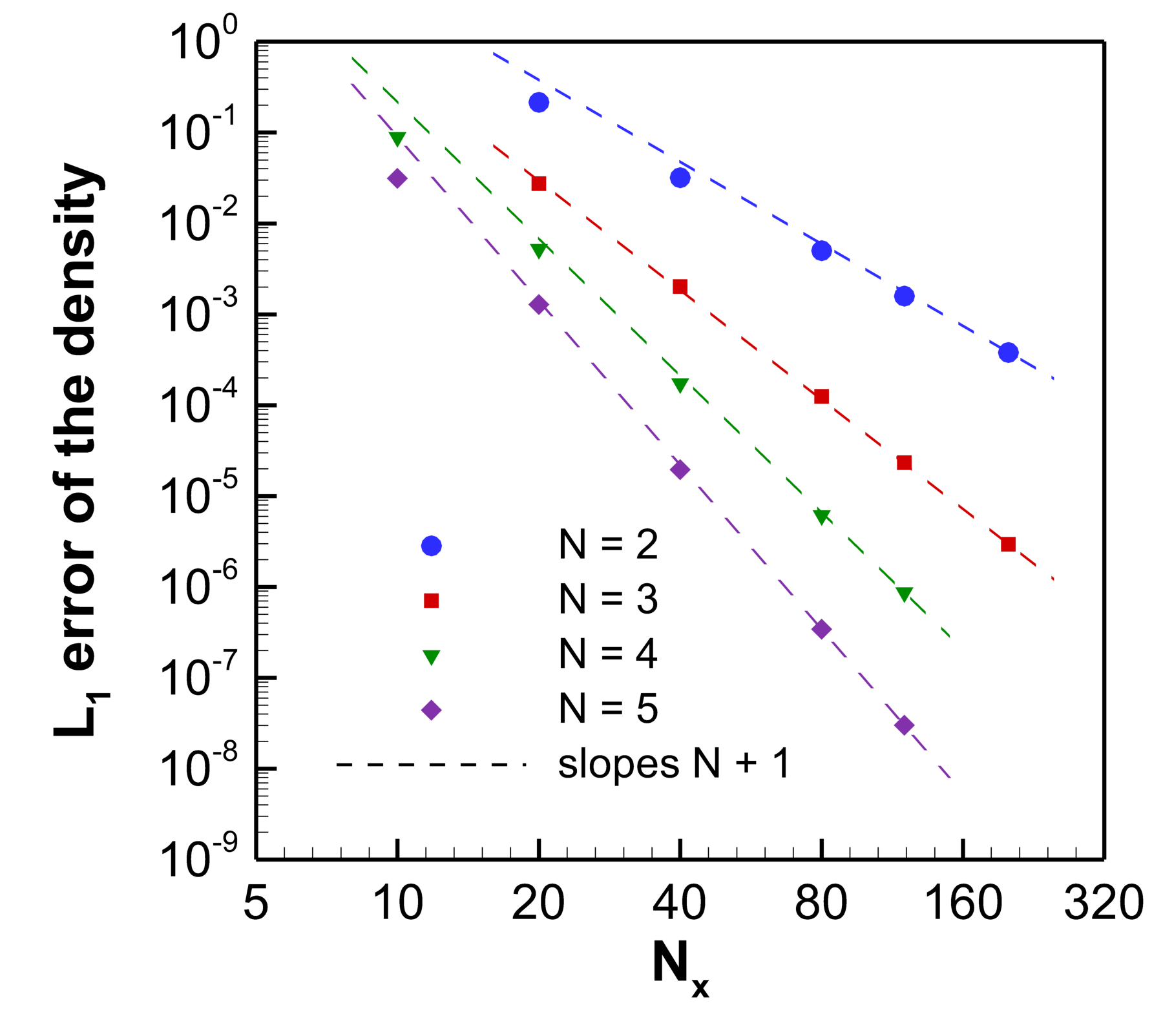}
\caption{Moving isentropic vortex with $\ve v_0 = (1,1)$ on the periodic domain $[-10,10]^2$ at $t = 1$: $L_1$ errors
of the density of Table~\ref{tab:vortex} against the number $N_x$ of elements along each edge of the domain for $N = 2, 3, 4, 5$ (symbols) and reference slopes of the order $N+1$ through the finest mesh (dashed
lines).}
\label{fig:vortexconv}
\end{figure}

 The first test is the isentropic vortex of Hu and Shu \cite{HuShu1999} in the
plane, which is transported with the constant background velocity $\ve v_0 = (u_0, v_0)$. With the center $\ve x_c =
(x_c, y_c)$ of the vortex at the initial time, the exact solution at the time $t$ is, with the coordinates $\tilde x =
x - x_c - u_0 t$ and $\tilde y = y - y_c - v_0 t$
relative to the center of the vortex, $r^2 = \tilde x^2 + \tilde y^2$ and the vortex strength $\epsilon = 5$,
\begin{equation}
  u  =  u_0 - \frac{\epsilon}{2 \pi}\, e^{\halb (1 - r^2)}\, \tilde y, \quad
  v = v_0 + \frac{\epsilon}{2 \pi}\, e^{\halb (1 - r^2)}\, \tilde x, \quad
  T  =  1 - \frac{(\gamma - 1)\, \epsilon^2}{8 \gamma \pi^2}\, e^{1 - r^2}, \quad 
  \rho = T^{\frac{1}{\gamma - 1}}, \quad p = T^{\frac{\gamma}{\gamma - 1}}.
  \label{eq:vortex}
\end{equation}
For $\ve v_0 = 0$ the vortex is a stationary solution of the Euler equations. The convergence study of this section uses
the moving vortex with $\ve v_0 = (1,1)$ in the domain $\Omega = [-10,10]^2$ with periodic boundary conditions in both
directions. The initial center of the vortex is $\ve x_c = (-0.5,-0.5)$, so that the vortex is transported along the
diagonal of the domain and the center is in $(0.5,0.5)$ at the final time $t = 1$. The
vortex \eqref{eq:vortex} does not have compact support and is therefore not periodic; the domain is chosen large enough so that the jump of the exact solution across the periodic boundaries is below the rounding errors. The computations are run on a sequence of refined unstructured meshes with $N_x$ elements along each edge of the domain,
using the discontinuous Galerkin version of the space-time predictor and of the point value update in time and $N+1$ iterations of \eqref{eq:picard}. The time step is \eqref{eq:dt} with $C
\nu_N = 0.25$ for $N = 2$ and $N = 3$, with $C \nu_N = 0.15$ for $N = 4$ and with $C \nu_N = 0.1$ for $N = 5$.
The errors of the density with respect to the exact solution \eqref{eq:vortex} are listed in Table~\ref{tab:vortex}, together with the observed numerical convergence orders. The obtained $L_1$ errors as a function of $N_x$ are shown in Figure~\ref{fig:vortexconv}. The observed orders are close to the designed order $N+1$ of the scheme in most cases.

\begin{table}[!htbp]
\centering
\caption{Moving isentropic vortex with $\ve v_0 = (1,1)$ on the periodic domain $[-10,10]^2$ at $t = 1$: errors of the
density and observed orders of convergence of the ADER-AF scheme with the discontinuous Galerkin version in time on meshes with $N_x$ elements along each edge of the domain and $N_E$
triangles.}
\label{tab:vortex}
\setlength{\tabcolsep}{5pt}
\begin{tabular}{lrrcccccc}
\toprule
$N$ & $N_x$ & $N_E$ & $L_1$ & order & $L_2$ & order & $L_\infty$ & order \\
\midrule
\input{figures/tab_vortex_convergence.tex}
\end{tabular}
\end{table}

\subsection{Flow around a circular cylinder at low Mach number}
\label{sec:cylinder}

\begin{figure}[!htbp]
\centering
\includegraphics[trim=12 12 12 12,clip,width=\textwidth]{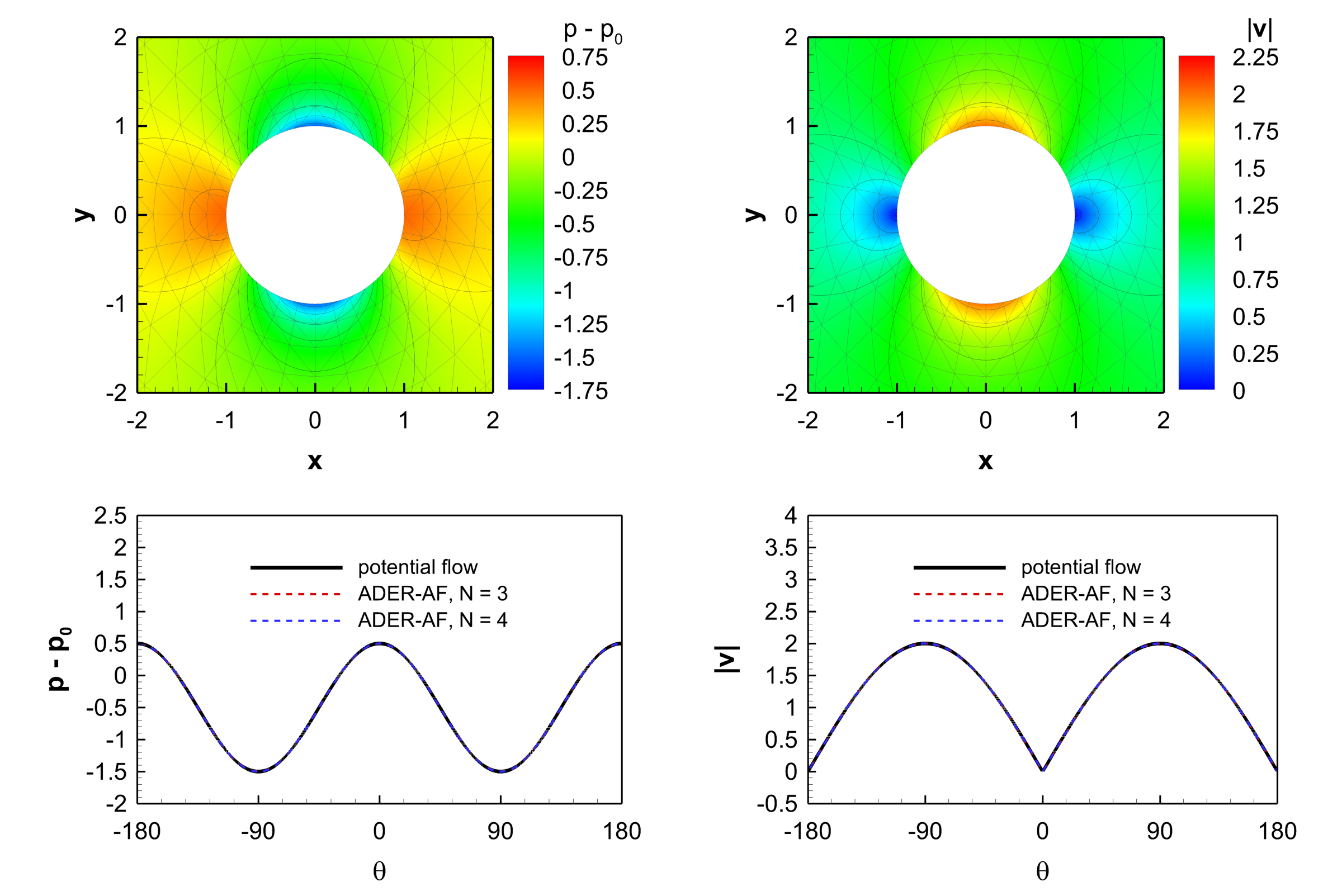}
\caption{Flow around a circular cylinder at $M = 0.01$, ADER-AF scheme with isoparametric active flux elements at the
wall, $t = 2$: pressure $p - p_0$ (left) and velocity magnitude (right). Top: $N = 3$ with the computational mesh (thin
grey lines); the contour lines (black) are $-1.625, -1.375, \dots, 0.625$ for the pressure and $0.125, 0.375, \dots,
2.125$ for the velocity magnitude. Bottom: on the wall against the polar angle $\theta$ in degrees, potential flow
\eqref{eq:potflow} (thick black line) and ADER-AF scheme for $N = 3$ and $N = 4$ (dashed lines).}
\label{fig:cylinder}
\end{figure}

The second test is the flow around a circular cylinder of radius one centered in the origin at a low Mach number of $M = 0.01$. The initial condition and the exterior state of the far field boundary are the incompressible potential
flow with the free stream velocity $\mathbf{v}_\infty = (1,0)$,
\begin{equation}
  u = 1 - \frac{x^2 - y^2}{r^4}, \qquad v = - \frac{2 x y}{r^4}, \quad 
  p = p_0 + \halb \left( 1 - u^2 - v^2 \right), \quad \rho = \left( \frac{p}{p_0} \right)^{\frac{1}{\gamma}}, \quad
  p_0 = \frac{1}{\gamma M^2},
  \label{eq:potflow}
\end{equation}
with $r^2 = x^2 + y^2$. This is an exact stationary solution of the compressible Euler equations in the limit $M \to 0$. On the cylinder surface at $r = 1$ it has the
velocity magnitude $|\mathbf{v}| = 2\, |\sin \theta|$ and the pressure perturbation is $p - p_0 = \halb (1 - 4 \sin^2 \theta)$, with the polar angle
$\theta$. The domain is the annulus $1 \le r \le 20$ with a mesh of $960$ triangles that has $32$ edges on the cylinder.
The cylinder is a solid wall. The $32$ elements with an edge on the wall are isoparametric,
with the circle as the curve $\ve g$ in \eqref{eq:blend}, and in these elements the quadrature rules are those of the curved
elements in Table~\ref{tab:wallquadrature}. All elements, also the isoparametric ones, are active flux elements: there
are no DG elements in this computation. The point values are updated with the transport--acoustic update of Section~\ref{sec:pvsid} and
the boundary terms of Section~\ref{sec:wallpatch}, with $\ve v \cdot \ve n = 0$ in the points of the wall. The outer circle is a far
field boundary. The time step is given by \eqref{eq:dt} with $C\, \nu_N = 0.1$, and the final time $t = 2$ is reached
after $19\,120$ time steps at $M = 0.01$, for $N = 3$ and for $N = 4$. The scheme is unlimited.
Figure~\ref{fig:cylinder} shows the pressure and the velocity magnitude at the time $t = 2$ for $N = 3$ and $M =
0.01$ and compares the pressure and the velocity magnitude on the wall with the potential flow
\eqref{eq:potflow}. At $M = 0.01$ the solution agrees very well with the potential flow, which is the limit for $M \to 0$. The solution is symmetric with respect to both axes, and no spurious wake forms behind the cylinder. 

\subsection{Flow around a NACA 0012 airfoil}
\label{sec:naca}

The first test of this subsection is the inviscid flow around a NACA 0012 airfoil at an angle of attack of $\alpha = 4^\circ$ and the low Mach number $M = 0.01$. The airfoil has the chord one, the leading edge in the origin and the chord on the $x$ axis, and its
surface is given by,
\begin{equation}
  y = \pm \frac{3}{5} \left( 0.2969 \sqrt{x} - 0.1260\, x - 0.3516\, x^2 + 0.2843\, x^3 - 0.1036\, x^4 \right), \qquad
  0 \le x \le 1.
  \label{eq:naca}
\end{equation}
The last coefficient is set to $-0.1036$ instead of the value $-0.1015$ of the original formula of the four-digit NACA series
\cite{AbbottvonDoenhoff1959}. With it the five coefficients sum to zero, so that $y(1) = 0$, i.e.\ the trailing edge is closed and sharp at $x = 1$, while the thickness of $12$ per cent and its position $x = 0.30$ are kept. The original formula instead leaves a blunt trailing edge.

\paragraph{Reference solution} For $M \to 0$ the flow tends to the incompressible potential flow around the airfoil with
the free stream velocity $\ve v_\infty = (\cos \alpha, \sin \alpha)$. We compute it with a continuous finite element
method for the stream function $\psi$, $\ve v = (\partial_y \psi, -\partial_x \psi)$,
\begin{equation}
  \begin{gathered}
    \Delta \psi = 0 \ \ \text{outside the airfoil}, \qquad \psi = \psi_w \ \ \text{on the airfoil}, \\
    \psi = y \cos \alpha - x \sin \alpha \ \ \text{on the circle } |\ve x - (\tfrac12, 0)| = 2000,
  \end{gathered}
  \label{eq:stream}
\end{equation}
where the constant $\psi_w$ is fixed by the Kutta condition. If $\beta$ is the exterior fluid angle at the
trailing edge, the first corner mode of the stream function is proportional to
$r^{\pi/\beta}\sin(\pi\theta/\beta)$ in local polar coordinates. Its velocity is unbounded.
We fit the first four corner modes to the computed normal derivative of the stream function on the two
wall sides and choose $\psi_w$ so that the leading coefficient vanishes.
The second mode, proportional to $r^{2\pi/\beta}\sin(2\pi\theta/\beta)$, remains: since $\pi < \beta < 2\pi$ its
velocity vanishes at the trailing edge, while its velocity gradient, proportional to $r^{2\pi/\beta - 2}$, is
unbounded. The potential flow therefore still has a corner singularity at the trailing edge.
The elements are isoparametric elements of degree three on a mesh of $49\,580$ triangles with $980$ edges on the airfoil
and the edge length $10^{-6}$ at the trailing edge. The lift coefficient of the reference solution is $c_L = 0.482633$ from the circulation and
$0.482628$ from the pressure on the wall; the panel method of Hess and Smith \cite{HessSmith1967} gives $0.482633$. The
moment coefficient about the quarter chord point is $c_M = -0.005438$ (positive nose up), the smallest pressure
coefficient on the wall $c_p = -1.5383$, and the drag coefficient is zero.

\begin{figure}[!htbp]
\centering
\includegraphics[trim=12 12 12 12,clip,width=0.62\textwidth]{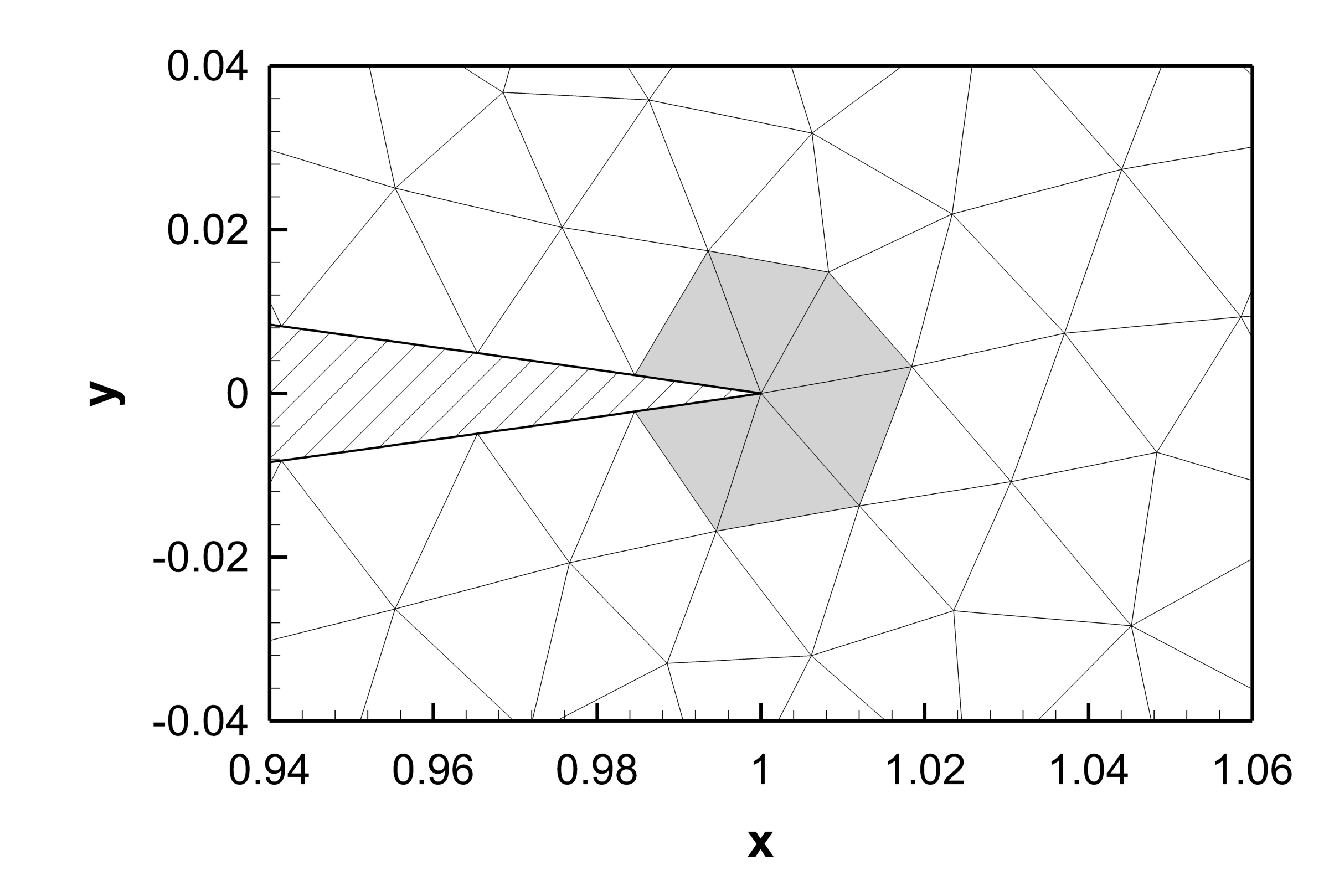}
\caption{Mesh of the NACA 0012 airfoil with $2132$ triangles, zoom around the sharp
trailing edge $(1, 0)$: the DG elements that contain the trailing-edge vertex (light grey) and the active flux
elements (white).}
\label{fig:DG_corner}
\end{figure}

In order to properly take this singularity into account, we have chosen to relax a bit the continuity constraint on the solution and hence to add a small layer of DG-type elements at the trailing edge. In the actual calculation we show, this was done on 6 elements, see Figure \ref{fig:DG_corner}. This choice also shows the flexibility of our framework. Another solution would have been to do mesh refinement. 

The computational mesh used for the simulation has $2132$ triangles with $25$ edges on each side of the airfoil, of the length $0.009$ at the leading edge and $0.014$ at the trailing edge, growing away from the airfoil up to $0.06$; the outer boundary is the circle of radius $20$ around $(\frac12, 0)$ and is a far field boundary. The initial condition and the exterior state of the far field are the potential flow of \eqref{eq:stream} with the pressure and the density of \eqref{eq:potflow}, $p = p_0 + \halb (1 - |\ve v|^2)$, $\rho = (p / p_0)^{1/\gamma}$, $p_0 = 1/(\gamma M^2)$. The airfoil is a solid wall; 
the $50$ elements with an edge on the airfoil are isoparametric, with the airfoil \eqref{eq:naca}, parametrized by $\zeta = \pm \sqrt{x}$, as the curve
$\ve g$ in \eqref{eq:blend}; the mesh has vertices at the leading and the trailing edge. All elements are active flux elements except for the six DG triangles incident to the sharp trailing edge and which are needed to resolve the corner singularity of the potential flow properly.
The shared point values are advanced with the transport--acoustic update of Section~\ref{sec:pvsid} and the
boundary terms of Section~\ref{sec:wallpatch}.
The numerical flux on the DG edges, in the AF--DG interface fluctuation \eqref{eq:afwallpatch} and
at the wall is the Osher-type flux \eqref{eq:dot}. We use the unlimited scheme with $N=4$, $C\nu_N=0.1$ and the quadrature of
Table~\ref{tab:wallquadrature}. The final time $t=0.25$ is reached in $65\,025$ steps.

The pressure coefficient is $c_p = 2 (p - p_0) / (\rho_\infty |\ve v_\infty|^2) = 2 (p - p_0)$.
The wall pressure, computed from the trace of the conserved variables, gives the lift, drag and moment
coefficients. The error over a part $\Gamma$ of the airfoil is measured by
\begin{equation}
  e_\Gamma = \left( \frac{1}{|\Gamma|} \int \limits_\Gamma \bigl( c_p - c_{p,\mathrm{ref}} \bigr)^2 \dd s \right)^{1/2},
  \label{eq:nacaerr}
\end{equation}
with the arc length $s$, for the whole airfoil, the leading edge $x \le 0.05$, the part $0.05 \le x \le 0.98$ and the
trailing edge $x \ge 0.98$, each on both sides.

\begin{figure}[!htbp]
\centering
\includegraphics[trim=12 12 12 12,clip,width=\textwidth]{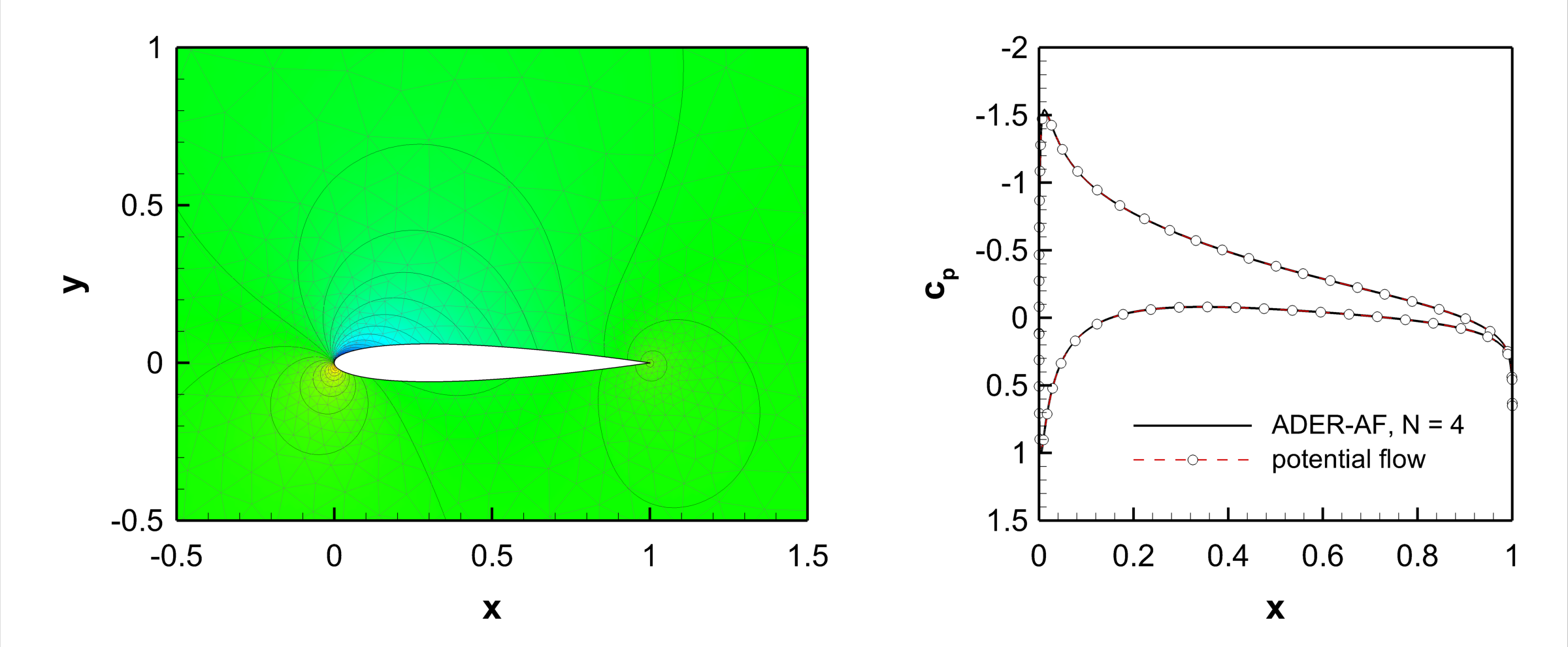}
\caption{Flow around the NACA 0012 airfoil at $M = 0.01$, $\alpha = 4^\circ$, ADER-AF scheme with $N = 4$, active flux
elements at the wall and six DG elements around the trailing edge, $t = 0.25$. Left: pressure coefficient $c_p$, colours
from $-1.6$ (blue) to $1.6$ (red), with the computational mesh (thin lines); the contour lines are $c_p = -1.55, -1.45,
\dots, 1.55$. Right: $c_p$ on the wall (both
sides) against $x$, ADER-AF scheme (continuous line) and incompressible potential flow \eqref{eq:stream} (open circles
and thin dashed line).}
\label{fig:naca}
\end{figure}

Figure~\ref{fig:naca} shows the pressure field and the wall pressure. The lift and wall pressure agree closely with the incompressible reference
(Table~\ref{tab:naca}). The largest wall-pressure errors occur at the sharp trailing edge, where the reference
solution has a stagnation point with an unbounded pressure gradient.

\begin{table}[!htbp]
\centering
\caption{Flow around the NACA 0012 airfoil at $\alpha = 4^\circ$, ADER-AF scheme with $N = 4$ on the mesh with $2132$
triangles and $50$ wall edges at $t=0.25$, with six DG elements at the trailing edge.
Aerodynamic coefficients, minimum wall pressure coefficient and wall-pressure errors \eqref{eq:nacaerr}
relative to the incompressible potential flow \eqref{eq:stream}.}
\label{tab:naca}
\small\setlength{\tabcolsep}{4pt}
\begin{tabular}{lcc}
\toprule
 & Potential flow & $M=0.01$ \\
\midrule
$c_L$ & $0.48263$ & $0.48212$ \\
$c_D$ & $0$ & $-5.1\cdot10^{-5}$ \\
$c_M$ & $-0.00544$ & $-0.00521$ \\
$\min c_p$ & $-1.5383$ & $-1.5408$ \\
\midrule
$e_\Gamma$, whole airfoil &  & $1.8\cdot10^{-3}$ \\
$e_\Gamma$, $x \le 0.05$ &  & $2.2\cdot10^{-3}$ \\
$e_\Gamma$, $0.05 \le x \le 0.98$ &  & $2.9\cdot10^{-4}$ \\
$e_\Gamma$, $x \ge 0.98$ &  & $1.23\cdot10^{-2}$ \\
\bottomrule
\end{tabular}
\end{table}

\paragraph{Transonic flow} As a test with shocks at a curved wall we compute the transonic AGARD case \cite{AGARD_AR211} of the NACA 0012
airfoil, $M = 0.8$ and $\alpha = 1.25^\circ$, with the profile \eqref{eq:naca}. In the inviscid flow a strong shock
stands on the upper side of the airfoil and a weak shock on the lower side. The reference data are the wall pressure
coefficients of Yee \cite{Yee1986}, computed with an implicit TVD scheme and digitized from her Figure 3, those of
Anderson, Thomas and van Leer \cite{AndersonThomasvanLeer1986} and of Djavareshkian \cite{Djavareshkian2005}, digitized from Figure 11
of \cite{Djavareshkian2005}, and the lift, drag and moment coefficients of Table 3 of \cite{Djavareshkian2005}, which also
quotes Rizzi \cite{Rizzi1984}, Zhou and Davidson \cite{ZhouDavidson1995} and Jameson and Martinelli \cite{JamesonMartinelli1998}.

The mesh has $4726$ triangles with $37$ edges on each side of the airfoil, of the length $0.010$ at the leading edge,
$0.016$ at the trailing edge and at most $0.030$. Away from the airfoil the edge length grows with the distance, except in two
boxes around the expected shocks. The outer boundary is the circle
of radius $20$ around $(\frac12, 0)$. The $74$ elements with an edge on the airfoil are isoparametric. At this Mach
number the circulation of the incompressible potential flow \eqref{eq:stream} is far from the circulation of the
transonic flow, and the exterior state of the far field is the free stream with the point vortex of the compressible
linear theory \cite{ThomasSalas1986},
\begin{equation}
  u = \cos \alpha + \frac{\Gamma \beta}{2 \pi r}\, \frac{\sin \theta}{1 - M^2 \sin^2 (\theta - \alpha)}, \qquad
  v = \sin \alpha - \frac{\Gamma \beta}{2 \pi r}\, \frac{\cos \theta}{1 - M^2 \sin^2 (\theta - \alpha)}, \qquad
  \Gamma = \halb\, c_L(t),
  \label{eq:farvortex}
\end{equation}
with $\beta = \sqrt{1 - M^2}$, the polar coordinates $(r, \theta)$ around the quarter chord point $(\frac14, 0)$ and the
lift coefficient $c_L(t)$ of the wall pressure at the beginning of every time step. Density and pressure follow from
the total enthalpy and the entropy of the free stream, $c^2 = 1/M^2 + \frac{\gamma - 1}{2} (1 - u^2 - v^2)$, $p = p_0
(M^2 c^2)^{\gamma/(\gamma - 1)}$ and $\rho = (p / p_0)^{1/\gamma}$.

The initial data are computed with the second-order MUSCL-Hancock scheme \cite{Toro2009} with the limiter of Barth
and Jespersen \cite{BarthJespersen1989} on the mesh refined twice ($18\,904$ triangles) up to $t = 100$. Its continuous piecewise linear field of the vertex values gives the point values and the moments of the active flux scheme. The ADER-AF
scheme uses the degree $N = 3$, the factor $C \nu_N = 0.1$ in \eqref{eq:dt}, the transport--acoustic update with the boundary terms of
Section~\ref{sec:wallpatch} and the six DG elements around the trailing edge, and the limiter of
Section~\ref{sec:limiter} with the shock sensor \eqref{eq:cornersensor} with the threshold $\kappa = 0.05$ as troubled
cell indicator, the oscillation-eliminating damping and the positivity limiter.

\begin{figure}[!htbp]
\centering
\includegraphics[trim=12 12 12 12,clip,width=\textwidth]{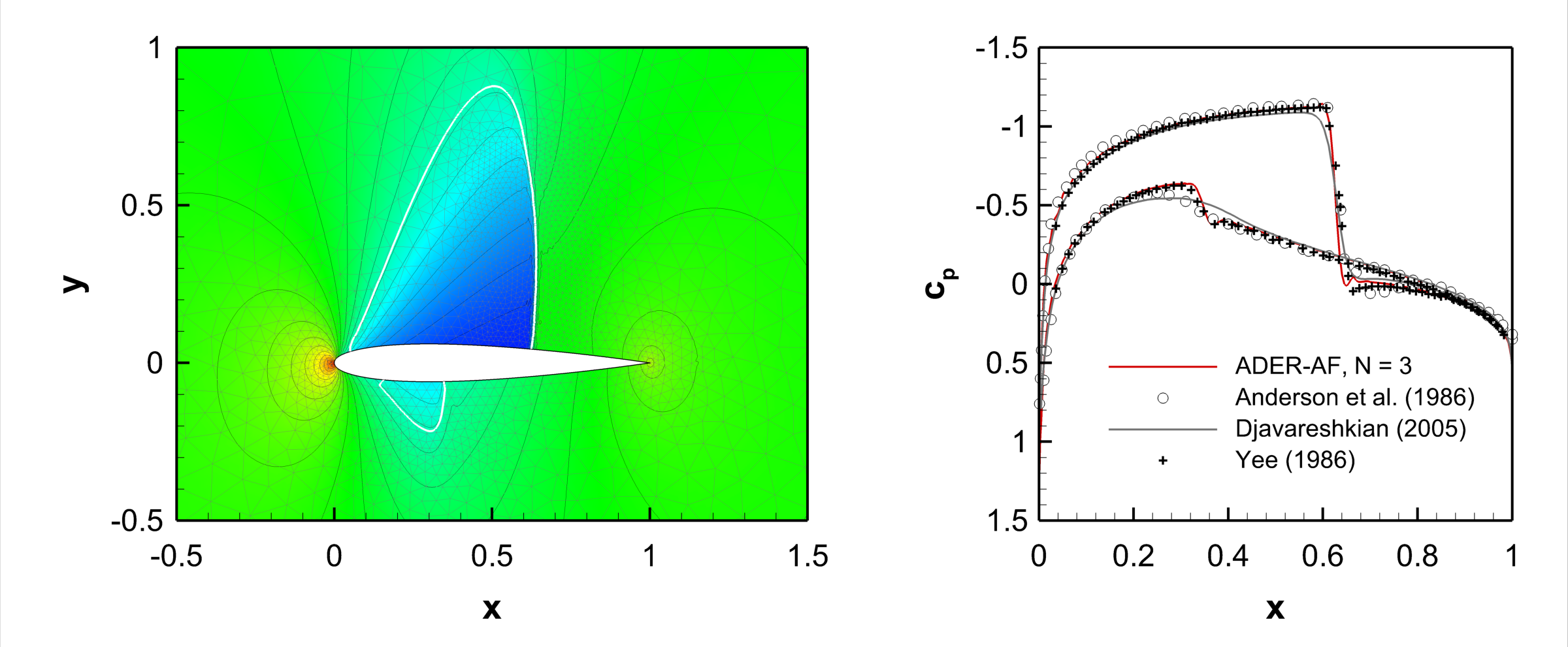}
\caption{Transonic flow around the NACA 0012 airfoil, $M = 0.8$, $\alpha = 1.25^\circ$, limited ADER-AF scheme with $N =
3$ on the mesh with $4726$ triangles at $t = 50$. Left: pressure coefficient $c_p$, colours from $-1.2$ (blue) to
$1.2$ (red), contour lines $c_p = -1.15, -1.05, \dots, 1.15$ (black), the sonic line $M = 1$ (white) and the mesh (thin
lines). Right: $c_p$ on the wall, ADER-AF scheme (red line) against the data of Anderson, Thomas and
van Leer \cite{AndersonThomasvanLeer1986} (circles) and of Djavareshkian (grey line) from \cite{Djavareshkian2005}, and
the solution of Yee \cite{Yee1986} (small crosses, digitized from her Figure 3).}
\label{fig:nacatrans}
\end{figure}

\begin{figure}[!htbp]
\centering
\includegraphics[trim=12 12 12 12,clip,width=\textwidth]{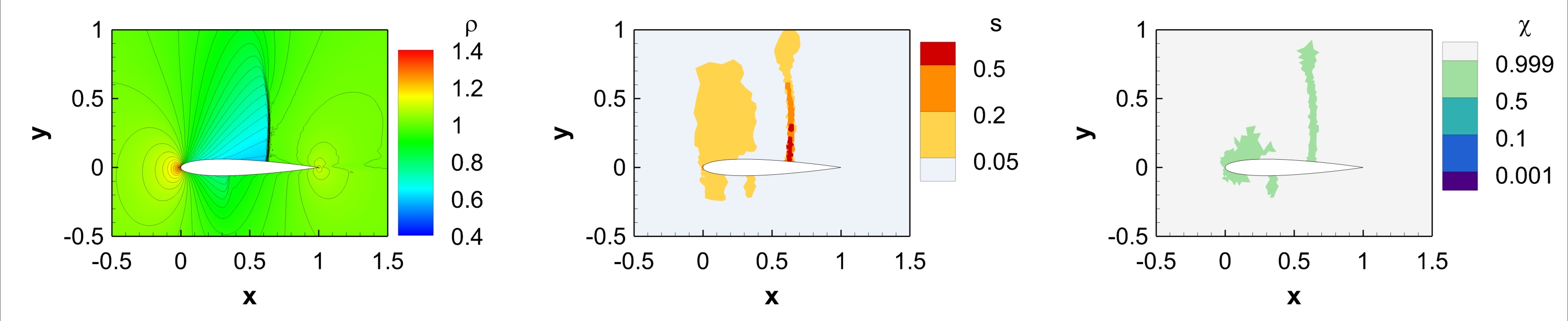}
\caption{Transonic flow around the NACA 0012 airfoil, $M = 0.8$, $\alpha = 1.25^\circ$, $N = 3$, $t = 50$: density
(left), shock sensor $s$ of the elements (middle) and oscillation-eliminating coefficient $\chi$ of the troubled elements
in the last time step, $\chi = 1$ elsewhere (right).}
\label{fig:nacatranslim}
\end{figure}

Figures~\ref{fig:nacatrans} and \ref{fig:nacatranslim} and Table~\ref{tab:nacatrans} show the solution at $t = 50$.
The pressure
coefficient on the wall agrees very well with the reference solutions, in particular with that of Yee \cite{Yee1986},
and the upper shock is resolved within one element of the wall. The lift coefficient agrees closely with that of
Djavareshkian \cite{Djavareshkian2005} and lies at the lower end of the published values, about $10\,\%$ below that of Jameson
and Martinelli \cite{JamesonMartinelli1998}; the drag coefficient lies within their range, and the moment coefficient is close to
that of \cite{Djavareshkian2005}. The shock sensor is active at the shocks and in the expansion regions above and below the leading
edge.

\begin{table}[!htbp]
\centering
\caption{Transonic flow around the NACA 0012 airfoil, $M = 0.8$, $\alpha = 1.25^\circ$: lift, drag and moment
coefficients (quarter chord point, positive nose up). The reference values are those of Table 3 of
\cite{Djavareshkian2005}, the last row is taken from Table 4 of \cite{DjavareshkianBaheri2004}.}
\label{tab:nacatrans}
\begin{tabular}{lccc}
\toprule
 & $c_L$ & $c_D$ & $c_M$ \\
\midrule
ADER-AF, $N = 3$, $t = 50$                       & $0.3289$ & $0.0232$ & $-0.0316$ \\
MUSCL-Hancock, initial data, $t = 100$          & $0.3311$ & $0.0221$ & $-0.0320$ \\
\midrule
Rizzi \cite{Rizzi1984}                         & $0.3513$ & $0.0230$ & $-0.0377$ \\
Zhou and Davidson \cite{ZhouDavidson1995}      & $0.3575$ & $0.0220$ & $-0.0375$ \\
Jameson and Martinelli \cite{JamesonMartinelli1998} & $0.3654$ & $0.0232$ & --- \\
Djavareshkian \cite{Djavareshkian2005}           & $0.3281$ & $0.0255$ & $-0.0320$ \\
Djavareshkian and Baheri Islami \cite{DjavareshkianBaheri2004} & $0.3346$ & $0.0248$ & $-0.0412$ \\
\bottomrule
\end{tabular}
\end{table}

\paragraph{Supersonic flow} As a test with a detached bow shock we compute the supersonic flow around the NACA 0012
airfoil at $M = 1.2$ and $\alpha = 7^\circ$, case (d) of Yee \cite{Yee1986} and one of the airfoil test cases of the
AGARD Fluid Dynamics Panel Working Group 07 \cite{AGARD_AR211}. A bow shock stands in front of the leading edge, the flow behind it is
subsonic only in a pocket around the leading edge, and two oblique shocks leave the trailing edge, a strong one on the
upper side and a weak one on the lower side. The reference is the wall pressure coefficient of Yee
\cite{Yee1986}, digitized from her Figure 6; no lift and drag coefficients are given there.

\begin{figure}[!htbp]
\centering
\includegraphics[trim=12 12 12 12,clip,width=\textwidth]{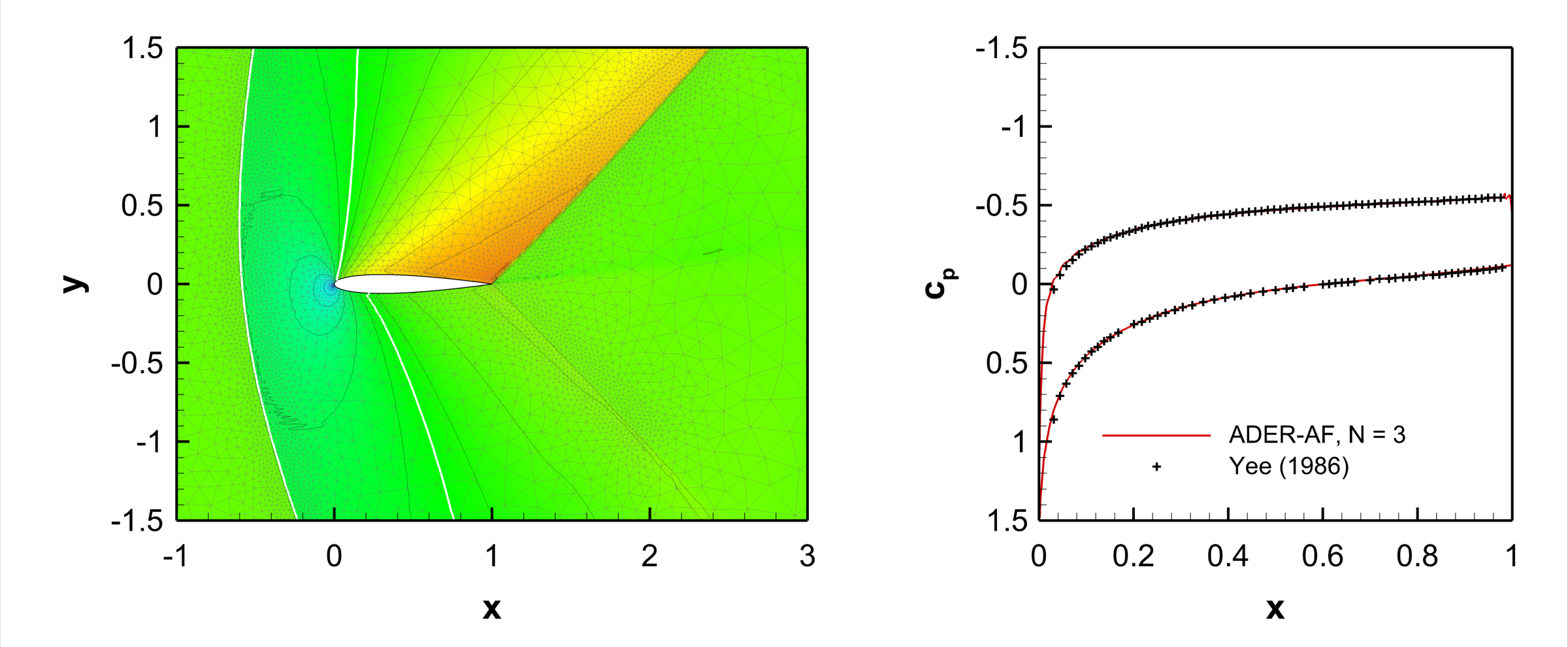}
\caption{Supersonic flow around the NACA 0012 airfoil, $M = 1.2$, $\alpha = 7^\circ$, limited ADER-AF scheme with $N =
3$ on the mesh with $13\,122$ triangles at $t = 30$. Left: Mach number, colours from $0$ (blue) to $2$ (red), contour
lines $M = 0.05, 0.15, \ldots, 1.95$ (black), the sonic line $M = 1$ (white) and the mesh (thin lines). Right: pressure coefficient $c_p$ on the wall,
ADER-AF scheme (red line) against the solution of Yee \cite{Yee1986} (small crosses, digitized from her
Figure 6).}
\label{fig:nacasup}
\end{figure}

The mesh has $13\,122$ triangles. The edges on the airfoil, the isoparametric elements and the outer boundary are
those of the transonic mesh. We refine along the shocks identified on a coarser mesh (Figure~\ref{fig:nacasup}).
Since the free stream is supersonic, the exterior state of the far field is
the free stream itself. As in \cite{Yee1986} the computation starts from the uniform free stream: the initial data are
computed with the MUSCL-Hancock scheme of the transonic case on the mesh refined in the same way ($52\,488$ triangles). The ADER-AF scheme uses the parameters of the transonic case.

\begin{figure}[!htbp]
\centering
\includegraphics[trim=12 12 12 12,clip,width=\textwidth]{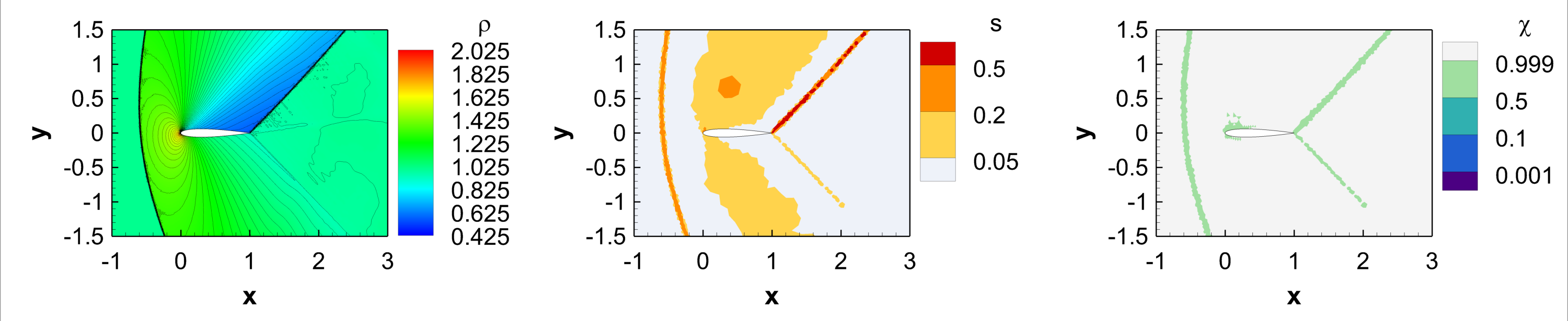}
\caption{Supersonic flow around the NACA 0012 airfoil, $M = 1.2$, $\alpha = 7^\circ$, $N = 3$, $t = 30$: density
(left), shock sensor $s$ of the elements (middle) and oscillation-eliminating coefficient $\chi$ of the troubled elements
in the last time step, $\chi = 1$ elsewhere (right).}
\label{fig:nacasuplim}
\end{figure}

Figures~\ref{fig:nacasup} and \ref{fig:nacasuplim} show the solution at $t = 30$. The pressure coefficient on the wall agrees very
well with that of Yee \cite{Yee1986}, and the Mach number in Figure~\ref{fig:nacasup} shows the bow shock, the
subsonic region behind it and the two oblique shocks at the trailing edge as in Figure 6 of \cite{Yee1986}. The lift,
drag and moment coefficients are $c_L = 0.5225$, $c_D = 0.1566$ and $c_M = -0.1106$. The shock sensor marks the shocks
and, with small values and without noticeable damping, the expansion regions above and below the airfoil.

\subsection{Ringleb flow}
\label{sec:ringleb}

The Ringleb flow is one of the few exact solutions of the steady Euler equations for a smooth transonic flow
\cite{Chiocchia1985}; as in \cite{WangLiu2006,DumbserKaeserTitarevToro2007} we use it to measure the order of the scheme
in a domain bounded by curved walls. The solution is known in closed form in the hodograph plane. With the speed $V$,
the label $k$ of the streamline and the flow angle $\theta \in (0, \pi)$, $\sin \theta = V / k$, and with $\gamma = 1.4$,
\begin{equation}
  a = \sqrt{1 - \frac{\gamma - 1}{2}\, V^2}, \qquad \rho = a^{\frac{2}{\gamma - 1}}, \qquad p = \frac{\rho^\gamma}{\gamma},
  \qquad J = \frac{1}{a} + \frac{1}{3 a^3} + \frac{1}{5 a^5} - \frac{1}{2} \ln \frac{1 + a}{1 - a},
  \label{eq:ringleb1}
\end{equation}
where $a$ is the sound speed, and the point and the velocity are
\begin{equation}
  x = \frac{1}{2 \rho} \left( \frac{1}{V^2} - \frac{2}{k^2} \right) + \frac{J}{2}, \qquad
  y = \frac{\cos \theta}{k\, \rho\, V}, \qquad \ve v = V\, ( \cos \theta, \sin \theta ).
  \label{eq:ringleb2}
\end{equation}
In a given point $(x, y)$ the speed $V$ is the root of
\begin{equation}
  \left( x - \frac{J}{2} \right)^2 + y^2 - \frac{1}{4 \rho^2 V^4} = 0,
  \label{eq:ringlebV}
\end{equation}
which follows from \eqref{eq:ringleb2} with $\cos^2 \theta = 1 - V^2 / k^2$,
then $k^2 = 2 / \bigl( V^{-2} - 2 \rho\, (x - J/2) \bigr)$, $\theta = \arcsin (V/k)$ for $y \ge 0$ and $\theta = \pi -
\arcsin (V/k)$ for $y < 0$.

\begin{figure}[!htbp]
\centering
\includegraphics[trim=12 12 12 12,clip,width=\textwidth]{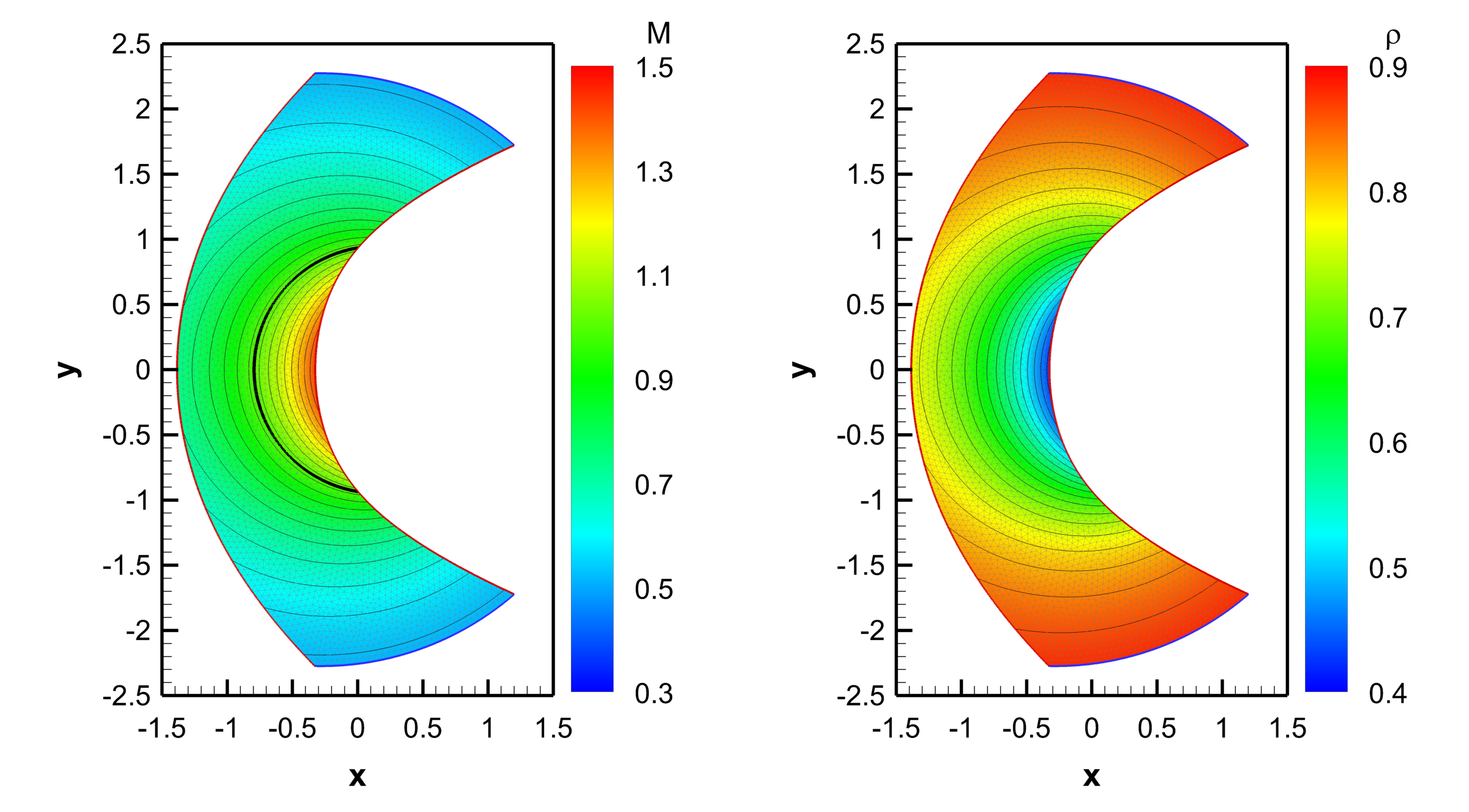}
\caption{Ringleb flow, $N = 4$, $h = 0.05$, $t = 0.1$: Mach number with the sonic line (thick black
line, left) and density (right) with the mesh (thin grey lines); walls red, caps blue.}
\label{fig:ringlebfields}
\end{figure}

As in \cite{DumbserKaeserTitarevToro2007}, the domain is bounded by the streamlines $k = 0.7$ (outer
wall) and $k = 1.2$ (inner wall) and by the two arcs of the isotach $V = 0.5$ between them, at $y < 0$ (inflow) and at
$y > 0$ (outflow), Figure~\ref{fig:ringlebfields}. The flow is accelerated along the inner wall up to the Mach number $1.42$ in its nose $(-0.325, 0)$, with a
supersonic region next to the inner wall; the outer wall is subsonic. The meshes are unstructured, with the nominal edge lengths $h = 0.2$, $0.1$, $0.05$ and $0.025$. Every triangle with two edges on the
boundary, that is in the four corners of the channel, is split at its centroid, so that no element has more than one
edge on the boundary. All elements with an edge on a wall or on a cap are isoparametric
elements with the mapping \eqref{eq:blend}: on a wall the curve $\ve g$ is the streamline \eqref{eq:ringleb2} with $k$
fixed and $\theta(s) = \theta_A + s\, (\theta_B - \theta_A)$, on a cap the isotach with $V = 0.5$ fixed and $k(s) = k_A +
s\, (k_B - k_A)$. All elements, also those at the walls and at the caps, are active flux elements; there are no DG
elements since there is no corner singularity to be resolved in this test. In the curved elements the degrees of freedom, the mass matrix and the predictor are those of
Section~\ref{sec:curved}. The far field caps, the slip condition at the walls, the lifting in the predictor and the
quadrature rules are those of Section~\ref{sec:wallpatch} and Table~\ref{tab:wallquadrature}.
The caps are weak far field boundaries (Section~\ref{sec:walls}): the exact solution is the exterior state of the flux
\eqref{eq:dot}, which upwinds the incoming and the outgoing characteristics. The initial condition is the exact solution: the point values are its values in the
nodes, the moments are computed with the quadrature rules of the elements. The degrees are $N = 3$ and $N = 4$, the
factor in \eqref{eq:dt} is $C\, \nu_N = 0.1$, the scheme is unlimited, and the final time $t = 0.1$ is reached after
$30$, $60$, $120$ and $230$ time steps on the four meshes.

Table~\ref{tab:ringleb} lists the errors of the density with respect to the exact solution at
$t = 0.1$ and the $L_1$ error of the initial condition, with the orders computed with the nominal edge length $h$, and
Figure~\ref{fig:ringlebfields} shows the Mach number and the density for $N = 4$ on the mesh with $h = 0.05$. The
initial projection converges with the order $N+1$, also in the curved elements. At $t = 0.1$ the observed order of convergence in $L_1$
approaches five for $N = 4$ and lies between $3.3$ and $3.7$ for $N = 3$; the largest errors lie in the curved elements
of the inner wall near the sonic points. 

\begin{table}[!htbp]
\centering
\caption{Ringleb flow at $t = 0.1$ with weak far field conditions on the caps: errors of the density and observed
orders of convergence on meshes with the nominal edge length $h$ and $N_E$ triangles, and $L_1$ error of the
initial condition at $t = 0$.}
\label{tab:ringleb}
\setlength{\tabcolsep}{4pt}
\begin{tabular}{llrcccccccc}
\toprule
$N$ & $h$ & $N_E$ & $L_1$ & order & $L_2$ & order & $L_\infty$ & order & $L_1$, $t = 0$ & order \\
\midrule
\input{figures/tab_ringleb_convergence.tex}
\end{tabular}
\end{table}

\subsection{Gresho vortex at low Mach numbers}
\label{sec:gresho}

Abgrall, Barsukow and Klingenberg \cite{AbgrallBarsukowKlingenberg2025} studied the Gresho vortex with a
semi-discrete Euler active flux scheme on Cartesian grids. Fully discrete Cartesian calculations include the
bicharacteristic method of Chudzik, Helzel and Luk\'a\v{c}ov\'a-Medvid'ov\'a \cite{ChudzikHelzelLukacova2024},
the acoustic evolution operator of Barsukow \cite{BarsukowEulerAcoustic2026} and the comparison of evolution
operators by Helzel and Porfetye \cite{HelzelPorfetye2026}. We use the same test to study
the behavior of the ADER-AF scheme on unstructured triangular meshes at low Mach numbers. The Gresho vortex is a
stationary solution of the Euler equations with the density $\rho = 1$, the azimuthal velocity $u_\phi$ and the pressure
\begin{equation}
  (u_\phi, p) = \left\{ \begin{array}{lll}
    \bigl( 5 r, & p_0 + \frac{25}{2} r^2 \bigr), & 0 \le r < 0.2, \\[1mm]
    \bigl( 2 - 5 r, & p_0 + \frac{25}{2} r^2 + 4 \left( 1 - 5 r + \ln (5 r) \right) \bigr), & 0.2 \le r < 0.4, \\[1mm]
    \bigl( 0, & p_0 - 2 + 4 \ln 2 \bigr), & r \ge 0.4,
  \end{array} \right. \qquad p_0 = \frac{1}{\gamma M^2} - \halb,
  \label{eq:gresho}
\end{equation}
where $r$ is the distance from the center of the domain. This is the setup of
\cite{BarsukowEdelmannKlingenbergMiczekRoepke2017} of the vortex of \cite{GreshoChan1990}. The largest velocity is one,
at $r = 0.2$, where the pressure is $1 / (\gamma M^2)$ and the sound speed is $1/M$, so that $M$ is the largest Mach number
of the flow; only the pressure $p_0$ in the center changes with $M$. The domain is $[-0.5,0.5]^2$ with periodic boundary conditions, the mesh has
$902$ triangles and the final time is $t = 1$, as usual for this test; the unlimited scheme is used, with $C \nu_N =
0.25$ for $N = 2$ and $C \nu_N = 0.15$ for $N = 3$. The Mach numbers are $M = 10^{-1}$ and $M = 10^{-2}$.

\begin{figure}[!htbp]
\centering
\includegraphics[trim=12 12 12 12,clip,width=0.8\textwidth]{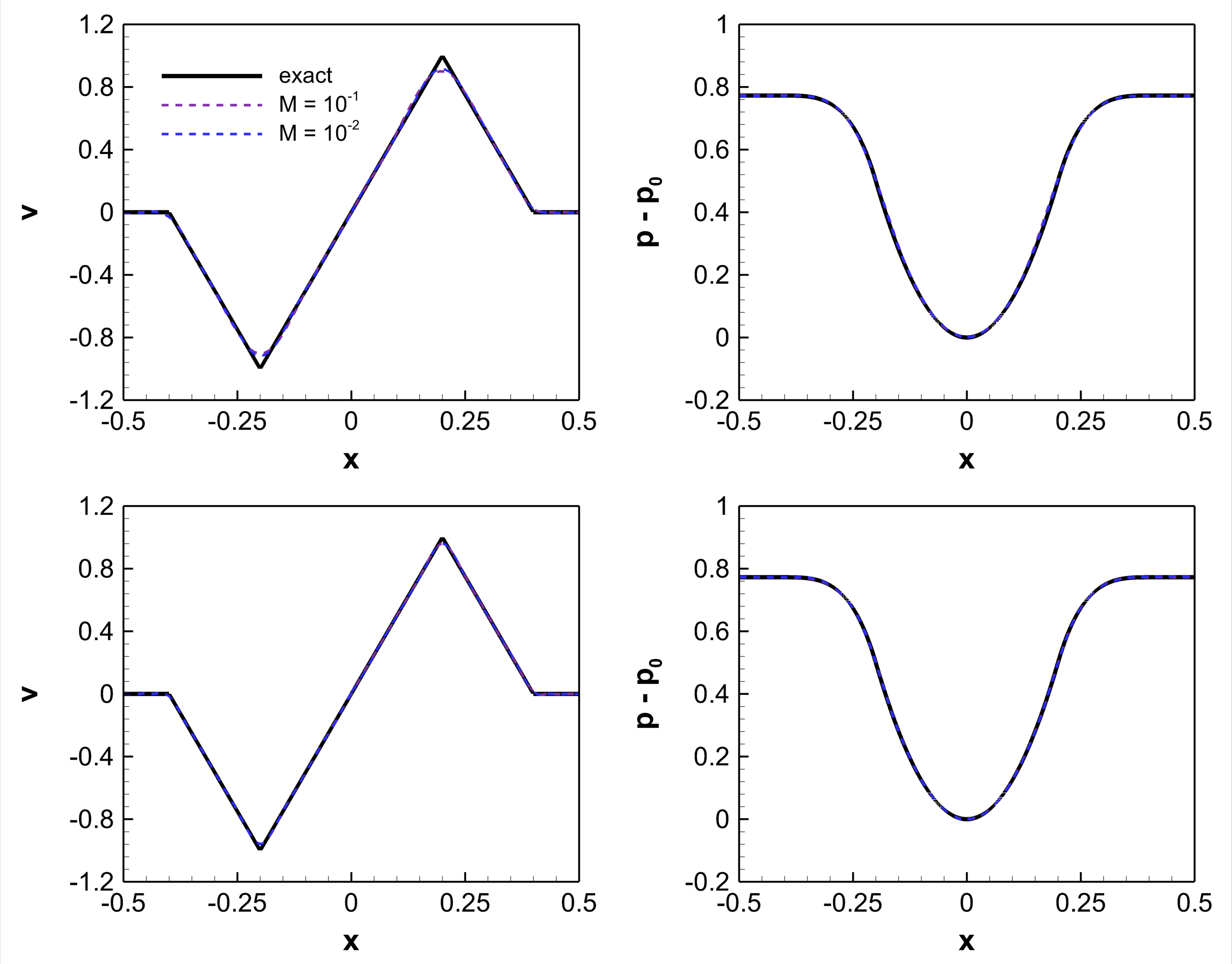}
\caption{Gresho vortex at $t = 1$, ADER-AF scheme on the mesh with $902$ triangles, cut along $y = 0$: transverse
velocity $v$ (left) and pressure perturbation $p - p_0$ (right) for $N = 2$ (top) and $N = 3$ (bottom), for the Mach
numbers $10^{-1}$ and $10^{-2}$ (dashed lines) and exact solution (solid line).}
\label{fig:greshocuts}
\end{figure}

Figure~\ref{fig:greshocuts} shows the transverse velocity $v$ and the pressure perturbation $p - p_0$ along the line
$y = 0$ for $N = 2$ and $N = 3$ and for the two Mach numbers, together with the exact solution; the profiles at the two
Mach numbers coincide at the scale of the figure.

\subsection{Circular explosion problem}
\label{sec:sod}

\begin{figure}[!htbp]
\centering
\includegraphics[trim=12 12 12 12,clip,width=0.85\textwidth]{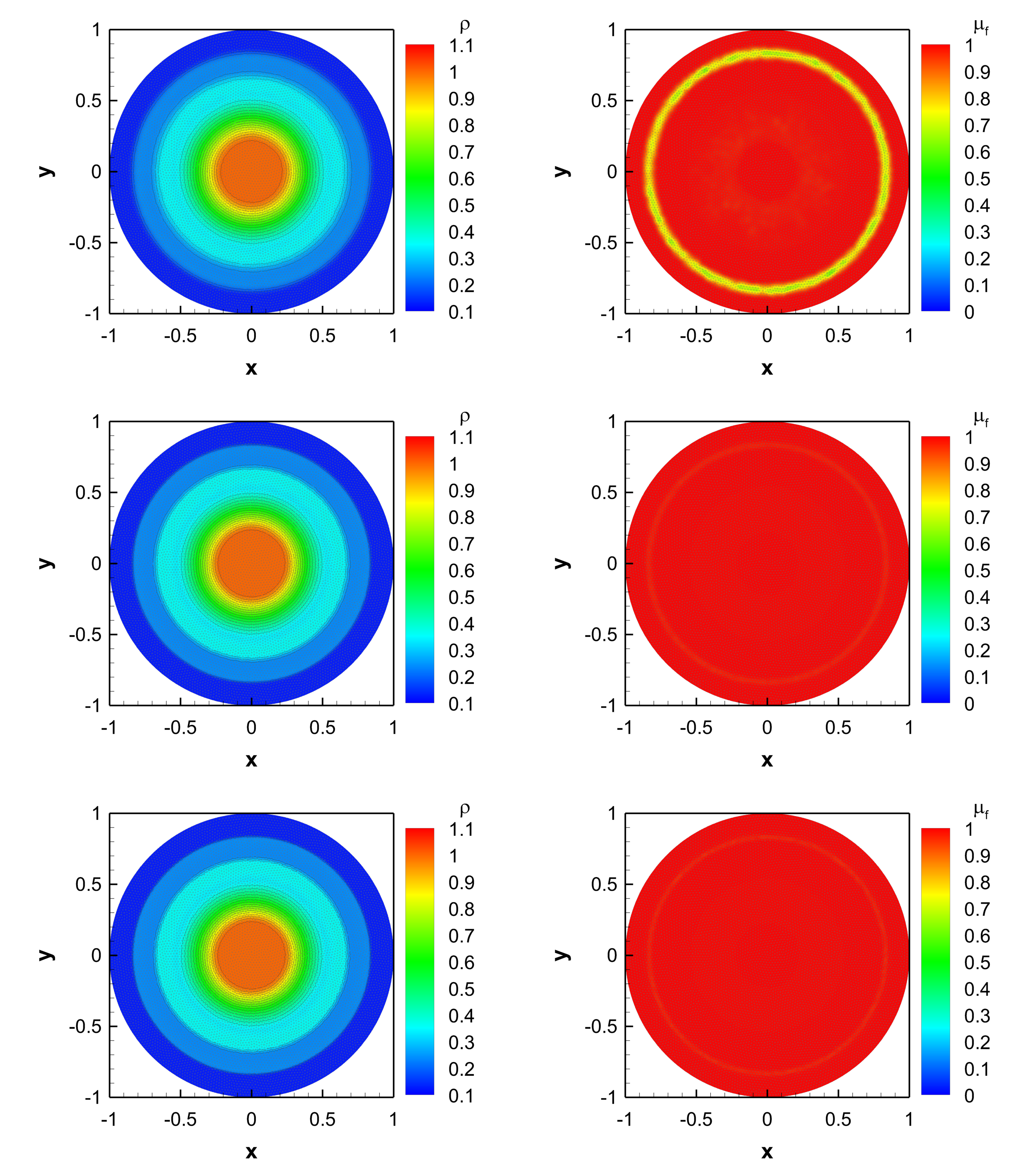}
\caption{Circular explosion at $t = 0.2$ on the mesh of the unit disc with $17822$ triangles, limited ADER-AF scheme
with the transport--acoustic point update and $N = 2$, $3$, $4$ (from top to bottom). Left: density with $24$ contour
lines and the mesh (thin lines). Right: smallest coefficient $\mu_f$ of the faces of every subcell in the last time step
($\mu_f = 1$: unlimited high-order flux, $\mu_f = 0$: first-order flux).}
\label{fig:sod2d}
\end{figure}

\begin{figure}[!htbp]
\centering
\includegraphics[trim=12 12 12 12,clip,width=\textwidth]{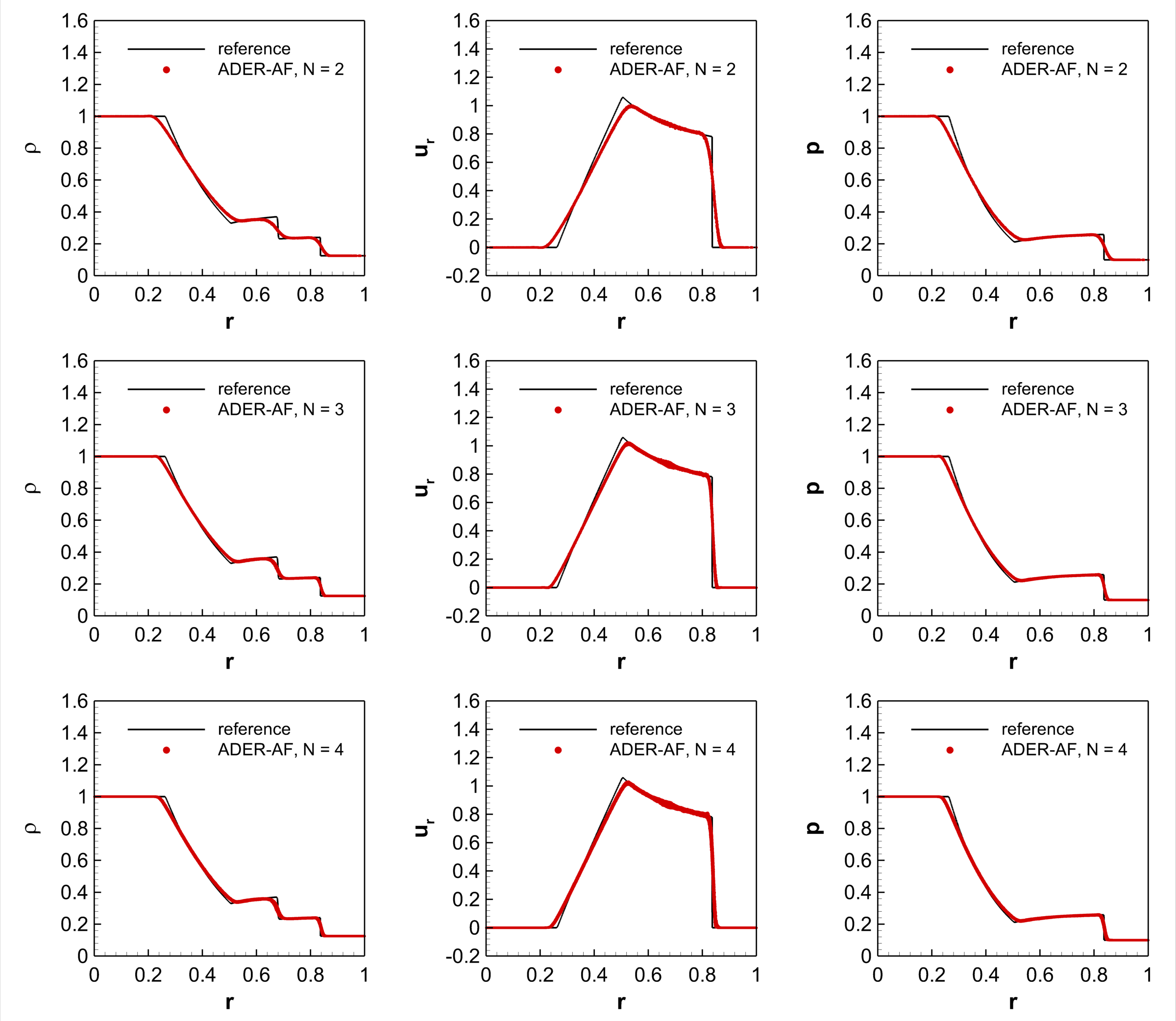}
\caption{1D scatterplot for the circular explosion at $t = 0.2$: density, radial velocity and pressure in all
nodes of the subgrid against the radius (red dots) for $N = 2$, $3$, $4$ (from top to bottom), with the reference
solution of \eqref{eq:radial} (black line).}
\label{fig:sodcuts}
\end{figure}

The computational domain is the unit disc. The initial condition is the gas at rest with the data of the Sod problem,
\begin{equation}
  \left( \rho, u, v, p \right)(\ve x, 0) = \left\{ \begin{array}{ll} (1, 0, 0, 1) & \textnormal{if } r < r_0, \\
  (0.125, 0, 0, 0.1) & \textnormal{if } r \ge r_0, \end{array} \right. \qquad r = |\ve x|, \quad r_0 = 0.5,
  \label{eq:sod}
\end{equation}
with $\gamma = 1.4$, and the final time is $t = 0.2$. The solution consists of a circular shock and a circular contact
discontinuity that move outwards and of a rarefaction that moves towards the center; at the final time the shock is at
$r = 0.84$ and has not reached the boundary, on which the initial state is imposed as a Dirichlet condition. The mesh
is an unstructured mesh of the disc with $17822$ triangles and $9069$ vertices, with incircle diameters between
$0.0097$ and $0.0128$. We initialize the subcell averages and point values from \eqref{eq:sod}.
The circular explosion, Noh and Sedov comparisons use the corner-normal point update
\eqref{eq:split} and the transport--acoustic point update of Section~\ref{sec:pvsid} on the
same straight AF mesh for each problem. Both use the limiter of Section~\ref{sec:limiter}
with $C\nu_N=0.25$ for $N=2,3$ and $0.15$ for $N=4$, subject to the subcell time step \eqref{eq:lodt}.
Figures~\ref{fig:sod2d}--\ref{fig:sedovcuts} show the transport--acoustic update; the corner-normal update
\eqref{eq:split} gives similar results for all three problems in about half the computing time.
For the circular explosion we compute the reference solution from the Euler equations with radial symmetry,
\begin{equation}
  \partial_t \left( \begin{array}{c} \rho \\ \rho u_r \\ \rho E \end{array} \right) + \partial_r \left( \begin{array}{c} \rho u_r \\
  \rho u_r^2 + p \\ u_r (\rho E + p) \end{array} \right) = - \frac{1}{r} \left( \begin{array}{c} \rho u_r \\ \rho u_r^2 \\ u_r (\rho
  E + p) \end{array} \right),
  \label{eq:radial}
\end{equation}
with a second-order MUSCL-Hancock finite volume scheme \cite{Toro2009} on $8000$ cells in $0 \le r \le 1$.

Figure~\ref{fig:sod2d} shows the density and the smallest coefficient $\mu_f$ of the faces of every subcell in the last
time step, Figure~\ref{fig:sodcuts} the density, the radial velocity $u_r$ and the pressure in all nodes of the subgrid
against the radius. The plotted values are the subcell averages in primitive variables, averaged to the nodes of the
subgrid with the areas as weights. The results agree well with the reference solution for all $N$. The sensor marks the
shock and the rarefaction, but not the contact discontinuity, and in the last time step the coefficients $\mu_f$ are
visibly below one only in a thin ring at the shock.

\subsection{Noh problem}
\label{sec:noh}

The Noh problem \cite{Noh1987} is solved on the disc of radius $\halb$, which is the same mesh
as of the previous test but scaled by the factor
$\halb$. Initially $\rho=1$, $p=10^{-12}$, $\gamma=5/3$ and $\ve v=-\ve x/|\ve x|$ for $r>0$.
At $r=0$ we assign zero velocity. Away from this point the initial state is a cold
gas that moves towards the origin with unit speed. The cold-gas similarity solution has a shock at $r=t/3$ with
\begin{equation}
  \left( \rho, u_r, p \right) = \left\{ \begin{array}{ll} \left( 16,\ 0,\ \frac{16}{3} \right) & \textnormal{if } r < t/3, \\
  \left( 1 + t/r,\ -1,\ 0 \right) & \textnormal{if } r > t/3. \end{array} \right.
  \label{eq:noh}
\end{equation}
In the computation we prescribe the incoming density and velocity of \eqref{eq:noh} at the outer boundary
and use the small positive pressure $10^{-12}$ there and in the initial gas. Equation~\eqref{eq:noh} is the
zero-upstream-pressure reference. At $t=0.6$ its shock is at $r=0.2$.

\begin{figure}[!htbp]
\centering
\includegraphics[trim=12 12 12 12,clip,width=0.85\textwidth]{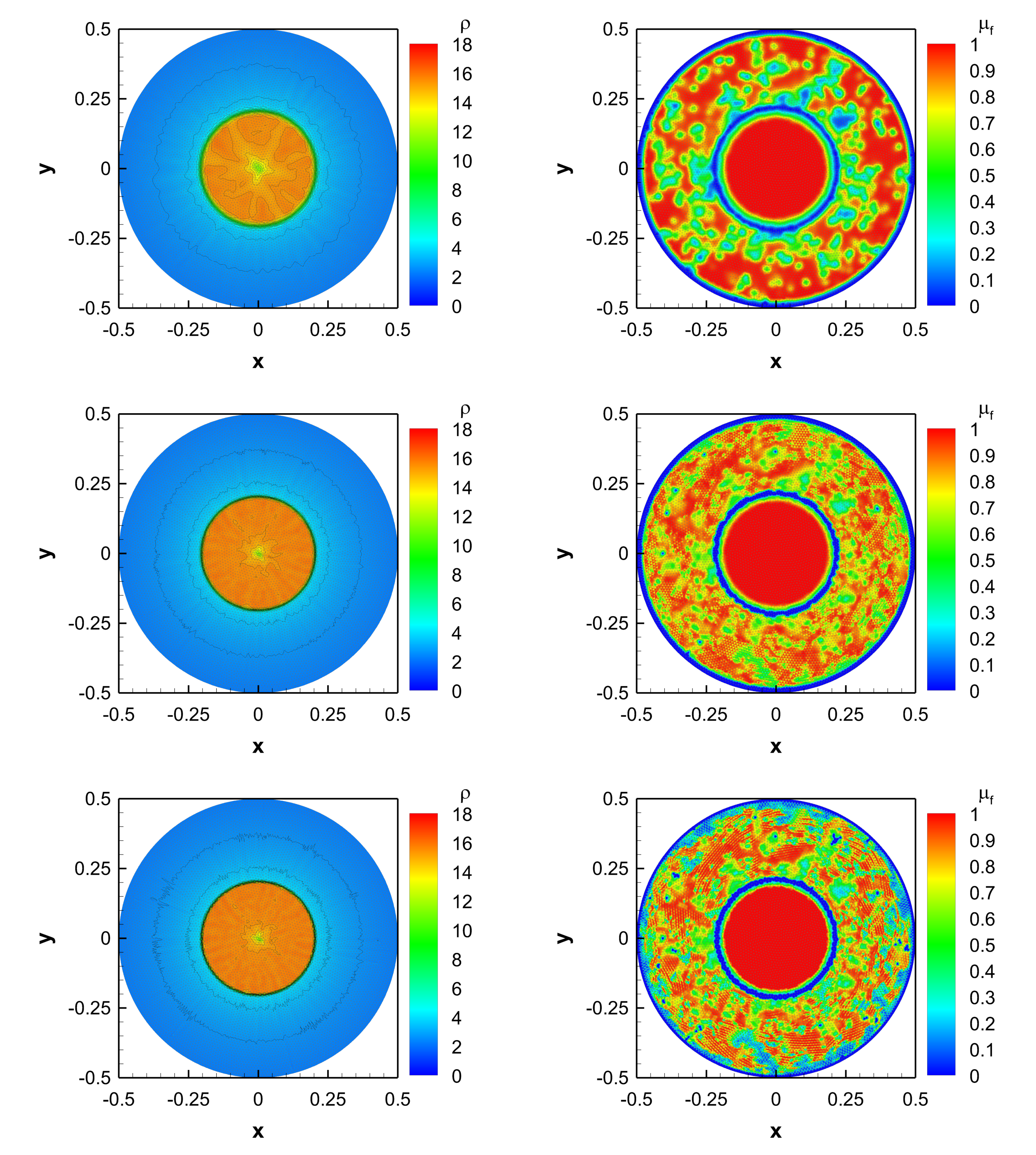}
\caption{Noh problem at $t = 0.6$ on the mesh of the disc of radius $\halb$ with $17822$ triangles, limited ADER-AF scheme
with the transport--acoustic point update and $N = 2$, $3$, $4$ (from top to bottom). Left: density with $24$ contour
lines and the mesh. Right: smallest coefficient $\mu_f$ of the faces of every subcell in the last time step.}
\label{fig:noh2d}
\end{figure}

\begin{figure}[!htbp]
\centering
\includegraphics[trim=12 12 12 12,clip,width=\textwidth]{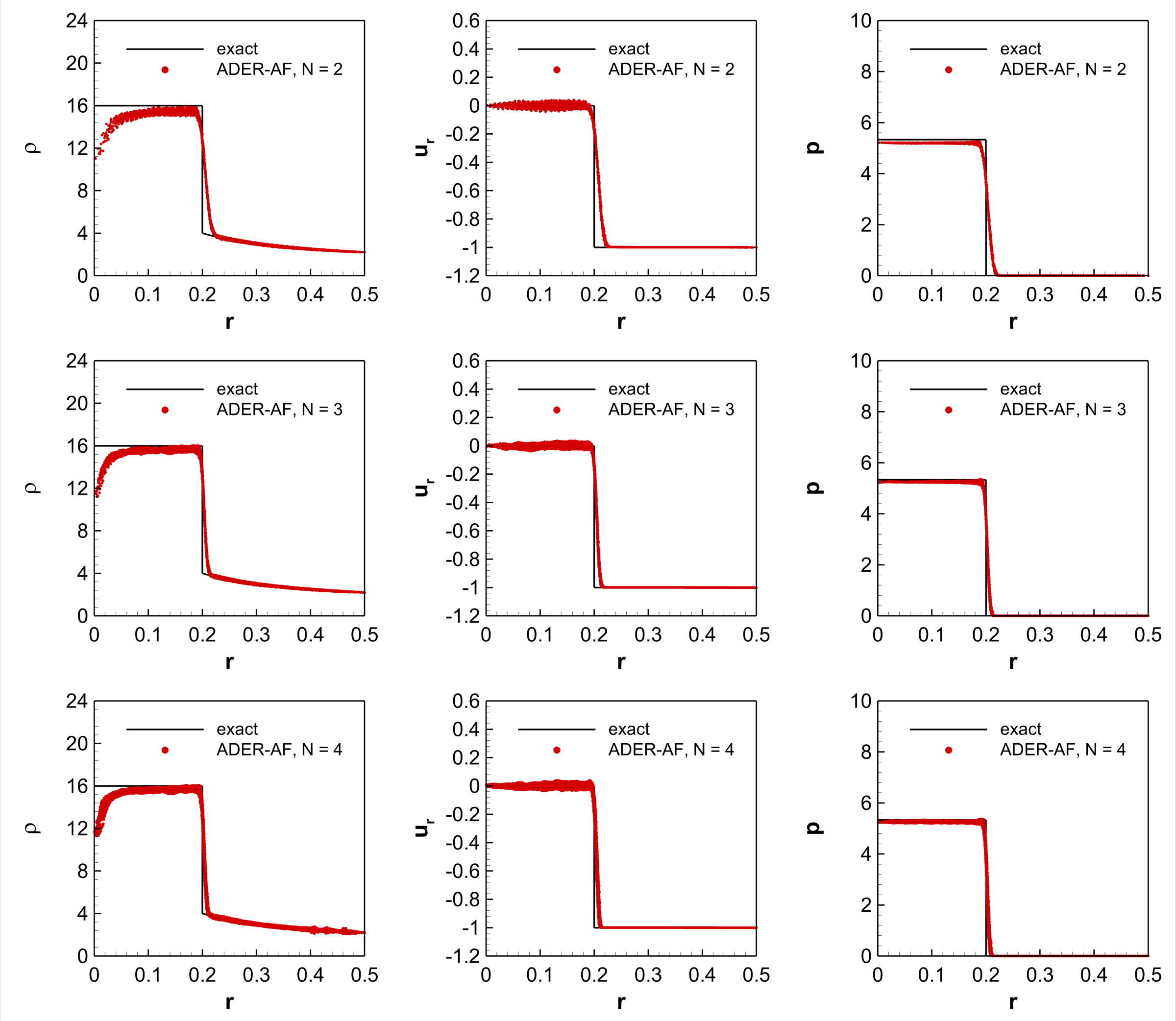}
\caption{1D scatterplot for the Noh problem at $t = 0.6$: density, radial velocity and pressure in all nodes of the subgrid against the radius (red dots) for $N = 2$, $3$, $4$ (from top to bottom), with the exact solution
\eqref{eq:noh} (black line).}
\label{fig:nohcuts}
\end{figure}

Figures~\ref{fig:noh2d} and \ref{fig:nohcuts} show the results in the same form as for the circular explosion.
Density and pressure stay positive in all time steps, and the position of the shock and the state behind it agree well
with the exact solution, apart from the drop of the density at the center known as wall heating. In the cold gas the
sound speed is about $10^{-6}$, so the converging flow gives $s_p = 1$, and the sensor marks the whole region ahead of
the shock.

\subsection{Sedov blast wave}
\label{sec:sedov}

The Sedov problem \cite{Sedov1959} is the blast wave generated by the release of the energy $E_0$ in one point of a gas
at rest with the density $\rho = 1$ and vanishing pressure. In two space dimensions the solution is a circular shock
whose radius grows like $(E_0\, t^2)^{1/4}$, with the density $\frac{\gamma+1}{\gamma-1}$ behind the shock and a nearly
evacuated interior. We use $\gamma = 1.4$ and $E_0 = 0.979264$, for which the shock is at $r = 0.99878$ at the final time
$t = 1$ and the density behind it is $6$; the exact solution is evaluated with the algorithm of Kamm and Timmes
\cite{KammTimmes2007}. The domain is the disc of radius $1.2$, which is the mesh of Section~\ref{sec:sod} with $17822$
triangles scaled by the factor $1.2$, with the ambient state as Dirichlet condition. The initial condition is
\begin{equation}
  \left( \rho, u, v, p \right)(\ve x, 0) = \left\{ \begin{array}{ll} \left( 1,\ 0,\ 0,\ \frac{(\gamma - 1)\, E_0}{\pi\, r_b^2} \right) &
  \textnormal{if } r < r_b, \\ \left( 1,\ 0,\ 0,\ 10^{-12} \right) & \textnormal{if } r \ge r_b, \end{array} \right. \qquad r_b = 0.03,
  \label{eq:sedov}
\end{equation}
that is the energy is deposited as internal energy in a disc whose radius $r_b$ is about one edge length of the mesh.
Since the subcells do not resolve this disc, the internal energy of the initial subcell averages above the ambient value
is scaled such that its integral over the domain is exactly $E_0$. The initial pressure ratio is $1.4 \cdot 10^{14}$.

\begin{figure}[!htbp]
\centering
\includegraphics[trim=12 12 12 12,clip,width=0.85\textwidth]{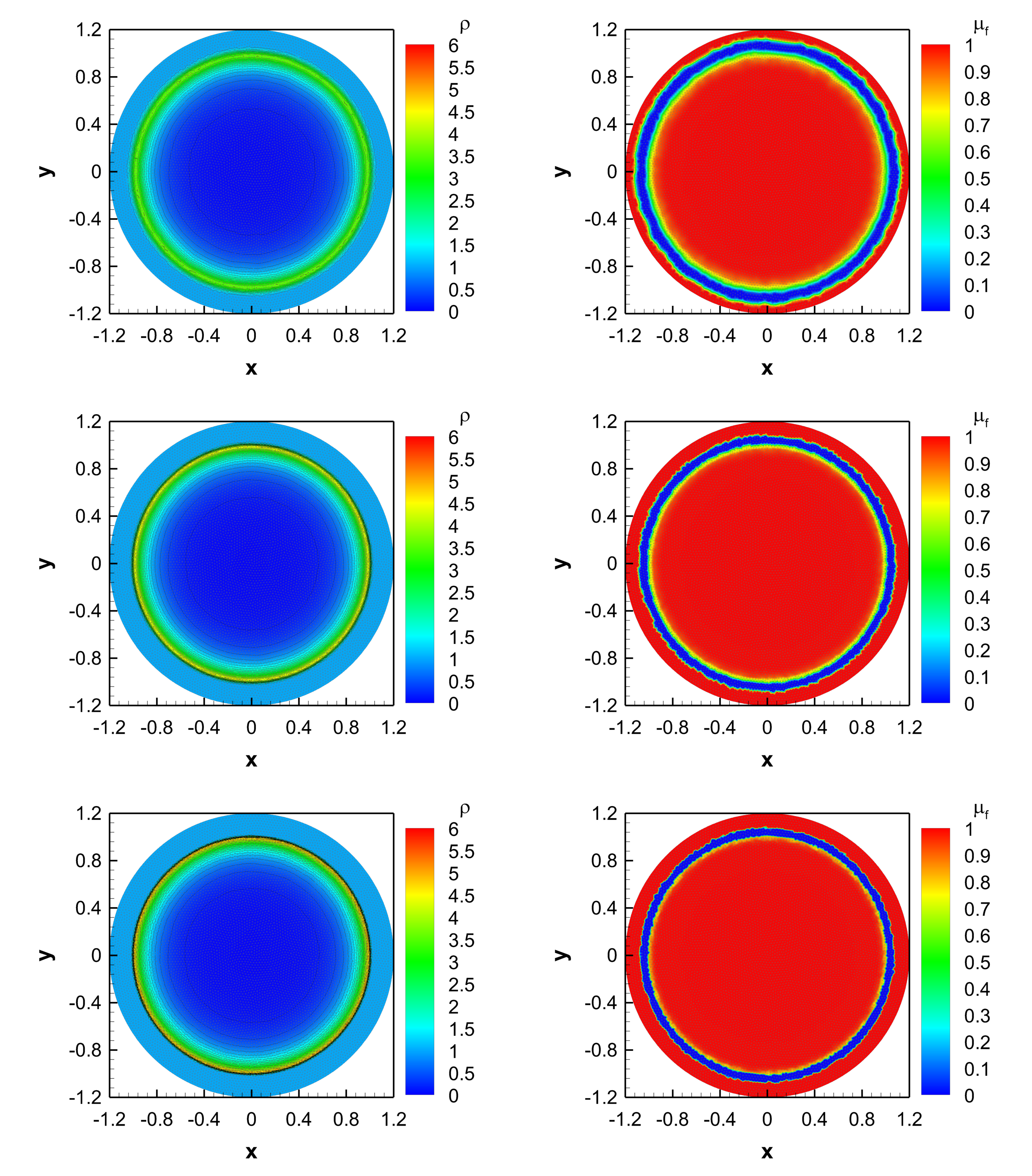}
\caption{Sedov blast wave at $t = 1$ on the mesh of the disc of radius $1.2$ with $17822$ triangles, limited ADER-AF
scheme with the transport--acoustic point update and $N = 2$, $3$, $4$ (from top to bottom). Left: density with $24$
contour lines and the mesh. Right: smallest coefficient $\mu_f$ of the faces of every subcell in the last time step.}
\label{fig:sedov2d}
\end{figure}

\begin{figure}[!htbp]
\centering
\includegraphics[trim=12 12 12 12,clip,width=\textwidth]{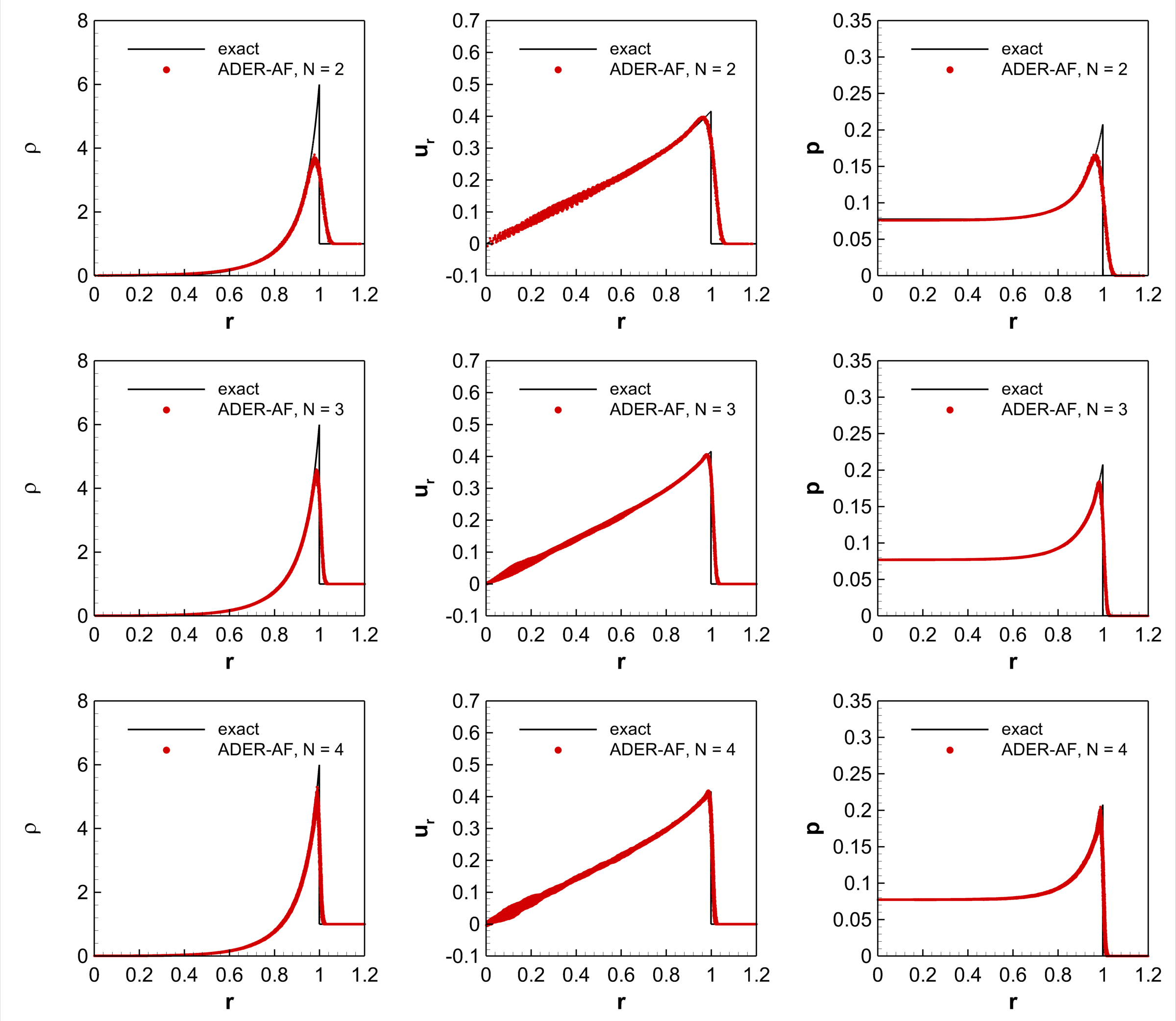}
\caption{1D scatterplot for the Sedov blast wave at $t = 1$: density, radial velocity and pressure in all nodes of the subgrid against the radius (red dots) for $N = 2$, $3$, $4$ (from top to bottom), with the exact solution (black line).}
\label{fig:sedovcuts}
\end{figure}

Figures~\ref{fig:sedov2d} and \ref{fig:sedovcuts} show the results for $N = 2, 3, 4$. Density and pressure stay
positive in all time steps. The position of the shock and the pressure in the interior agree very well with the exact
solution, and the density peak behind the shock, which is not resolved on this mesh, approaches the exact value $6$ as
$N$ increases. In the last time step the first-order fluxes are used only in a ring at the shock and in the cold gas
just ahead of it.

\section{Conclusions}
\label{sec:concl}

In this paper we have introduced a new family of fully discrete one-step ADER active flux schemes of arbitrary high order
of accuracy in space and time for the compressible Euler equations on general unstructured triangular meshes. The key
idea of the method is the combination of the globally continuous data representation of the active flux method of Roe,
with point values shared by neighbouring elements, cell averages and higher order moments, with the element-local
space-time predictor of ADER schemes, which supplies the time evolution of all degrees of freedom in a single step. The
upwinding enters only in the update of the point values, while the cell averages and the higher moments are evolved in
conservation form with the fluxes given by the point histories and without Riemann solvers between active flux
elements. The point values are thus
evolved actively in time, by an ODE whose residual contains the upwinding, and they directly provide the fluxes of the
conservative update, which makes the present scheme an \textit{active flux} method in the literal sense of Eymann and
Roe \cite{EymannRoe2011}.

We have presented two new updates of the shared point values, one based on the splitting of the flux Jacobians along the
edge and corner normals of the cells and one that splits the transport from the acoustics, together with the nodal
update of \cite{AbgrallLinLiu2025} recast in the ADER framework. At curved walls we have introduced isoparametric active
flux elements, in which the discrete geometry and the numerical solution are represented in the same piecewise
polynomial approximation space, and where continuity is not wanted, as at the sharp trailing edge of an airfoil, ADER-DG
elements in the same space can be used. For flows with shocks the method is supplemented with a subcell limiter that
combines a corner shock sensor, an oscillation-eliminating damping and a positivity-preserving convex blending with a
first-order scheme on subcells.

The numerical results cover a wide range of flow regimes, from low Mach number flows to very strong shocks: high order
of convergence on straight and curved meshes for the moving isentropic vortex and for Ringleb flow, low Mach number flow
around a circular cylinder and around a NACA 0012 airfoil and the Gresho vortex down to $M = 10^{-2}$, transonic and
supersonic flow around the airfoil, and the circular explosion, the Noh and the Sedov problems. In all cases the results
agree well with the exact or with the available numerical reference solutions.

Future research will concern a semi-implicit and asymptotic preserving all Mach number version of the scheme, which
recovers a discretization of the incompressible equations at fixed mesh size and time step as $M \to 0$, in the spirit of
the semi-implicit schemes of \cite{ParkMunz2005,DumbserCasulli2016,Bernardelli2027}. We also
plan to investigate the preservation of differential involutions in the active flux update by means of the compatible
discrete operators of \cite{AbgrallDumbserMaire2025}.

\section*{Acknowledgments}

M.D. and Y.L. were funded by the Fondazione Caritro via the project SOPHOS and by the European Research Council (ERC) under the European Union's Horizon Europe research and innovation programme via the project SOPHOS, grant agreement no. ERC-ADG-2025-101265878-SOPHOS. Views and opinions expressed are however those of the authors only and do not necessarily reflect those of the European Union or the European Research Council Executive Agency. Neither the European Union nor the granting authority can be held responsible for them.  

M.D. is a member of the INdAM GNCS group.

M.D. and R.A. were also financially supported by the Italian Ministry of University and Research (MUR) via the  Departments of Excellence Initiative 2018--2027 attributed to DICAM of the University of Trento (grant L. 232/2016). 

This work was conducted while R.A. was visiting the Mathematics Department of the  Eastern Institute of Technology, Ningbo, China, and the Mathematics Department of SUSTech, Shenzhen. 

\section*{Declaration of generative AI and AI-assisted technologies}

The authors used the AI assistants Claude Opus 5.5 (Anthropic) and Codex Astra 6.2 (OpenAI) in order to draft parts of the text, to search the literature and to improve language, notation and consistency.  
The Fortran code that produced the computational results was written by the authors from scratch and  was extended with the help of the AI system Claude Code Opus 5.5 (Anthropic). 
After using these AI tools, the authors reviewed and edited the text and the code as needed and take full responsibility for the content of the published article.

\appendix
\setcounter{figure}{0}
\input{factor}

\bibliographystyle{elsarticle-num-sort}
\bibliography{biblio}

\end{document}

%% file: figures/fig_subcells.tex
\begin{tikzpicture}[scale=1.0]
  \begin{scope}[xshift=0.00cm,yshift=-0.00cm]
  \draw[thin] (0.0000,0.0000) -- (3.3000,0.2250) -- (1.2750,2.6250) -- cycle;
  \draw[thick] (0.0000,0.0000) -- (3.3000,0.2250) -- (1.2750,2.6250) -- cycle;
  \fill (0.0000,0.0000) circle (1.7pt);
  \fill (1.6500,0.1125) circle (1.7pt);
  \fill (3.3000,0.2250) circle (1.7pt);
  \fill (2.2875,1.4250) circle (1.7pt);
  \fill (1.2750,2.6250) circle (1.7pt);
  \fill (0.6375,1.3125) circle (1.7pt);
  \node at (1.55,-0.55) {$N = 2$, $1$ subcell};
  \end{scope}
  \begin{scope}[xshift=4.05cm,yshift=-0.00cm]
  \fill[gray!14] (3.3000,0.2250) -- (2.2875,1.4250) -- (1.5250,0.9500) -- cycle;
  \fill[gray!14] (3.3000,0.2250) -- (1.5250,0.9500) -- (1.6500,0.1125) -- cycle;
  \fill[gray!32] (1.2750,2.6250) -- (0.6375,1.3125) -- (1.5250,0.9500) -- cycle;
  \fill[gray!32] (1.2750,2.6250) -- (1.5250,0.9500) -- (2.2875,1.4250) -- cycle;
  \draw[thin] (1.5250,0.9500) -- (1.6500,0.1125);
  \draw[thin] (1.5250,0.9500) -- (2.2875,1.4250);
  \draw[thin] (1.5250,0.9500) -- (0.6375,1.3125);
  \draw[thick] (0.0000,0.0000) -- (3.3000,0.2250) -- (1.2750,2.6250) -- cycle;
  \fill (0.0000,0.0000) circle (1.7pt);
  \fill (0.9121,0.0622) circle (1.7pt);
  \fill (2.3879,0.1628) circle (1.7pt);
  \fill (3.3000,0.2250) circle (1.7pt);
  \fill (2.7403,0.8883) circle (1.7pt);
  \fill (1.8347,1.9617) circle (1.7pt);
  \fill (1.2750,2.6250) circle (1.7pt);
  \fill (0.9226,1.8995) circle (1.7pt);
  \fill (0.3524,0.7255) circle (1.7pt);
  \node at (1.55,-0.55) {$N = 3$, $3$ subcells};
  \end{scope}
  \begin{scope}[xshift=8.10cm,yshift=-0.00cm]
  \fill[gray!14] (1.6500,0.1125) -- (1.1438,0.7125) -- (0.7625,0.4750) -- cycle;
  \fill[gray!14] (1.6500,0.1125) -- (0.7625,0.4750) -- (0.8250,0.0562) -- cycle;
  \fill[gray!14] (1.6500,0.1125) -- (1.9688,0.7688) -- (1.5250,0.9500) -- cycle;
  \fill[gray!14] (1.6500,0.1125) -- (1.5250,0.9500) -- (1.1438,0.7125) -- cycle;
  \fill[gray!14] (1.6500,0.1125) -- (2.4750,0.1687) -- (2.4125,0.5875) -- cycle;
  \fill[gray!14] (1.6500,0.1125) -- (2.4125,0.5875) -- (1.9688,0.7688) -- cycle;
  \fill[gray!32] (0.6375,1.3125) -- (0.3187,0.6562) -- (0.7625,0.4750) -- cycle;
  \fill[gray!32] (0.6375,1.3125) -- (0.7625,0.4750) -- (1.1438,0.7125) -- cycle;
  \fill[gray!32] (0.6375,1.3125) -- (1.1438,0.7125) -- (1.5250,0.9500) -- cycle;
  \fill[gray!32] (0.6375,1.3125) -- (1.5250,0.9500) -- (1.4625,1.3687) -- cycle;
  \fill[gray!32] (0.6375,1.3125) -- (1.4625,1.3687) -- (1.4000,1.7875) -- cycle;
  \fill[gray!32] (0.6375,1.3125) -- (1.4000,1.7875) -- (0.9562,1.9688) -- cycle;
  \fill[gray!14] (1.2750,2.6250) -- (0.9562,1.9688) -- (1.4000,1.7875) -- cycle;
  \fill[gray!14] (1.2750,2.6250) -- (1.4000,1.7875) -- (1.7812,2.0250) -- cycle;
  \fill[gray!32] (3.3000,0.2250) -- (2.7938,0.8250) -- (2.4125,0.5875) -- cycle;
  \fill[gray!32] (3.3000,0.2250) -- (2.4125,0.5875) -- (2.4750,0.1687) -- cycle;
  \draw[thin] (0.7625,0.4750) -- (0.8250,0.0562);
  \draw[thin] (0.7625,0.4750) -- (1.1438,0.7125);
  \draw[thin] (0.7625,0.4750) -- (0.3187,0.6562);
  \draw[thin] (1.5250,0.9500) -- (1.9688,0.7688);
  \draw[thin] (1.5250,0.9500) -- (1.4625,1.3687);
  \draw[thin] (1.5250,0.9500) -- (1.1438,0.7125);
  \draw[thin] (1.4000,1.7875) -- (1.4625,1.3687);
  \draw[thin] (1.4000,1.7875) -- (1.7812,2.0250);
  \draw[thin] (1.4000,1.7875) -- (0.9562,1.9688);
  \draw[thin] (2.4125,0.5875) -- (2.4750,0.1687);
  \draw[thin] (2.4125,0.5875) -- (2.7938,0.8250);
  \draw[thin] (2.4125,0.5875) -- (1.9688,0.7688);
  \draw[thick] (0.0000,0.0000) -- (3.3000,0.2250) -- (1.2750,2.6250) -- cycle;
  \fill (0.0000,0.0000) circle (1.7pt);
  \fill (0.5698,0.0389) circle (1.7pt);
  \fill (1.6500,0.1125) circle (1.7pt);
  \fill (2.7302,0.1861) circle (1.7pt);
  \fill (3.3000,0.2250) circle (1.7pt);
  \fill (2.9503,0.6394) circle (1.7pt);
  \fill (2.2875,1.4250) circle (1.7pt);
  \fill (1.6247,2.2106) circle (1.7pt);
  \fill (1.2750,2.6250) circle (1.7pt);
  \fill (1.0548,2.1717) circle (1.7pt);
  \fill (0.6375,1.3125) circle (1.7pt);
  \fill (0.2202,0.4533) circle (1.7pt);
  \node at (1.55,-0.55) {$N = 4$, $6$ subcells};
  \end{scope}
  \begin{scope}[xshift=12.15cm,yshift=-0.00cm]
  \fill[gray!14] (1.1000,0.0750) -- (0.7625,0.4750) -- (0.5083,0.3167) -- cycle;
  \fill[gray!14] (1.1000,0.0750) -- (0.5083,0.3167) -- (0.5500,0.0375) -- cycle;
  \fill[gray!14] (1.1000,0.0750) -- (1.3125,0.5125) -- (1.0167,0.6333) -- cycle;
  \fill[gray!14] (1.1000,0.0750) -- (1.0167,0.6333) -- (0.7625,0.4750) -- cycle;
  \fill[gray!14] (1.1000,0.0750) -- (1.6500,0.1125) -- (1.6083,0.3917) -- cycle;
  \fill[gray!14] (1.1000,0.0750) -- (1.6083,0.3917) -- (1.3125,0.5125) -- cycle;
  \fill[gray!32] (0.4250,0.8750) -- (0.2125,0.4375) -- (0.5083,0.3167) -- cycle;
  \fill[gray!32] (0.4250,0.8750) -- (0.5083,0.3167) -- (0.7625,0.4750) -- cycle;
  \fill[gray!32] (0.4250,0.8750) -- (0.7625,0.4750) -- (1.0167,0.6333) -- cycle;
  \fill[gray!32] (0.4250,0.8750) -- (1.0167,0.6333) -- (0.9750,0.9125) -- cycle;
  \fill[gray!32] (0.4250,0.8750) -- (0.9750,0.9125) -- (0.9333,1.1917) -- cycle;
  \fill[gray!32] (0.4250,0.8750) -- (0.9333,1.1917) -- (0.6375,1.3125) -- cycle;
  \fill[gray!14] (0.8500,1.7500) -- (0.6375,1.3125) -- (0.9333,1.1917) -- cycle;
  \fill[gray!14] (0.8500,1.7500) -- (0.9333,1.1917) -- (1.1875,1.3500) -- cycle;
  \fill[gray!14] (0.8500,1.7500) -- (1.1875,1.3500) -- (1.4417,1.5083) -- cycle;
  \fill[gray!14] (0.8500,1.7500) -- (1.4417,1.5083) -- (1.4000,1.7875) -- cycle;
  \fill[gray!14] (0.8500,1.7500) -- (1.4000,1.7875) -- (1.3583,2.0667) -- cycle;
  \fill[gray!14] (0.8500,1.7500) -- (1.3583,2.0667) -- (1.0625,2.1875) -- cycle;
  \fill[gray!32] (1.9500,1.8250) -- (1.4000,1.7875) -- (1.4417,1.5083) -- cycle;
  \fill[gray!32] (1.9500,1.8250) -- (1.4417,1.5083) -- (1.7375,1.3875) -- cycle;
  \fill[gray!32] (1.9500,1.8250) -- (1.6125,2.2250) -- (1.3583,2.0667) -- cycle;
  \fill[gray!32] (1.9500,1.8250) -- (1.3583,2.0667) -- (1.4000,1.7875) -- cycle;
  \fill[gray!32] (1.9500,1.8250) -- (1.7375,1.3875) -- (2.0333,1.2667) -- cycle;
  \fill[gray!32] (1.9500,1.8250) -- (2.0333,1.2667) -- (2.2875,1.4250) -- cycle;
  \fill[gray!32] (2.2000,0.1500) -- (1.8625,0.5500) -- (1.6083,0.3917) -- cycle;
  \fill[gray!32] (2.2000,0.1500) -- (1.6083,0.3917) -- (1.6500,0.1125) -- cycle;
  \fill[gray!32] (2.2000,0.1500) -- (2.4125,0.5875) -- (2.1167,0.7083) -- cycle;
  \fill[gray!32] (2.2000,0.1500) -- (2.1167,0.7083) -- (1.8625,0.5500) -- cycle;
  \fill[gray!32] (2.2000,0.1500) -- (2.7500,0.1875) -- (2.7083,0.4667) -- cycle;
  \fill[gray!32] (2.2000,0.1500) -- (2.7083,0.4667) -- (2.4125,0.5875) -- cycle;
  \fill[gray!14] (2.6250,1.0250) -- (2.0750,0.9875) -- (2.1167,0.7083) -- cycle;
  \fill[gray!14] (2.6250,1.0250) -- (2.1167,0.7083) -- (2.4125,0.5875) -- cycle;
  \fill[gray!14] (2.6250,1.0250) -- (2.2875,1.4250) -- (2.0333,1.2667) -- cycle;
  \fill[gray!14] (2.6250,1.0250) -- (2.0333,1.2667) -- (2.0750,0.9875) -- cycle;
  \fill[gray!14] (2.6250,1.0250) -- (2.4125,0.5875) -- (2.7083,0.4667) -- cycle;
  \fill[gray!14] (2.6250,1.0250) -- (2.7083,0.4667) -- (2.9625,0.6250) -- cycle;
  \draw[thin] (0.5083,0.3167) -- (0.5500,0.0375);
  \draw[thin] (0.5083,0.3167) -- (0.7625,0.4750);
  \draw[thin] (0.5083,0.3167) -- (0.2125,0.4375);
  \draw[thin] (1.0167,0.6333) -- (1.3125,0.5125);
  \draw[thin] (1.0167,0.6333) -- (0.9750,0.9125);
  \draw[thin] (1.0167,0.6333) -- (0.7625,0.4750);
  \draw[thin] (0.9333,1.1917) -- (0.9750,0.9125);
  \draw[thin] (0.9333,1.1917) -- (1.1875,1.3500);
  \draw[thin] (0.9333,1.1917) -- (0.6375,1.3125);
  \draw[thin] (1.4417,1.5083) -- (1.7375,1.3875);
  \draw[thin] (1.4417,1.5083) -- (1.4000,1.7875);
  \draw[thin] (1.4417,1.5083) -- (1.1875,1.3500);
  \draw[thin] (1.3583,2.0667) -- (1.4000,1.7875);
  \draw[thin] (1.3583,2.0667) -- (1.6125,2.2250);
  \draw[thin] (1.3583,2.0667) -- (1.0625,2.1875);
  \draw[thin] (1.6083,0.3917) -- (1.6500,0.1125);
  \draw[thin] (1.6083,0.3917) -- (1.8625,0.5500);
  \draw[thin] (1.6083,0.3917) -- (1.3125,0.5125);
  \draw[thin] (2.1167,0.7083) -- (2.4125,0.5875);
  \draw[thin] (2.1167,0.7083) -- (2.0750,0.9875);
  \draw[thin] (2.1167,0.7083) -- (1.8625,0.5500);
  \draw[thin] (2.0333,1.2667) -- (2.0750,0.9875);
  \draw[thin] (2.0333,1.2667) -- (2.2875,1.4250);
  \draw[thin] (2.0333,1.2667) -- (1.7375,1.3875);
  \draw[thin] (2.7083,0.4667) -- (2.7500,0.1875);
  \draw[thin] (2.7083,0.4667) -- (2.9625,0.6250);
  \draw[thin] (2.7083,0.4667) -- (2.4125,0.5875);
  \draw[thick] (0.0000,0.0000) -- (3.3000,0.2250) -- (1.2750,2.6250) -- cycle;
  \fill (0.0000,0.0000) circle (1.7pt);
  \fill (0.3877,0.0264) circle (1.7pt);
  \fill (1.1794,0.0804) circle (1.7pt);
  \fill (2.1206,0.1446) circle (1.7pt);
  \fill (2.9123,0.1986) circle (1.7pt);
  \fill (3.3000,0.2250) circle (1.7pt);
  \fill (3.0621,0.5069) circle (1.7pt);
  \fill (2.5763,1.0827) circle (1.7pt);
  \fill (1.9987,1.7673) circle (1.7pt);
  \fill (1.5129,2.3431) circle (1.7pt);
  \fill (1.2750,2.6250) circle (1.7pt);
  \fill (1.1252,2.3166) circle (1.7pt);
  \fill (0.8193,1.6869) circle (1.7pt);
  \fill (0.4557,0.9381) circle (1.7pt);
  \fill (0.1498,0.3084) circle (1.7pt);
  \node at (1.55,-0.55) {$N = 5$, $10$ subcells};
  \end{scope}
\end{tikzpicture}

%% file: figures/tab_vortex_convergence.tex
2 & 20 & 902 & $2.150 \cdot 10^{-1}$ & -- & $5.198 \cdot 10^{-2}$ & -- & $4.645 \cdot 10^{-2}$ & -- \\
 & 40 & 3608 & $3.192 \cdot 10^{-2}$ & 2.75 & $7.696 \cdot 10^{-3}$ & 2.76 & $7.143 \cdot 10^{-3}$ & 2.70 \\
 & 80 & 14374 & $5.006 \cdot 10^{-3}$ & 2.67 & $1.239 \cdot 10^{-3}$ & 2.63 & $1.396 \cdot 10^{-3}$ & 2.35 \\
 & 120 & 32392 & $1.587 \cdot 10^{-3}$ & 2.83 & $3.907 \cdot 10^{-4}$ & 2.85 & $3.818 \cdot 10^{-4}$ & 3.20 \\
 & 200 & 90080 & $3.807 \cdot 10^{-4}$ & 2.79 & $9.074 \cdot 10^{-5}$ & 2.86 & $1.284 \cdot 10^{-4}$ & 2.13 \\
\midrule
3 & 20 & 902 & $2.738 \cdot 10^{-2}$ & -- & $7.212 \cdot 10^{-3}$ & -- & $8.468 \cdot 10^{-3}$ & -- \\
 & 40 & 3608 & $2.020 \cdot 10^{-3}$ & 3.76 & $5.461 \cdot 10^{-4}$ & 3.72 & $7.257 \cdot 10^{-4}$ & 3.54 \\
 & 80 & 14374 & $1.248 \cdot 10^{-4}$ & 4.02 & $3.776 \cdot 10^{-5}$ & 3.85 & $7.512 \cdot 10^{-5}$ & 3.27 \\
 & 120 & 32392 & $2.326 \cdot 10^{-5}$ & 4.14 & $7.389 \cdot 10^{-6}$ & 4.02 & $1.894 \cdot 10^{-5}$ & 3.40 \\
 & 200 & 90080 & $2.952 \cdot 10^{-6}$ & 4.04 & $9.116 \cdot 10^{-7}$ & 4.10 & $2.203 \cdot 10^{-6}$ & 4.21 \\
\midrule
4 & 10 & 228 & $8.905 \cdot 10^{-2}$ & -- & $1.840 \cdot 10^{-2}$ & -- & $1.475 \cdot 10^{-2}$ & -- \\
 & 20 & 902 & $5.218 \cdot 10^{-3}$ & 4.09 & $1.493 \cdot 10^{-3}$ & 3.62 & $1.952 \cdot 10^{-3}$ & 2.92 \\
 & 40 & 3608 & $1.732 \cdot 10^{-4}$ & 4.91 & $5.148 \cdot 10^{-5}$ & 4.86 & $7.953 \cdot 10^{-5}$ & 4.62 \\
 & 80 & 14374 & $6.120 \cdot 10^{-6}$ & 4.82 & $1.923 \cdot 10^{-6}$ & 4.74 & $3.702 \cdot 10^{-6}$ & 4.43 \\
 & 120 & 32392 & $8.695 \cdot 10^{-7}$ & 4.81 & $2.702 \cdot 10^{-7}$ & 4.84 & $4.174 \cdot 10^{-7}$ & 5.38 \\
\midrule
5 & 10 & 228 & $3.144 \cdot 10^{-2}$ & -- & $7.048 \cdot 10^{-3}$ & -- & $6.226 \cdot 10^{-3}$ & -- \\
 & 20 & 902 & $1.282 \cdot 10^{-3}$ & 4.62 & $4.543 \cdot 10^{-4}$ & 3.96 & $7.995 \cdot 10^{-4}$ & 2.96 \\
 & 40 & 3608 & $1.951 \cdot 10^{-5}$ & 6.04 & $6.425 \cdot 10^{-6}$ & 6.14 & $1.198 \cdot 10^{-5}$ & 6.06 \\
 & 80 & 14374 & $3.441 \cdot 10^{-7}$ & 5.82 & $1.255 \cdot 10^{-7}$ & 5.68 & $3.003 \cdot 10^{-7}$ & 5.32 \\
 & 120 & 32392 & $3.013 \cdot 10^{-8}$ & 6.01 & $1.082 \cdot 10^{-8}$ & 6.04 & $2.277 \cdot 10^{-8}$ & 6.36 \\
\bottomrule

%% file: figures/tab_ringleb_convergence.tex
3 & 0.2 & 365 & $1.75 \cdot 10^{-5}$ & -- & $2.49 \cdot 10^{-5}$ & -- & $2.56 \cdot 10^{-4}$ & -- & $4.01 \cdot 10^{-6}$ & -- \\
 & 0.1 & 1416 & $1.76 \cdot 10^{-6}$ & 3.31 & $3.16 \cdot 10^{-6}$ & 2.98 & $3.33 \cdot 10^{-5}$ & 2.94 & $2.50 \cdot 10^{-7}$ & 4.00 \\
 & 0.05 & 5711 & $1.34 \cdot 10^{-7}$ & 3.71 & $3.00 \cdot 10^{-7}$ & 3.40 & $3.93 \cdot 10^{-6}$ & 3.08 & $1.44 \cdot 10^{-8}$ & 4.12 \\
 & 0.025 & 23043 & $1.14 \cdot 10^{-8}$ & 3.55 & $3.21 \cdot 10^{-8}$ & 3.22 & $5.48 \cdot 10^{-7}$ & 2.84 & $8.99 \cdot 10^{-10}$ & 4.00 \\
\midrule
4 & 0.2 & 365 & $1.83 \cdot 10^{-6}$ & -- & $3.03 \cdot 10^{-6}$ & -- & $3.50 \cdot 10^{-5}$ & -- & $2.26 \cdot 10^{-7}$ & -- \\
 & 0.1 & 1416 & $8.73 \cdot 10^{-8}$ & 4.39 & $2.11 \cdot 10^{-7}$ & 3.84 & $4.28 \cdot 10^{-6}$ & 3.03 & $6.46 \cdot 10^{-9}$ & 5.13 \\
 & 0.05 & 5711 & $3.23 \cdot 10^{-9}$ & 4.76 & $1.12 \cdot 10^{-8}$ & 4.24 & $3.72 \cdot 10^{-7}$ & 3.52 & $1.97 \cdot 10^{-10}$ & 5.03 \\
 & 0.025 & 23043 & $1.01 \cdot 10^{-10}$ & 4.99 & $2.90 \cdot 10^{-10}$ & 5.27 & $5.41 \cdot 10^{-9}$ & 6.10 & $6.15 \cdot 10^{-12}$ & 5.00 \\
\bottomrule

%% file: factor.tex
\section{Nodes and factorized tensor product form}
\label{sec:predfac}

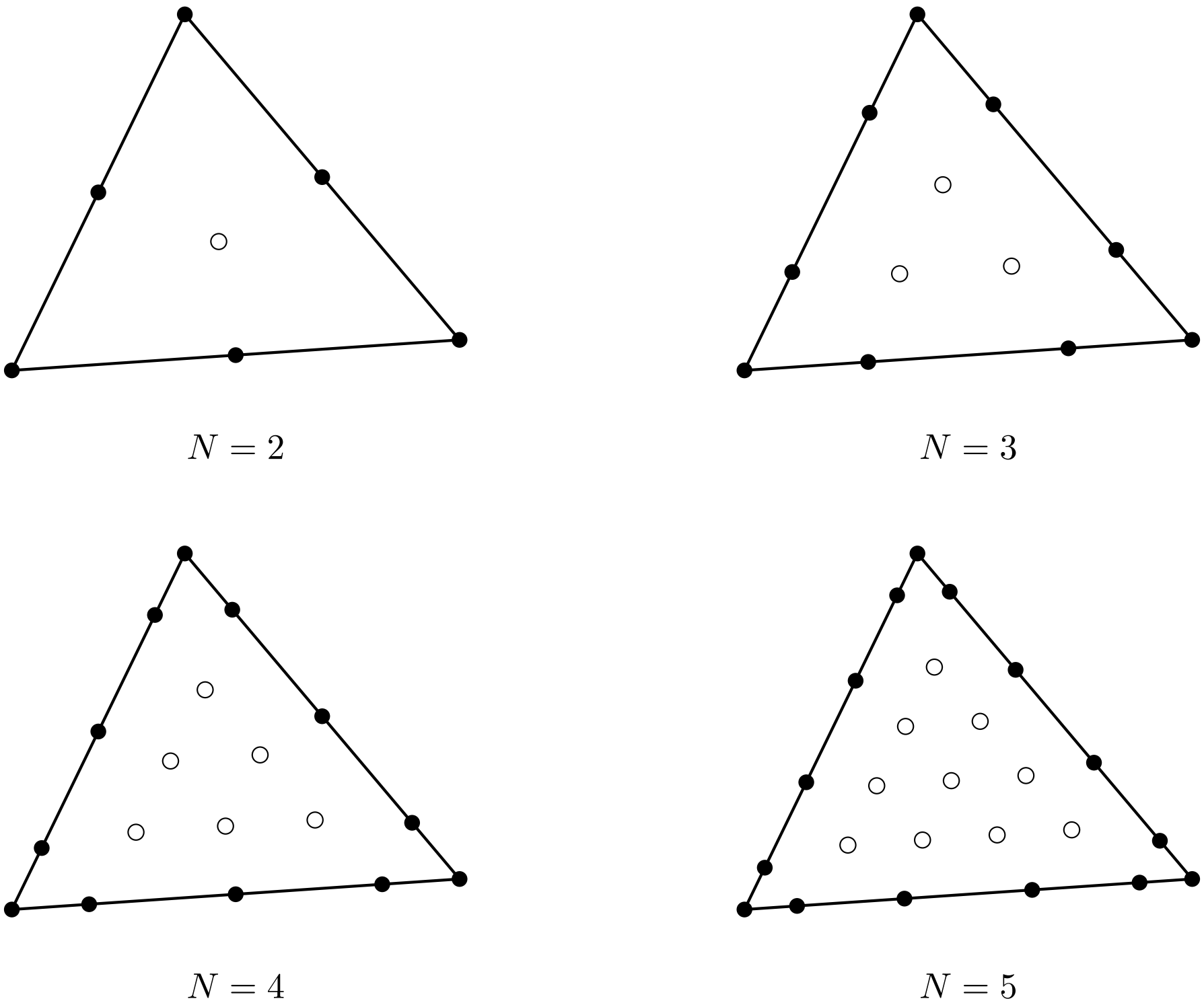
\begin{figure}[!htbp]
\centering
\begin{tikzpicture}[scale=1.0]
  \begin{scope}[xshift=0.0cm,yshift=0.0cm]
  \coordinate (A) at (0,0); \coordinate (B) at (4.4,0.3); \coordinate (C) at (1.7,3.5);
  \draw[thick] (A) -- (B) -- (C) -- cycle;
  \foreach \P/\Q in {A/B,B/C,C/A} { \fill ($(\P)!0.5000!(\Q)$) circle (2.2pt); }
  \foreach \P in {A,B,C} { \fill (\P) circle (2.2pt); }
  \draw[fill=white] (barycentric cs:A=1,B=1,C=1) circle (2.2pt);
  \node at (2.2,-0.75) {$N = 2$};
  \end{scope}
  \begin{scope}[xshift=7.2cm,yshift=0.0cm]
  \coordinate (A) at (0,0); \coordinate (B) at (4.4,0.3); \coordinate (C) at (1.7,3.5);
  \draw[thick] (A) -- (B) -- (C) -- cycle;
  \foreach \P/\Q in {A/B,B/C,C/A} { \fill ($(\P)!0.2764!(\Q)$) circle (2.2pt); \fill ($(\P)!0.7236!(\Q)$) circle (2.2pt); }
  \foreach \P in {A,B,C} { \fill (\P) circle (2.2pt); }
  \draw[fill=white] (barycentric cs:A=2,B=1,C=1) circle (2.2pt);
  \draw[fill=white] (barycentric cs:A=1,B=1,C=2) circle (2.2pt);
  \draw[fill=white] (barycentric cs:A=1,B=2,C=1) circle (2.2pt);
  \node at (2.2,-0.75) {$N = 3$};
  \end{scope}
  \begin{scope}[xshift=0.0cm,yshift=-5.3cm]
  \coordinate (A) at (0,0); \coordinate (B) at (4.4,0.3); \coordinate (C) at (1.7,3.5);
  \draw[thick] (A) -- (B) -- (C) -- cycle;
  \foreach \P/\Q in {A/B,B/C,C/A} { \fill ($(\P)!0.1727!(\Q)$) circle (2.2pt); \fill ($(\P)!0.5000!(\Q)$) circle (2.2pt); \fill ($(\P)!0.8273!(\Q)$) circle (2.2pt); }
  \foreach \P in {A,B,C} { \fill (\P) circle (2.2pt); }
  \draw[fill=white] (barycentric cs:A=3,B=1,C=1) circle (2.2pt);
  \draw[fill=white] (barycentric cs:A=2,B=1,C=2) circle (2.2pt);
  \draw[fill=white] (barycentric cs:A=1,B=1,C=3) circle (2.2pt);
  \draw[fill=white] (barycentric cs:A=2,B=2,C=1) circle (2.2pt);
  \draw[fill=white] (barycentric cs:A=1,B=2,C=2) circle (2.2pt);
  \draw[fill=white] (barycentric cs:A=1,B=3,C=1) circle (2.2pt);
  \node at (2.2,-0.75) {$N = 4$};
  \end{scope}
  \begin{scope}[xshift=7.2cm,yshift=-5.3cm]
  \coordinate (A) at (0,0); \coordinate (B) at (4.4,0.3); \coordinate (C) at (1.7,3.5);
  \draw[thick] (A) -- (B) -- (C) -- cycle;
  \foreach \P/\Q in {A/B,B/C,C/A} { \fill ($(\P)!0.1175!(\Q)$) circle (2.2pt); \fill ($(\P)!0.3574!(\Q)$) circle (2.2pt); \fill ($(\P)!0.6426!(\Q)$) circle (2.2pt); \fill ($(\P)!0.8825!(\Q)$) circle (2.2pt); }
  \foreach \P in {A,B,C} { \fill (\P) circle (2.2pt); }
  \draw[fill=white] (barycentric cs:A=4,B=1,C=1) circle (2.2pt);
  \draw[fill=white] (barycentric cs:A=3,B=1,C=2) circle (2.2pt);
  \draw[fill=white] (barycentric cs:A=2,B=1,C=3) circle (2.2pt);
  \draw[fill=white] (barycentric cs:A=1,B=1,C=4) circle (2.2pt);
  \draw[fill=white] (barycentric cs:A=3,B=2,C=1) circle (2.2pt);
  \draw[fill=white] (barycentric cs:A=2,B=2,C=2) circle (2.2pt);
  \draw[fill=white] (barycentric cs:A=1,B=2,C=3) circle (2.2pt);
  \draw[fill=white] (barycentric cs:A=2,B=3,C=1) circle (2.2pt);
  \draw[fill=white] (barycentric cs:A=1,B=3,C=2) circle (2.2pt);
  \draw[fill=white] (barycentric cs:A=1,B=4,C=1) circle (2.2pt);
  \node at (2.2,-0.75) {$N = 5$};
  \end{scope}
\end{tikzpicture}
\caption{Spatial nodes of the predictor for $N = 2$ (top left), $N = 3$ (top right), $N = 4$ (bottom left) and $N = 5$
(bottom right): the Gauss-Lobatto points of the edges (filled dots), which are the points of the point values, and the
$\halb N (N-1)$ interior points of the regular lattice of degree $N+1$ (open dots). The space-time nodes are the tensor
product of these nodes with the $N+1$ nodes in time.}
\label{fig:nodes}
\end{figure}

The spatial nodes $\bxi_k$ are the $3N$ Gauss-Lobatto points of the edges, which coincide with the points of the point
values, and the $\halb N (N-1)$ interior points of the regular lattice of degree $N+1$, that is the points $(\xi, \eta) =
(i, i')/(N+1)$ with $i, i' \ge 1$ and $i + i' \le N$: see Figure~\ref{fig:nodes}.  For $N = 2$ the only interior node is the
barycenter. This set is unisolvent on $V$: a function of $V$ that vanishes in the $N+1$ Gauss-Lobatto points of every
edge vanishes on the whole boundary and is therefore of the form $b\, r$ with $r \in \PN{N-2}$, and $r$ vanishes in the
interior nodes, which form a regular lattice of degree $N-2$ and in which $b > 0$, only if $r = 0$. In the boundary
nodes the nodal values \eqref{eq:nodal} are the point values themselves, so that \eqref{eq:nodal} needs to be evaluated
only in the interior nodes, with a matrix that is the same for all elements. For the nodes in time there are two
options:
\begin{itemize}
  \item \emph{Discontinuous Galerkin in time} (the default): the Gauss-Legendre nodes $\tau_j$, with the initial datum
        imposed weakly as in \eqref{eq:predweak} \cite{DumbserEnauxToro2008};
  \item \emph{Continuous Galerkin in time}: the Gauss-Lobatto nodes $s_j$, with the initial datum imposed strongly in
        the node $s_0 = 0$ \cite{DumbserBalsaraToroMunz2008}.
\end{itemize}

The system \eqref{eq:picard} has $N_V (N+1)$ unknowns per element and variable, and it would be too expensive to apply
the inverse of the full matrix $K^1$. The tensor product structure of the basis \eqref{eq:qrep} removes this cost.
Every function of $V$ has degree at most $N+1$, so that its derivatives with respect to $\xi$ and $\eta$ have degree at
most $N$ and belong again to $V$. The derivatives of the nodal flux interpolants \eqref{eq:frep} are therefore
represented exactly in the nodal basis by the differentiation matrices
\begin{equation}
  D^\xi_{kl} = \frac{\partial \chi_l}{\partial \xi}(\bxi_k), \qquad D^\eta_{kl} = \frac{\partial \chi_l}{\partial \eta}(\bxi_k),
  \label{eq:Dmat}
\end{equation}
and the spatial stiffness matrices factorize as $\int \limits_{T_E} \chi_k\, \partial_\xi \chi_l \dd \bxi = \sum \limits_m M_{km} D^\xi_{ml}$ with
the spatial mass matrix $M_{km} = \int \limits_{T_E} \chi_k \chi_m \dd \bxi$. Since $\int \limits_0^1 \ell_j \ell_l \dd \tau = \omega_j
\delta_{jl}$ for the temporal Gauss-Legendre nodes, the matrices \eqref{eq:predmat} are, for $\balpha = (k',j)$ and $\bbeta= (l',j')$,
\begin{eqnarray}
  K^1_{\balpha \bbeta} & = & M_{k'l'}\, k^1_{jj'}, \qquad F^0_{\balpha m} = M_{k'm}\, \ell_j(0), \nonumber \\
  K^\xi_{\balpha\bbeta} & = & M_{k'm}\, D^\xi_{ml'}\, \omega_j\, \delta_{jj'}, \qquad
  K^\eta_{\balpha\bbeta} = M_{k'm}\, D^\eta_{ml'}\, \omega_j\, \delta_{jj'}
  \label{eq:kron}
\end{eqnarray}
with the small temporal matrix,
\begin{equation}
  k^1_{jl} = \ell_j(1)\, \ell_l(1) - \int \limits_0^1 \ell_j'(\tau)\, \ell_l(\tau) \dd \tau .
  \label{eq:K1}
\end{equation}
All terms of \eqref{eq:predweak} thus contain the spatial mass matrix as a factor from the left, which can be removed,
and the predictor is the solution of
\begin{equation}
  k^1_{jl}\, \hat{\ve q}_c^{\,kl} = \ell_j(0)\, \hat{\ve u}_c^{\,k}
  - \omega_j \left( D^\xi_{km}\, \hat{\ve f}_c^{*mj} + D^\eta_{km}\, \hat{\ve g}_c^{*mj} \right)
  \label{eq:predDG}
\end{equation}
where $k,m$ index space and $j,l$ index time. In particular, $\hat{\ve q}_c^{\,kj}$ is the coefficient with $\balpha=(k,j)$ and $\hat{\ve f}_c^{*kj} =
\ve f^*(\hat{\ve q}_c^{\,kj})$, $\hat{\ve g}_c^{*kj} = \ve g^*(\hat{\ve q}_c^{\,kj})$ are the nodal fluxes. There is no summation on $j$ in \eqref{eq:predDG}. The operators in
\eqref{eq:predDG} are sparse: the inverse of the small matrix $k^1$ of size $(N+1) \times (N+1)$ is applied to the
temporal degrees of freedom of every spatial node separately, and the differentiation matrices act on the nodal fluxes
of one time level at a time. The Picard iteration \eqref{eq:picard} becomes
\begin{equation}
  k^1_{jl}\, \hat{\ve q}_c^{\,kl,(r+1)} = \ell_j(0)\, \hat{\ve u}_c^{\,k}
  - \omega_j \left( D^\xi_{km}\, \ve f^*\bigl( \hat{\ve q}_c^{\,mj,(r)} \bigr) + D^\eta_{km}\, \ve g^*\bigl( \hat{\ve q}_c^{\,mj,(r)}
  \bigr) \right), \qquad r = 0, \dots, N.
  \label{eq:picardfac}
\end{equation}

For the continuous Galerkin version in time the temporal nodes are the Gauss-Lobatto nodes $s_j$, the degrees of freedom
of the first node are given by the initial datum, $\hat{\ve q}_c^{\,k0} = \hat{\ve u}_c^{\,k}$, and \eqref{eq:clref} is
tested in strong form in space and time with the functions $\chi_k \ell_j$, $j = 1, \dots, N$. The same factorization in
space yields
\begin{equation}
  k^\tau_{jl}\, \hat{\ve q}_c^{\,kl} + m^\tau_{jl} \left( D^\xi_{km}\, \hat{\ve f}_c^{*ml} + D^\eta_{km}\, \hat{\ve g}_c^{*ml} \right) = 0,
  \qquad j = 1, \dots, N, \quad l = 0, \dots, N,
  \label{eq:predCG}
\end{equation}
with the temporal stiffness and mass matrices
\begin{equation}
  k^\tau_{jl} = \int \limits_0^1 \ell_j(\tau)\, \ell_l'(\tau) \dd \tau, \qquad
  m^\tau_{jl} = \int \limits_0^1 \ell_j(\tau)\, \ell_l(\tau) \dd \tau,
  \label{eq:KM}
\end{equation}
which are computed exactly. The terms with $l = 0$ in the first sum of \eqref{eq:predCG} are known and are moved to the
right-hand side, and the remaining matrix $k^\tau_{jl}$, $j, l = 1, \dots, N$, of size $N \times N$ is again inverted
once and applied to the temporal degrees of freedom of every spatial node; the iteration is the one of
\eqref{eq:picardfac}. The temporal mass matrix is not diagonal, so that the time levels are coupled through the matrix
$m^\tau$ of size $N \times (N+1)$.

From the predictor we need the trace of the state and its Cartesian gradient \eqref{eq:grad} in the boundary nodes of
the element, which are again obtained from the differentiation matrices \eqref{eq:Dmat}: in the node $k$ of the element
$\omega_c$ and at the time level $j$
\begin{eqnarray}
  \partial_x \ve q_c & = & \left( \xi_x\, D^\xi_{km} + \eta_x\, D^\eta_{km} \right) \hat{\ve q}_c^{\,mj}, \nonumber \\
  \partial_y \ve q_c & = & \left( \xi_y\, D^\xi_{km} + \eta_y\, D^\eta_{km} \right) \hat{\ve q}_c^{\,mj}.
  \label{eq:gradq}
\end{eqnarray}
In Section~\ref{sec:corr}, $\ve q_{c}(\ve x_p, \tau)$ and $\nabla \ve q_c(\ve x_p, \tau)$ denote the trace and the gradient of the
predictor of $\omega_c$ in a boundary point $p$ of the element.